\documentclass{amsart}[11pt]
\usepackage{graphicx} 
\usepackage{amsmath}
\usepackage{amssymb}
\usepackage{array}
\usepackage[english]{babel}

\DeclareFontFamily{U}{mathx}{\hyphenchar\font45}
\DeclareFontShape{U}{mathx}{m}{n}{
      <5> <6> <7> <8> <9> <10>
      <10.95> <12> <14.4> <17.28> <20.74> <24.88>
      mathx10
      }{}
\DeclareSymbolFont{mathx}{U}{mathx}{m}{n}
\DeclareFontSubstitution{U}{mathx}{m}{n}
\DeclareMathAccent{\widebar}{0}{mathx}{"73}

\usepackage[tracking=true]{microtype}
\usepackage[shortcuts]{extdash}
\usepackage{yhmath,amsmath}
\usepackage{mathtools}
\usepackage{caption}
\usepackage{subcaption}
\usepackage{tikz-cd} 
\usepackage[utf8]{inputenc}
\usepackage{enumitem}
\usepackage[hang,flushmargin]{footmisc}

\usepackage{biblatex}

\usepackage[dvipsnames]{xcolor}
\usepackage{hyperref}
\usepackage[nameinlink]{cleveref}
\hypersetup{
colorlinks,
linkcolor=Blue,
citecolor=Blue,
urlcolor=Blue
}

\newtheorem{theorem}{Theorem}[section]
\newtheorem{thm*}{Theorem}
\newtheorem{lemma}[theorem]{Lemma}
\newtheorem{definition}[theorem]{Definition}
\newtheorem{corollary}[theorem]{Corollary}
\newtheorem{proposition}[theorem]{Proposition}
\newtheorem{example}[theorem]{Example}
\let\oldexample\example
\renewcommand{\example}{\oldexample\normalfont}

\def\s{\sigma}
\def\endomorphisms{\sigma_1,\dots,\sigma_n}
\def\basicset{\{\endomorphisms\}}
\def\sk{ [\sigma]_k}
\def\X{ \mathcal{X}}
\def\Y{ \mathcal{Y}}

\def\G{ \mathcal{G}}
\def\N{ \mathcal{N}}
\def\H{ \mathcal{H}}
\def\I{ \mathbb{I}}

\def\ord{ \operatorname{ord}}
\def\id{ \operatorname{id}}
\def\Hom{ \operatorname{Hom}}
\def\Spec{ \operatorname{Spec}}

\def\st{ \s\=/\operatorname{type}}
\def\sd{ \s\=/\operatorname{dim}}
\def\Aut{ \operatorname{Aut}}
\def\tsd{ \s\=/\operatorname{tdim}}

\usetikzlibrary{positioning,fit,calc} 
\tikzset{block/.style={draw, thick, text width=3cm, minimum height=1.5cm, align=center},   
line/.style={-latex} 
}  
\usetikzlibrary{arrows}

\usepackage{csquotes}

\usepackage[hmargin=3cm, vmargin=3.2cm, twoside]{geometry}
\begin{document}

\title{A Jordan\=/H\"older Theorem for Affine\linebreak\  Partial Difference Algebraic Groups}

\author{Orla McGrath}
\address{University of Leeds}
\email{O.P.McGrath@leeds.ac.uk}


\date{}

\thanks{This work was financially supported by EPSRC via the Doctoral Training Partnership Studentship, reference 2940851.}

\begin{abstract}
We establish a Jordan\=/H\"older decomposition theorem for affine difference algebraic groups in the case where we have finitely many pairwise commuting difference operators. To this end, we prove the relevant analogues of the classical isomorphism theorems, introduce the identity component and strong identity component of a difference algebraic group, and establish several results on the difference dimension of difference algebraic groups. 
\end{abstract}
\maketitle
\section*{Introduction}

An affine difference algebraic group ($\s$\=/algebraic group) is a subgroup of a general linear group that is defined by difference polynomials, where $\s=\basicset$ is a set of pairwise commuting endomorphisms on a base field $k$ ($k$ is a $\s$\=/field), and a difference polynomial over $k$ in the indeterminates $y_1,\dots,y_s$ is a polynomial over $k$ in the indeterminates $\s_1^{k_1}\cdots\s_n^{k_n}(y_j)$, for $k_1,\dots,k_n\in\mathbb{N}$ and $1\leq j\leq s$. Concepts in difference algebra are often separated into the ordinary case ($n=1$) and the partial case ($n>1$).

A $k$\=/$\s$\=/algebra is a $k$\=/algebra $R$ with ring endomorphisms $\s_j\colon R\rightarrow R$ for each $1\leq j\leq n$ that extend the given endomorphisms on $k$. Any difference polynomial over $k$ can then be evaluated at any point in a $k$\=/$\s$\=/algebra.
For example, considering $\mathbb{C}$ as a $\s$\=/field where the single endomorphism $\sigma$ acts as the identity map, $\mathbb{C}^\mathbb{N}$ is a $\mathbb{C}$\=/$\s$\=/algebra where $\sigma((x_n)_{n\in\mathbb{N}})=(x_{n+1})_{n\in\mathbb{N}}$. Clearly, the Fibonacci sequence is an element of $\mathbb{C}^\mathbb{N}$ that is a solution to the difference polynomial $\sigma^2(y)-\sigma(y)-y$.

A $\s$\=/algebraic group over $k$ is formally a functor from the category of $k$\=/$\s$\=/algebras to the category of groups that takes a $k$\=/$\s$\=/algebra $R$ to the solutions in $R$ of some set of difference polynomials.

Since the ring of difference polynomials is a polynomial ring in infinitely many indeterminates, the ideal $\mathbb{I}(G)$ of the difference polynomials vanishing at every point of $G(R)$ for every  $k$\=/$\s$\=/algebra $R$ is typically not finitely generated as an ideal. However, this defining ideal is finitely generated with respect to the endomorphisms $\s_1,\dots,\s_n$, that is, it is finitely $\s$\=/generated as a $\s$\=/ideal \cite[Corollary 7.6]{mcgrath2026dimension}. Note that this is not the case for a general $\s$\=/variety. Similarly, the analogue $k\{G\}$ to the coordinate ring of an algebraic group is a $k$\=/$\s$\=/algebra which is not typically finitely generated as a $k$\=/algebra, but is finitely $\s$\=/generated as a $k$\=/$\s$\=/algebra. The Krull dimension of the coordinate ring $k\{G\}$ is typically infinite, and hence the usual notion of dimension applied to a difference algebraic group is not very meaningful. Instead we study notions of dimension that take the difference structure into account, that is, the difference type ($\st$), difference dimension ($\sd$), and typical difference dimension ($\tsd$) of a difference algebraic group.

For a $\s$\=/algebraic group $G$, its difference type is an integer between $-1$ and $n$. We have $\st(G)=n$ if and only if $\sd(G)>0$, and in this case, $\sd(G)=\tsd(G)$. Roughly speaking, if $\st(G)=0$, $G$ is essentially an algebraic group, and if $\st(G)=-1$ (occurs when $\tsd(G)=0$), $G$ is essentially a finite algebraic group. In general, $\st(G)=t\geq 0$ means that $G$ `looks like' a $\s$\=/algebraic group over a $\s$\=/field with $t$ endomorphisms. For example, any (affine) algebraic group $\G$ over a $\s$\=/field $k$ can be considered as a $\s$\=/algebraic group, denoted $\sk\G$. If $\dim(\G)>0$, the difference type of $\sk \G$ is equal to the number of endomorphisms $n$, and $\sd(\sk\G)=\dim(\G)$. If $\dim(\G)=0$, $\st(\sk\G)=-1$.
Suppose that $n>1$,
and let $G$ be the $\s$\=/closed subgroup of $\sk\operatorname{GL}_s$ (where $\operatorname{GL}_s$ is the general linear algebraic group for some $s\geq 1$) such that for any $k$\=/$\s$\=/algebra $R$,  \begin{align*}
    G(R)=\{g\in (\sk\operatorname{GL}_s)(R)\ |\ \s_1(g)=g\},
\end{align*}
that is, $G$ is fixed by the endomorphism $\s_1$.
Then $\st(G)=n-1$, (hence $\sd(G)=0$), and $\tsd(G)=\dim(\operatorname{GL}_s)$. Intuitively, $G$ can be thought of as the difference algebraic group $[\s']_k\operatorname{GL}_s$ obtained from $\operatorname{GL}_s$ now just with endomorphisms $\s'=\{\s_2,\dots,\s_n\}$.

The main aim of this article is establishing a Jordan\=/H\"older decomposition for $\s$\=/algebraic groups, analogous to the result for algebraic groups \cite[Theorem 6.13]{milne2017algebraic}, differential algebraic groups \cite[Theorem 2.27]{cassidy2011ajordan} and generalising the result from ordinary difference algebraic groups \cite[Theorem 7.13]{wibmer2021almost}. To this end, we expand the theory of $\s$\=/algebraic groups, building on the concepts and results in \cite{mcgrath2026dimension}, where the proof of the finite $\s$\=/generation of the defining $\s$\=/ideal and the existence of the above notions of dimension for a $\s$\=/algebraic group can be found. 

Our Jordan\=/H\"older theorem (\Cref{the: jordan holder theorem}) states that under certain natural mild assumptions, we can decompose a $\s$\=/algebraic group $G$ into a subnormal series \begin{align}\label{eq: intro decomp series}
    G=G_0\geq G_1\geq\cdots\geq G_r=1
\end{align} of $\s$\=/closed subgroups of the same $\s$\=/type, but strictly decreasing typical $\s$\=/dimension. 

For finite groups, the classical Jordan\=/H\"older theorem yields a subnormal series whose successive quotients are simple, and unique up to isomorphism (after permutation). For algebraic, differential algebraic and difference algebraic groups, such a strong statement cannot be expected, and instead `simple' and `isomorphism' are replaced by similar notions `up to something small'. This is formalised for difference algebraic groups using $\st$. Successive quotients of (\ref{eq: intro decomp series}) are required to be \textbf{almost-simple}, that is, any proper normal $\s$\=/closed subgroup has strictly smaller $\s$\=/type than $G_i/G_{i+1}$. These quotients are then unique up to \textbf{isogeny} (after permutation), where an isogeny is a quotient morphism $\phi\colon G\rightarrow H$ such that $\st(\ker(\phi))<\st(G)$.

The existence of the decomposition is proven for \textbf{strongly connected} $\s$\=/algebraic groups, i.e. $\s$\=/algebraic groups with no proper $\s$\=/closed subgroup with the same typical $\s$\=/dimension. For any $\s$\=/algebraic group $G$, we can pass to its strong identity component $G^{so}$, the smallest $\s$\=/closed subgroup of $G$ such that $\st(G)=\st(G^{so})$ and $\tsd(G)=\tsd(G^{so})$. 

For the proof of the existence of the decomposition, given a strongly connected $\s$\=/algebraic group $G_i$, we take a normal $\s$\=/closed subgroup of equal $\s$\=/type but maximal typical $\s$\=/dimension, and let $G_{i+1}$ be its strong identity component. A major challenge in this article is proving that this choice of $G_{i+1}$ is normal in $G_i$, and we have to assert some extra assumptions which are not necessary for the analogous differential and ordinary difference cases in order for this to be true. 
In the differential case, the analogous construction to $G_{i+1}$ is normal in $G_i$ as it is the strong identity component of a normal subgroup, and
the strong identity component of a differential algebraic group is a characteristic subgroup \cite[Remark 2.7]{cassidy2011ajordan}. However, this is not necessarily the case for a difference algebraic group (see \Cref{ex: Nso not nec. normal}), we must make the additional assumption that the $\s$\=/algebraic group is \textbf{perfectly $\s$\=/reduced}. This is in some sense analogous to the assumption that an algebraic group is reduced. For an algebraic group $\G$, the relevant analogue to the strong identity component $\G^{so}$ is the
smallest closed subgroup of the same dimension. This need not be normal in $\G$, but it is if $\G$ is reduced (see \cite[6.11]{milne2017algebraic}). 
Similarly, if a $\s$\=/algebraic group $G$ is perfectly $\s$\=/reduced and strongly connected, and $N$ is a normal $\s$\=/closed subgroup of $G$ with $\st(N)=\st(G)$, then $N^{so}$ is also perfectly $\s$\=/reduced, and then it can be proven that it is normal in $G$.

 This assumption that a $\s$\=/algebraic group be perfectly $\s$\=/reduced for the Jordan\=/H\"older theorem is not made in the ordinary case \cite[Proposition 6.25]{wibmer2021almost}. This is due to the fact that the author assumes that a strongly connected $\s$\=/algebraic group has positive $\s$\=/dimension, that is, the $\s$\=/type is equal to the number of endomorphisms $n$. Any strongly connected $\s$\=/algebraic group $G$ with $\st(G)=n$ is perfectly $\s$\=/reduced (\Cref{cor: sigma type n}), and so this issue of needing the perfectly $\s$\=/reduced assumption is avoided. In this article we are more analogous to the result for partial differential algebraic groups, where one can have differential dimension equal to zero, or equivalently, differential type not equal to the number of derivations. For this reason, we add the perfectly $\s$\=/reduced assumption, and allow for $\st(G)<n$. Our result (\Cref{the: jordan holder theorem}) is then more general than \cite[Theorem 7.13]{wibmer2021almost} even for ordinary $\s$\=/algebraic groups, as it holds for some ordinary $\s$\=/algebraic groups with $\st(G)=0$.

Arguably, the assumption that a $\s$\=/algebraic group be perfectly $\s$\=/reduced is not too strong, and is quite natural since it is analogous to the assumption that an algebraic group be reduced. Further, any strongly connected $\s$\=/algebraic group with positive $\s$\=/dimension is perfectly $\s$\=/reduced anyway. However, a key motivation for studying $\s$\=/algebraic groups is that they arise naturally as Galois groups for difference field extensions, and these $\s$\=/algebraic groups need not be perfectly $\s$\=/reduced.

The concepts and results introduced in this article in order to prove the Jordan\=/H\"older decomposition (\Cref{the: jordan holder theorem}) will in general be very useful for the development of the theory of affine partial difference algebraic groups. Firstly, in order to show that the strong identity component of a $\s$\=/algebraic group is well-defined, we prove that for $\s$\=/closed subgroups $G_1$ and $G_2$ of a $\s$\=/algebraic group $G$,  \begin{align*}
    \s\=/\dim(G)+\sd(G_1\cap G_2)\geq \sd(G_1)+\sd(G_2)
\end{align*}
and an analogous result for typical difference dimension. This generalises the result from the case for ordinary $\s$\=/algebraic groups \cite[Theorem 5.6]{wibmer2022finiteness}, and is analogous to a result for typical differential dimension of partial differential algebraic groups \cite[Theorem 4.1]{sit1974typical}. The existence of the quotient $G/N$ of a partial $\s$\=/algebraic group $G$ by a normal $\s$\=/closed subgroup $N$ is proven in \cite[Theorem 8.3]{mcgrath2026dimension}. Here, we prove that this behaves well with respect to the difference dimension, \begin{align*}
    \sd(G)=\sd(G/N)+\sd(N).
\end{align*}
Again, this generalises the ordinary result \cite[Corollary 3.13]{wibmer2021almost} and is analogous to the partial differential result \cite[Corollary 3, Chapter IV.4]{kolchin1985differential}.
We generalise from \cite[Section 5]{wibmer2021almost} the isomorphism theorems for difference algebraic groups, in particular the third isomorphism theorem will be a key tool for us to use. Also generalised from \cite{wibmer2021almost} are the notions of the identity component $G^o$ and the strong identity component $G^{so}$ of a $\s$\=/algebraic group $G$.

An application of \Cref{the: jordan holder theorem} is that it reduces the study of the structure of (strongly connected) $\s$\=/algebraic groups to the study of almost\=/simple $\s$\=/algebraic groups. It therefore motivates further research into almost\=/simple $\s$\=/algebraic groups, for example one could try to find a characterization of almost\=/simple partial $\s$\=/algebraic groups analogous to the ordinary case \cite[Section 8]{wibmer2021almost}.
Additionally, a classification up to isomorphism of both ordinary and partial almost-simple $\s$\=/algebraic groups analogous to that for differential algebraic groups (see \cite[Proposition 3.7]{cassidy2011ajordan}) remains a topic for further study.

In the introduction of \cite{cassidy2011ajordan}, the motivation for the Jordan\=/H\"older theorem is from the perspective of factorising linear differential operators. It is stated that for the ring of ordinary linear differential operators, there is a unique factorisation result, but this result does not generalise directly to the partial case. Instead, since any linear differential operator corresponds to an additive differential group (equivalently, a differential module), a factorisation of an operator into irreducible factors corresponds to a chain of differential closed subgroups with almost-simple quotients. This is unique up to isogeny for differential algebraic groups, and in the ordinary case this encompasses the uniqueness result. 

This motivation can also be seen in the difference case. One can take the (non-commutative) ring of difference operators over a $\s$\=/field $k$, of which a general element is of the form $\sum_{\tau\in T_\s}a_\tau\tau$, where $T_\s=\{\s_1^{k_1}\cdots\s_n^{k_n}\ |\ k_1,\dots,k_n\in \mathbb{N}\}$ is the set of compositions of the basic endomorphisms $\s=\basicset$, $a_\tau\in k$ for each $\tau\in T_\s$ and all but finitely many of the $a_\tau$ are equal to zero (see \cite[Section 3.1]{levin2008difference} for more information on the ring of difference operators). 
There has been much interest and research into factorising difference operators, particularly in the ordinary case (see \cite{bergen2016factorizations}, \cite{zhou2022desingularization}, also \cite{zhou2022algorithms} and \cite{wu2005solutions}). Sources such as \cite{barkatou2026hypergeometric} and \cite{petkovsek1992hypergeometric} focus on finding solutions to difference operators, which then correspond to factors of the operator. Some work on bounds for a factor of a partial difference operator can be found in \cite{kauers2010partial}. There is a key link between linear difference operators and additive ordinary $\s$\=/algebraic groups. In the case where the underlying $\s$\=/field has characteristic zero, any $\s$\=/closed subgroup $G$ of the additive $\s$\=/algebraic group $\sk\mathbb{G}_a$ is defined by a non-zero, linear, homogeneous $\s$\=/polynomial \cite[Corollary A.3]{divizio2017difference}, which corresponds to a difference operator. Then any $\s$\=/closed subgroup of $G$ is defined by a factor of the $\s$\=/polynomial (and corresponds to a factor of the operator). Therefore, in the ordinary case, the decomposition of a $\s$\=/closed subgroup of $\sk\mathbb{G}_a$ (\Cref{the: jordan holder theorem}) recovers the factorisation result for ordinary linear difference operators. 

Differential algebraic groups, the differential analogue to difference algebraic groups, have been studied deeply \cite{buium1992differential}, \cite{cassidy1972differential}, \cite{kolchin1985differential}. In particular, the results in this article are analogous to existing results for differential algebraic groups \cite{cassidy2011ajordan}.
The theory of difference algebraic groups is currently less developed than its differential analogue. 
The study of Galois theory in the difference setting \cite{vanderput1997galois}, \cite{hardouin2008differential} led to 
an increased interest in difference algebraic groups, as they arise naturally as Galois groups of difference field extensions, \cite{bachmayr2022algebraic}, \cite{divizio2014difference}, \cite{ovchinnikov2015sigma}, \cite{divizio2017difference}. 

Another direction in which (ordinary) difference algebraic groups have been studied is as groups definable in ACFA, the model theoretic companion to ordinary difference fields \cite{chatzidakis1999model}, \cite{chatzidakis1997groups}, \cite{kowalski2002anote}. In particular, they were used in the proof of the Manin-Mumford conjecture \cite{hrushovski2001manin}, \cite{kowalski2007algebraic}. Due to these motivations, the theory of ordinary difference algebraic groups has been extended \cite{wibmer2021almost}, \cite{wibmer2022finiteness}, \cite{wibmer2024etale}, \cite{bachmayr2022torsors}, \cite{bachmayr2026trivializing}. Some work has been done for partial difference algebraic groups with various assumptions, in \cite{antieu2014galois} it is assumed the parameters are periodic. In \cite{kamensky2013tannakian} and \cite{ovchinnikov2017tannakian} a Tannakian approach is taken to partial difference algebraic groups. Research into partial difference algebraic groups is limited, perhaps due to the difficulty in generalising results, or due to the lack of a model theory approach (it is a well-known result of Hrushovski that partial difference fields do not admit a model companion, see \cite{beyarslan2026pacfields} for a recent article exploring this). The functorial approach to ordinary $\s$\=/algebraic groups taken in \cite{wibmer2022finiteness} is generalised to the partial case in \cite{mcgrath2026dimension}, and this article will build on these concepts and results.

We now summarise the structure of the article. In \Cref{sec: prelims,sec: dim polys} we give the necessary preliminaries and existing results, as well as prove the dimension theorem for intersections of $\s$\=/closed subgroups. In \Cref{sec: quotients} we recall the existence of the quotient of a $\s$\=/algebraic group by a normal $\s$\=/closed subgroup, and we prove its compatibility with difference dimensions. In \Cref{sec: iso thms} we prove the isomorphism theorems for partial $\s$\=/algebraic groups, analogous to the results in the ordinary case. In \Cref{sec: classes} we introduce and study reduced, $\s$\=/reduced and perfectly $\s$\=/reduced $\s$\=/algebraic groups. In \Cref{sec: components} we firstly study the identity component of a $\s$\=/algebraic group, and the group of connected components. We then introduce the strong identity component of a $\s$\=/algebraic group and prove that with certain assumptions, passing from a group to its strong identity component preserves normality. Finally in \Cref{sec: theorem} we prove the analogue to the Schreier refinement theorem, introduce partial almost\=/simple $\s$\=/algebraic groups, before proving the Jordan\=/H\"older theorem and giving an example. Throughout the article, we assume that all rings are commutative and that $\mathbb{N}=\{0,1,2,\dots\}$.

\section{Preliminaries}\label{sec: prelims}

\subsection{Algebraic Groups}

Difference algebraic groups are the difference analogue to algebraic groups. We will assume some knowledge of affine schemes of finite type and algebraic groups. We use the functorial approach to affine schemes as in \cite{milne2017algebraic} and \cite{waterhouse2012introduction}, where more details on the following concepts can be found. 

An \textbf{algebraic group} over a field $k$ is an affine group scheme of finite type over $k$. For an algebraic group $\G$ over $k$, denote by $k[\G]$ the finitely generated $k$\=/Hopf algebra that is dual to $\G$. We refer to a closed subgroup scheme of an algebraic group $\G$ as a \textbf{closed subgroup} of $\G$, and this is defined by a Hopf ideal of $k[\G]$. Given a morphism $\phi\colon \G\rightarrow \H$ of algebraic groups, we denote by $\phi(\G)$ its scheme theoretic image, which is a closed subgroup of $\H$. We call $\phi$ a quotient morphism if $\phi(\G)=\H$, or equivalently if the dual morphism of $k$\=/algebras is injective. 

\begin{example}\label[example]{ex: gen lin grp}
    Given $s\geq 1$, the general linear algebraic group $\operatorname{GL}_s$ over a field $k$ is the functor from the category of $k$\=/algebras to the category of groups such that for each $k$\=/algebra $R$, \begin{align*}
        \operatorname{GL}_s(R)=\{(X,y)\in R^{s\times s}\times R\ |\ \det(X)y=1\},
    \end{align*}
    is the group of $s\times s$ invertible matrices with entries in $R$. Then $k[\operatorname{GL}_s]=k[X,y]/(\det(X)y-1)$.
\end{example}

A key tool that we will use is the algebraic group obtained from another via base change. Suppose that we have a field morphism $\tau\colon k\rightarrow K$. Then any $K$\=/algebra $R$ can be considered as a $k$\=/algebra via $k\rightarrow K\rightarrow R$. In this way, any functor $F$ from the category of $k$\=/algebras to the category of sets can be considered as a functor $F_{K}$ from the category of $K$\=/algebras to the category of sets. We call the functor $F_{K}$ the functor \textbf{obtained from $F$ by base change via $\tau\colon k\rightarrow K$}. 
If $k\rightarrow K$ is a field morphism and $\X$ is an affine scheme of finite type (resp. an algebraic group) over $k$ represented by $k$\=/algebra (resp. $k$\=/Hopf algebra) $k[\X]$, then $\X_{K}$ is an affine scheme of finite type (resp. an algebraic group) over $K$ represented by the $K$\=/algebra (resp. $K$\=/Hopf algebra) $K[\X_{K}]=k[\X]\otimes_k K$. Given a morphism $\phi\colon \X\rightarrow\Y$ of affine schemes (resp. algebraic groups) over $k$, we get an induced morphism $\phi_{K}\colon \X_{K}\rightarrow \Y_{K}$ of affine schemes (resp. algebraic groups) over $K$.

    Often, the base changes that we will use will be for a field endomorphism $\tau\colon k\rightarrow k$. In this case, for an affine scheme (resp. algebraic group) $\X$ over $k$, we denote the affine scheme (resp. algebraic group) over $k$ obtained from $\X$ by base change via $\tau\colon k\rightarrow k$ by ${^\tau}\X$. In this case, $k[{^\tau}\X]=k[\X]\otimes_k k$ where the tensor product is formed using $\tau$ on the right hand side, and if $\X$ is defined by some polynomials $F$, then ${^\tau}\X$ is the affine scheme defined by the polynomials obtained by applying $\tau$ to the coefficients of each of the polynomials in $F$.
For a morphism $\phi\colon \X\rightarrow \Y$ of affine schemes (resp. algebraic groups) over $k$, denote the induced morphism of affine schemes (resp. algebraic groups) obtained from base change via $\tau\colon k\rightarrow k$ by ${^\tau}\phi\colon {^\tau}\X\rightarrow {^\tau}\Y$.
Finally, if $\tau_1, \tau_2\colon k\rightarrow k$ are commuting endomorphisms of a field $k$ and $\X$ is an affine scheme of finite type over $k$, then ${^{\tau_1}}({^{\tau_2}}\X)={^{\tau_1\tau_2}}\X={^{\tau_2}}({^{\tau_1}}\X)$. Note that base change does not change the dimension of an algebraic group.

Later (\Cref{sec: strong id comp}), we introduce strongly connected $\s$\=/algebraic groups, which are $\s$\=/algebraic groups such that no proper subgroup has the same typical $\s$\=/dimension. In some sense, these are analogous to smooth and connected algebraic groups, as any proper closed subgroup of a smooth connected algebraic group has strictly smaller dimension \cite[Section 12.4, page 96]{waterhouse2012introduction}. Given some $s\geq 1$, $\mathbb{G}_a^s$, $\mathbb{G}_m^s$, $\operatorname{GL}_s$ and $\operatorname{SL}_s$ are all examples of smooth, connected algebraic groups. 

\subsection{Difference Algebra}

Now, we recall the necessary preliminaries from difference algebra, for which a standard reference is \cite[Section 2]{levin2008difference}. Note that in this reference (and many others), the basic endomorphisms are assumed to be injective, but we do not make that assumption here.

A \textbf{difference ring} (\textbf{$\s$\=/ring}) is a ring $R$ with a finite set $\s=\{\s_1,\dots,\s_n\}$ of pairwise commuting endomorphisms of $R$. If $n=1$, this is an ordinary $\s$\=/ring, and if $n>1$, this is a partial $\s$\=/ring. We call $\s$ the \textbf{basic set} of $R$, and its elements the \textbf{basic endomorphisms} of $R$. A $\s$\=/ring is called \textbf{inversive} if each basic endomorphism is a bijection. 
A \textbf{$\s$\=/field} is a $\s$\=/ring whose underlying ring is a field. A \textbf{$\s$\=/subring} (resp. \textbf{$\s$\=/ideal}) of a $\s$\=/ring $R$ is a subring (ideal) of the underlying ring which is closed under each basic endomorphism. For $\s$\=/rings $R$ and $S$, a \textbf{morphism of $\s$\=/rings} $\phi\colon R\rightarrow S$ is a morphism of the underlying rings that commutes with each of the basic endomorphisms. Given $\s$\=/fields $k$ and $K$ such that $k$ is a $\s$\=/subring of $K$, we call $K$ a \textbf{$\s$\=/field extension} of $k$. 
If $k\rightarrow R$ is a morphism of $\s$\=/rings, and $R$ is a $k$\=/algebra, then we call $R$ a \textbf{$k$\=/$\s$\=/algebra}. A morphism $\phi\colon R\rightarrow S$ of $k$\=/$\s$\=/algebras is a morphism of $k$\=/algebras that is also a morphism of $\s$\=/rings. A \textbf{$k$\=/$\s$\=/subalgebra} of a $k$\=/$\s$\=/algebra $R$ is a $k$\=/subalgebra of $R$ that is also a $\s$\=/subring. 

Any composition of the basic endomorphisms of a $\s$\=/ring $R$ can be written $\s_1^{k_1}\cdots\s_n^{k_n}$ for $k_1,\dots,k_n\in\mathbb{N}$, and such a composition is called a \textbf{transform} of $R$. We assign a natural order to the transforms of $R$, $\ord(\s_1^{k_1}\cdots\s_n^{k_n})=k_1+\cdots +k_n$. We introduce the following notation for sets of transforms of a $\s$\=/ring $R$, \begin{align*}
    T_\s=\{\s_1^{k_1}\cdots\s_n^{k_n}\ |\ k_1,\dots,k_n\in\mathbb{N}\}\ \text{and}\ T_\s[i]=\{\tau\in T_\s\ |\ \ord(\tau)\leq i\} \ \text{for $i\in\mathbb{N}$}.
\end{align*}
For $\gamma=\s_1^{l_1}\cdots\s_n^{l_n},\ \tau=\s_1^{k_1}\cdots\s_n^{k_n}\in T_\s$, we write $\gamma|\tau$ if for each $1\leq j\leq n$, $l_j\leq k_j$, and $\gamma\nmid \tau$ otherwise. Write $\gcd(\gamma,\tau)=\s_1^{\min(l_1,k_1)}\cdots\s_n^{\min(l_n,k_n)}$, where $\s_1^0\cdots\s_n^0=\id$.

    Let $R$ be a $\s$\=/ring and let $\tau\in T_\s$. Denote by $R^\tau$ the elements of $R$ that are fixed by $\tau$, and call these the \textbf{$\tau$\=/invariant elements} of $R$. This is a $\s$\=/subring of $R$, and if $R$ is a $\s$\=/field, $R^\tau$ is a $\s$\=/subfield of $R$.

For a subset $F$ of a $\s$\=/ring $R$, we write $[F]$ for the smallest $\s$\=/ideal of $R$ containing $F$, and call $[F]$ the \textbf{$\s$\=/ideal $\s$\=/generated by $F$}. We say that a $\s$\=/ideal is \textbf{finitely $\s$\=/generated} if it can be written $[F]$ for some finite $F\subseteq R$. Similarly, if $k$ is a $\s$\=/ring and $R$ is a $k$\=/$\s$\=/algebra, for a subset $F\subseteq R$, we write $k\{F\}$ for the smallest $k$\=/$\s$\=/subalgebra of $R$ containing $F$, and call $k\{F\}$ the \textbf{$k$\=/$\s$\=/subalgebra of $R$ $\s$\=/generated by $F$}. We say that a $k$\=/$\s$\=/subalgebra of $R$ is \textbf{finitely $\s$\=/generated} if it can be written $k\{F\}$ for some finite $F\subseteq R$.

The \textbf{ring of $\s$\=/polynomials} over a $\s$\=/ring $k$ in the $\s$\=/indeterminates $y_1,\dots,y_s$ is the polynomial ring \begin{align*}
    k\{y_1,\dots,y_s\}=k\big[\{\tau(y_j)\ |\ \tau\in T_\s, 1\leq j\leq s\}\big]
\end{align*}
which is naturally a $k$\=/$\s$\=/algebra. We can evaluate a $\s$\=/polynomial $f\in k\{y_1,\dots,y_s\}$ at $(r_1,\dots,r_s)\in R^s$ for a $k$\=/$\s$\=/algebra $R$, by replacing $\tau(y_j)$ with $\tau(r_j)$ for each $\tau\in T_\s$, $1\leq j\leq s$.

The \textbf{tensor product} $R\otimes_k S$ of $k$\=/$\s$\=/algebras is naturally a $k$\=/$\s$\=/algebra where $\s_j(r\otimes s)=\s_j(r)\otimes \s_j(s)$ for each $1\leq j\leq n$, and for any $r\in R$, $s\in S$. 

\subsection{Difference Varieties}

Difference varieties ($\s$\=/varieties) are the difference analogues to affine schemes of finite type. We recall the necessary definitions and results, which can be found in the ordinary case in \cite{wibmer2022finiteness} and in the partial case in \cite{mcgrath2026dimension}.
\textbf{From now on we will assume that $k$ is a $\s$\=/field}. Let $k$\=/$\s$\=/$\operatorname{Alg}$, $\operatorname{Sets}$ and $\operatorname{Grp}$ denote the categories of $k$\=/$\s$\=/algebras, sets and groups respectively.

    A \textbf{$\s$\=/variety} $X$ over $k$ is a functor from $k$\=/$\s$\=/$\operatorname{Alg}$ to $\operatorname{Sets}$ that is isomorphic (as a functor) to \begin{align*}
        R\rightsquigarrow \mathbb{V}_F(R)=\{r\in R^s\ |\ f(r)=0\text{ for all }f\in F\}
    \end{align*}
    for some set $F\subseteq k\{y_1,\dots,y_s\}$ of $\s$\=/polynomials. A \textbf{morphism of $\s$\=/varieties} is a morphism of functors.
As functors, $\mathbb{V}_F\cong \Hom(k\{y_1,\dots,y_s\}/[F],-)$, so for any $\s$\=/variety $X$ over $k$, there exists some $s\geq 1$ and $F\subseteq k\{y_1,\dots,y_s\}$ such that $X \cong \Hom(k\{y_1,\dots,y_s\}/[F],-)$. This is formalised in the next proposition.

\begin{proposition}\label[proposition]{prop: corresp variety and alg}
    A functor from $k$\=/$\s$\=/$\operatorname{Alg}$ to $\operatorname{Sets}$ is a $\s$\=/variety over $k$ if and only if it is isomorphic to the functor $\Hom_{k\text{-}\s\text{-}\operatorname{Alg}}(A,-)$ for some finitely $\s$\=/generated $k$\=/$\s$\=/algebra $A$. 
\end{proposition}
\begin{proof}
See \cite[Section 1.2, page 513]{wibmer2022finiteness} and \cite[Proposition 3.5]{mcgrath2026dimension} for the ordinary and partial cases respectively.
\end{proof}

We say that the $k$\=/$\s$\=/algebra $A$ \textbf{represents} the $\s$\=/variety $X\cong \Hom(A,-)$ and denote it by $k\{X\}$.
Further, if $\phi\colon X\rightarrow Y$ is a morphism of $\s$\=/varieties over $k$, there is a dual morphism $\phi^*\colon k\{Y\}\rightarrow k\{X\}$ of $k$\=/$\s$\=/algebras \cite[Proposition 3.6]{mcgrath2026dimension}.
The analogue to a closed subscheme of an affine scheme is a \textbf{$\s$\=/closed $\s$\=/subvariety} of a $\s$\=/variety. If $X$ is a $\s$\=/variety over $k$, $X\cong\mathbb{V}_F$ for some set $F\subseteq k\{y_1,\dots,y_s\}$ of $\s$\=/polynomials. Then a $\s$\=/closed $\s$\=/subvariety of $X$ is a subfunctor $Y$ of $X$ such that $Y\cong \mathbb{V}_G$ for some $G\supseteq F$. 
If $Y$ is a $\s$\=/closed $\s$\=/subvariety of $X$, there exists a $\s$\=/ideal, denoted $\I(Y)\subseteq k\{X\}$, such that $k\{Y\}$ is isomorphic to $k\{X\}/\I(Y)$. Conversely, for any $\s$\=/ideal $I\subseteq k\{X\}$, $k\{X\}/I$ is the representing $k$\=/$\s$\=/algebra for a $\s$\=/closed $\s$\=/subvariety of $X$ \cite[Proposition 3.8]{mcgrath2026dimension}. We say that $I=\I(Y)$ \textbf{defines} $Y$ as a $\s$\=/closed $\s$\=/subvariety of $X$.

This construction with $\s$\=/ideals and $\s$\=/closed $\s$\=/subvarieties allows us to define the unique \textbf{image} $\phi(X)$ of a morphism $\phi\colon X\rightarrow Y$ of $\s$\=/varieties over $k$, which is the $\s$\=/closed $\s$\=/subvariety of $Y$ defined by the kernel $\ker(\phi^*)\subseteq k\{Y\}$ of the dual morphism $\phi^*\colon k\{Y\}\rightarrow k\{X\}$ to $\phi$. 
    A morphism $\phi\colon X\rightarrow Y$ of $\s$\=/varieties over $k$ is called a \textbf{$\s$\=/closed embedding} if it induces an isomorphism $\phi\colon X\rightarrow \phi(X)$, or equivalently, if the dual map $\phi^*\colon k\{Y\}\rightarrow k\{X\}$ is surjective (see \cite[Proposition 3.11]{mcgrath2026dimension}).
Given a morphism $\phi\colon X\rightarrow Y$ of $\s$\=/varieties over $k$ and a $\s$\=/closed $\s$\=/subvariety $Z$ of $Y$, the \textbf{inverse image} $\phi^{-1}(Z)$, where for a $k$\=/algebra $R$, $(\phi^{-1}(Z))(R)=\phi_R^{-1}(Z(R))$, is a $\s$\=/closed $\s$\=/subvariety of $X$.

Notice that polynomials $k[y_1,\dots,y_s]$ over a $\s$\=/field $k$ are implicitly $\s$\=/polynomials, that is, $k[y_1,\dots,y_s]\subseteq k\{y_1,\dots,y_s\}$. Therefore, since an affine scheme of finite type over $k$ is (isomorphic to) the vanishing of some polynomials, it can be thought of as the vanishing of some $\s$\=/polynomials, hence as a $\s$\=/variety. We formalise this idea via a universal property.
For a $k$\=/$\s$\=/algebra $R$, denote by $R^\#$ the underlying $k$\=/algebra. There exists a left adjoint $\sk$ to this forgetful functor $(-)^\#$. 

\begin{lemma}\label[lemma]{lem: universal property}
    Given a $k$\=/algebra $A$, there exists a $k$\=/$\s$\=/algebra $[\s]_kA$ and a morphism of $k$\=/algebras $\iota_A\colon  A\hookrightarrow [\s]_kA$  such that for every $k$\=/$\s$\=/algebra $R$ and every morphism $\psi\colon  A\rightarrow R^\#$ of $k$\=/algebras, there exists a unique morphism $\varphi\colon [\s]_kA\rightarrow R$ of $k$\=/$\s$\=/algebras making the diagram in \Cref{fig: univ prop diag} commute.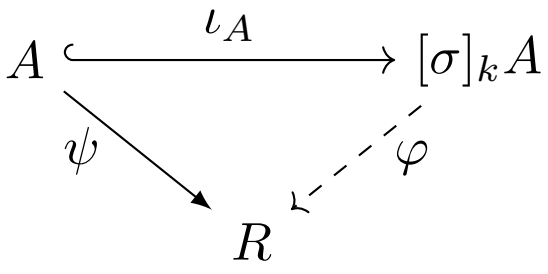
\begin{figure}[!htbp]
\centering
\begin{tikzpicture}  
\node (x)   {$A$};
  \node (z) at ([xshift=3cm]$(x)$) {$[\s]_kA$};  
   \node (s) at ([yshift=-1.2cm]$(x)!0.5!(z)$) {$R$}; 
  \draw[right hook->] (x)-- (z) node[midway,above, color=black] {$\iota_A$};  
  \draw[line] (x)-- (s) node[midway,left, color=black] {$\psi\ $};
  \draw[dashed, ->] (z)--(s) node[midway,right, color=black] {$\ \varphi$};
\end{tikzpicture} 
\caption{Universal Property for $A\hookrightarrow \sk A$}
\label{fig: univ prop diag}
\end{figure}
\end{lemma}
\begin{proof}
The $k$\=/$\s$\=/algebra $\sk A$ is constructed by firstly defining for each $\tau\in T_\s $, ${^\tau}A=A\otimes_k k$, where the tensor product is formed using $\tau\colon  k\rightarrow k$ on the right hand side. Then for each $i\in\mathbb{N}$, let $A[i]=\otimes_{\tau\in T_\s[i]}{^\tau A}$, where tensor products are taken over $k$. Then $\sk A=\cup_{i\in\mathbb{N}}A[i]$ satisfies the required properties.
    See \cite[Lemma 1.7]{wibmer2022finiteness} and \cite[Proposition 3.17]{mcgrath2026dimension} for full proofs in the ordinary and partial cases respectively.
\end{proof}

Now, if $A$ is a finitely generated $k$\=/algebra (for example, the representing algebra for an affine scheme of finite type), then $\sk A$ is a finitely $\s$\=/generated $k$\=/$\s$\=/algebra, which by \Cref{prop: corresp variety and alg} is the representing algebra for some $\s$\=/variety over $k$.

\begin{proposition}\label[proposition]{prop: skX variet}
    Let $\X$ be an affine scheme of finite type over a $\s$\=/field $k$. Define a functor $\sk \X$ from $k$\=/$\s$\=/$\operatorname{Alg}$ to $\operatorname{Sets}$ such that for any $k$\=/$\s$\=/algebra $R$, $\sk\X(R)=\X(R^\#)$. Then $\sk\X$ is a $\s$\=/variety over $k$, represented by the finitely $\s$\=/generated $k$\=/$\s$\=/algebra $k\{\sk\X\}=\sk \big(k[\X]\big)$.
\end{proposition}
\begin{proof}
See \cite[Section 1.3, page 517]{wibmer2022finiteness} for the ordinary case and \cite[Proposition 3.19]{mcgrath2026dimension} for the partial case.
\end{proof}

Any set $F\subseteq k\{y_1,\dots,y_s\}$ of $\s$\=/polynomials in finitely many $\s$\=/indeterminates gives rise to a $\s$\=/variety. One can find a $\s$\=/ideal of a $\s$\=/polynomial ring in finitely many $\s$\=/indeterminates that is not finitely $\s$\=/generated. For example, even in the single endomorphism case, \begin{align*}
    [xy,x\s(y),x\s^2(y),\cdots]\subseteq k\{x,y\}
\end{align*}
is not finitely $\s$\=/generated. That is, there are $\s$\=/varieties that cannot be defined by finitely many $\s$\=/polynomials. We will see in the next section that when a $\s$\=/variety has group structure, namely when it is a $\s$\=/algebraic group, it can be defined by finitely many $\s$\=/polynomials. 

\subsection{Difference Algebraic Groups}

Difference algebraic groups will be defined as group objects in the category of $\s$\=/varieties. This is well\=/defined as the product $X\times Y$ of $\s$\=/varieties is a $\s$\=/variety, represented by the $k$\=/$\s$\=/algebra $k\{X\times Y\}=k\{X\}\otimes_k k\{Y\}$. 

\begin{definition}
    A \textbf{difference algebraic group} ($\s$\=/algebraic group) over $k$ is a group object in the category of $\s$\=/varieties over $k$, or equivalently, a functor from $k$\=/$\s$\=/$\operatorname{Alg}$ to $\operatorname{Grp}$ that is a $\s$\=/variety when considered as a functor to $\operatorname{Sets}$. A morphism $\phi\colon G\rightarrow H$ of $\s$\=/algebraic groups over $k$ is a morphism of the underlying $\s$\=/varieties such that for every $k$\=/$\s$\=/algebra $R$, $\phi_R\colon G(R)\rightarrow H(R)$ is a group homomorphism.
\end{definition}

When denoting morphisms of algebraic groups and $\s$\=/algebraic groups, we will abuse notation by specifying, for example, how a morphism acts on $g\in G$ rather than on $g\in G(R)$ for some $k$\=/$\s$\=/algebra $R$.

\begin{example}\label[example]{ex: H first def}
    Any set of homogeneous linear $\s$\=/polynomials defines an additive $\s$\=/algebraic group. For example, suppose that $k$ is a $\s$\=/field with $\s=\{\s_1,\s_2\}$, and consider the $\s$\=/algebraic group $H$ over $k$ such that for any $k$\=/$\s$\=/algebra $R$, 
        $H(R)=\{h\in R\ |\ \s_1(h)=0\}$.
    This is represented by $k\{H\}=k\{y\}/[\s_1(y)]$.
\end{example}

\begin{example}\label[example]{ex: G first def}
    Any set of $\s$\=/polynomials of the form $f-1$, where $f$ is a monomial, defines a multiplicative $\s$\=/algebraic group. For example, suppose that $k$ is a $\s$\=/field with $\s=\{\s_1,\s_2\}$, and consider the $\s$\=/algebraic group $G$ over $k$ such that for any $k$\=/$\s$\=/algebra $R$,
        $G(R)=\{g\in R^{\times}\ |\ \s_2(g)=1\}$.
    Then $G$ is represented by $k\{G\}=k\{x,x^{-1}\}/[\s_2(x)-1]$.
\end{example}

\begin{example}\label[example]{ex: H rtimes G first def}
Suppose that $k$ is a $\s$\=/field with $\s=\{\s_1,\s_2\}$.
    Notice that the $\s$\=/algebraic group $G$ from \Cref{ex: G first def} acts on the $\s$\=/algebraic group $H$ from \Cref{ex: H first def} via \begin{align*}
        G\times H\rightarrow H,\ (g,h)\mapsto gh.
    \end{align*}
    Therefore, we can form the semi-direct product $H\rtimes G$, where the underlying $\s$\=/variety is $H\times G$, and the multiplication morphism is 
    \begin{align*}
    (H\rtimes G)\times (H\rtimes G)\rightarrow H\rtimes G,\ (h_1,g_1)\cdot (h_2,g_2)=(h_1+g_1h_2,g_1g_2).
    \end{align*}
    Then $k\{H\rtimes G\}=k\{x,x^{-1},y\}/[\s_2(x)-1,\s_1(y)]$ is its representing $k$\=/$\s$\=/algebra.
\end{example}

Similarly to how the representing $k$\=/algebra of an algebraic group over $k$ is a $k$\=/Hopf algebra, we will see that the representing $k$\=/$\s$\=/algebra has the structure of a $k$\=/$\s$\=/Hopf algebra. A \textbf{$k$\=/$\s$\=/Hopf algebra} is a $k$\=/$\s$\=/algebra that is also a $k$\=/Hopf algebra such that the difference and Hopf structures are compatible. That is, the $k$\=/Hopf algebra morphisms are morphisms of $k$\=/$\s$\=/algebras. A \textbf{$k$\=/$\s$\=/Hopf subalgebra} of a $k$\=/$\s$\=/Hopf algebra is a $k$\=/Hopf subalgebra that is also a $k$\=/$\s$\=/subalgebra. A \textbf{$\s$\=/Hopf ideal} of a $k$\=/$\s$\=/Hopf algebra is a $\s$\=/ideal that is also a Hopf ideal. A morphism of $k$\=/$\s$\=/Hopf algebras is a morphism of $k$\=/$\s$\=/algebras that is also a morphism of $k$\=/Hopf algebras. We denote the $k$\=/Hopf structure maps on a $k$\=/$\s$\=/Hopf algebra $A$ by $\Delta_A\colon A\rightarrow A\otimes_k A$, $\epsilon_A\colon A\rightarrow k$ and $S_A\colon A\rightarrow A$, dropping the subscript $A$ where the $k$\=/$\s$\=/Hopf algebra is obvious. For more background on Hopf algebras, see \cite{sweedler1969hopf}. An explanation of their duality to algebraic groups can be found in \cite[Section 1.4]{waterhouse2012introduction}. 

\begin{proposition}\label[proposition]{prop: groups and hopf algebra}
    A $\s$\=/variety $G$ over $k$ is a $\s$\=/algebraic group if and only if its representing $k$\=/$\s$\=/algebra $k\{G\}$ is a $k$\=/$\s$\=/Hopf algebra.
\end{proposition}
\begin{proof}
See \cite[Remark 2.3]{wibmer2022finiteness} for the ordinary case and \cite[Proposition 4.6]{mcgrath2026dimension} for the partial case.
\end{proof}

More generally, a functor from $k$\=/$\s$\=/$\operatorname{Alg}$ to $\operatorname{Sets}$ is a $\s$\=/algebraic group over $k$ if and only if it is isomorphic to $\Hom_{k\text{-}\s\text{-}\operatorname{Alg}}(A,-)$ for a finitely $\s$\=/generated $k$\=/$\s$\=/Hopf algebra $A$.

    A \textbf{$\s$\=/closed subgroup} $H$ of a $\s$\=/algebraic group $G$ is a $\s$\=/closed $\s$\=/subvariety of $G$ such that for each $k$\=/$\s$\=/algebra $R$, $H(R)$ is a subgroup of $G(R)$. Equivalently, 
    a $\s$\=/closed $\s$\=/subvariety $H$ of a $\s$\=/algebraic group $G$ is a $\s$\=/closed subgroup if and only if its defining ideal $\I(H)\subseteq k\{G\}$ is a $\s$\=/Hopf ideal of $k\{G\}$. That is, $\s$\=/closed subgroups of $G$ correspond to $\s$\=/Hopf ideals of $k\{G\}$.
    For more explanation on this duality see \cite[Lemma 2.4]{wibmer2022finiteness} for the ordinary case and \cite[Proposition 4.7]{mcgrath2026dimension} for the partial case.
    
Suppose that $G$ and $H$ are $\s$\=/algebraic groups over $k$. A morphism $\phi\colon G\rightarrow H$ of the underlying $\s$\=/varieties is a morphism of $\s$\=/algebraic groups if and only if the dual morphism $\phi^*\colon k\{H\}\rightarrow k\{G\}$ is a morphism of $k$\=/$\s$\=/Hopf algebras \cite[Corollary 4.8]{mcgrath2026dimension}. 
If $\phi\colon G\rightarrow H$ is a morphism of $\s$\=/algebraic groups, the image $\phi(G)$ is a $\s$\=/closed subgroup of $H$, and for a $\s$\=/closed subgroup $H'$ of $H$, the inverse image $\phi^{-1}(H')$ is a $\s$\=/closed subgroup of $G$.

Similarly to how we can perform base change on an algebraic group, we can do this for a $\s$\=/algebraic group. Suppose that $G$ is a $\s$\=/algebraic group over a $\s$\=/field $k$, and $k\rightarrow K$ is a morphism of $\s$\=/fields. Then any $K$\=/$\s$\=/algebra can be considered as a $k$\=/$\s$\=/algebra, and hence we can consider the functor $G_K$ from $K$\=/$\s$\=/$\operatorname{Alg}$ to sets such that $G_K(R)=G(R)$ for any $K$\=/$\s$\=/algebra $R$. $G_K$ is a $\s$\=/algebraic group over $K$ represented by the $K$\=/$\s$\=/Hopf algebra $K\{G_K\}=k\{G\}\otimes_k K$, called the $\s$\=/algebraic group \textbf{obtained from $G$ by base change via $k\rightarrow K$}. In particular, if $K$ is a $\s$\=/field extension of $k$, we call $G_K$ the $\s$\=/algebraic group obtained by base extension.
If $\tau\colon k\rightarrow k$ is an endomorphism, denote by ${^\tau}G$ the $\s$\=/algebraic group obtained from $G$ by base change via $\tau\colon k\rightarrow k$. Again we have that if $\tau_1, \tau_2\colon k\rightarrow k$ are commuting endomorphisms, then ${^{\tau_1}}({^{\tau_2}}G)={^{\tau_1\tau_2}}G={^{\tau_2}}({^{\tau_1}}G)$. 
We will see (\Cref{lem: dimension preserved after base change}) that similarly to how base change doesn't change the dimension of an algebraic group, it doesn't change the notions of difference dimension which we will introduce.

For a $\s$\=/polynomial $f\in k\{y_1,\dots,y_s\}$ and an endomorphism $\tau\colon k\rightarrow k$, denote by ${^\tau}f$ the polynomial obtained from $f$ by applying $\tau$ to each of its coefficients. Then similarly to the case for algebraic groups, if $G\cong \mathbb{V}_F$ for some $F\subseteq k\{y_1,\dots,y_s\}$, then ${^\tau}G\cong \mathbb{V}_{^\tau F}$, where ${^\tau}F=\{{^\tau}f \ |\ f\in F\}$.  

We now introduce an example of a morphism between a $\s$\=/algebraic group, and a $\s$\=/algebraic group obtained from it by base change. These morphisms will help to characterise a class of $\s$\=/algebraic groups (see \Cref{lem: morphism quotient sj reduced}).

\begin{example}\label[example]{ex: tau morphism}
    Let $G$ be a $\s$\=/algebraic group over $k$ and let $\tau\in T_\s$. For any $k$\=/$\s$\=/algebra $R$ and $g\in G(R)$, if $f(g)=0$, then ${^\tau}f(\tau(g))=\tau(f(g))=0$, so $\tau(g)\in ({^\tau}G)(R)$. That is, there is a morphism \begin{align}\label{eq: tau from G to tauG}
        \tau\colon G\rightarrow {^\tau}G,\ g\mapsto \tau(g)
    \end{align}
    of $\s$\=/algebraic groups over $k$.
    The $\s$\=/algebraic group ${^\tau}G$ is represented by $k\{{^\tau}G\}=k\{G\}\otimes_k k$, where the tensor product is formed using $\tau\colon k\rightarrow k$ on the right hand side, considered as a $k$\=/$\s$\=/algebra via $\lambda\mapsto 1\otimes \lambda$. Then the dual morphism to (\ref{eq: tau from G to tauG}) is the morphism \begin{align*}
        \tau^* \colon k\{G\}\otimes_k k\rightarrow k\{G\},\ f\otimes\lambda\mapsto \lambda \tau(f) 
    \end{align*}
    of $k$\=/$\s$\=/Hopf algebras. 

    For any $\s$\=/polynomial $f\in k^\tau\{y_1,\dots,y_s\}$, the coefficients of $f$ are fixed by $\tau$ and hence $f={^\tau}f$. Suppose that $G_0$ is a $\s$\=/algebraic group over $k^\tau$, that is, $G_0\cong\mathbb{V}_F$ for some $F\subseteq k^{\tau}\{y_1,\dots,y_s\}$. One can consider $G=(G_0)_k$, the $\s$\=/algebraic group over $k$ obtained from $G_0$ by base change via $k^\tau\hookrightarrow k$. Notice that $G=\mathbb{V}_F$ where now we consider $F\subseteq k\{y_1,\dots, y_s\}$. Since ${^\tau}F=F$, we can identify $G=\mathbb{V}_F$ with ${^{\tau}}G=\mathbb{V}_{^\tau F}$, and the morphism (\ref{eq: tau from G to tauG}) can be considered as a morphism $\tau\colon G\rightarrow G$ of $\s$\=/algebraic groups.
\end{example}

If $\G$ is an algebraic group over a $\s$\=/field $k$, then the $\s$\=/variety $\sk\G$ whose existence is proven in \Cref{prop: skX variet} is a $\s$\=/algebraic group over $k$.

\begin{example}
    Recall the general linear algebraic group $\operatorname{GL}_s$ introduced in \Cref{ex: gen lin grp}. The corresponding general linear $\s$\=/algebraic group $\sk \operatorname{GL}_s$ is the functor that takes a $k$\=/$\s$\=/algebra $R$ and returns the set of $s\times s$ invertible matrices with entries in $R$. It is represented by the $k$\=/$\s$\=/Hopf algebra $k\{\sk\operatorname{GL}_s\}=k\{X,y\}/[\det(X)y-1]$, where $X=(x_{i,j})_{1\leq i,j\leq s}$. 
\end{example}

In the introduction, we considered the $\s$\=/closed subgroup $G$ of $\sk\operatorname{GL}_s$ such that for each $k$\=/$\s$\=/algebra $R$, $G(R)=\{g\in (\sk\operatorname{GL}_s)(R)\ |\ \s_1(g)=g\}$. 
The equation $\s_1(g)=g$ only makes sense due to the fact that $\sk\operatorname{GL}_s$ can be considered as a $\s$\=/algebraic group over $k$ obtained by base change from a $\s$\=/algebraic group over $k^{\s_1}$ via $k{^{\s_1}}\hookrightarrow k$ (see the discussion in \Cref{ex: tau morphism}).
We now introduce a class of $\s$\=/algebraic groups generalising this example. 

\begin{example}\label[example]{ex: intro of fixed subgroup}
    Let $\tau\in T_\s$ and let $\G$ be an algebraic group over $k$ such that $\G=(\G_0)_k$, where $\G_0$ is an algebraic group over $k^\tau$. Then $\sk\G$ is a $\s$\=/algebraic group over $k$, such that $\sk\G=([\s]_{k^\tau}\G_0)_k$, and $[\s]_{k^\tau}\G_0$ is a $\s$\=/algebraic group over $k^{\tau}$. That is, there is a morphism \begin{align*}
    \tau\colon \sk\G\rightarrow\sk\G,\ g\mapsto \tau(g)
\end{align*}
of $\s$\=/algebraic groups (see discussion in \Cref{ex: tau morphism}). In particular, for any $\gamma\in T_\s$, we can identify ${^\gamma}\G$ with ${^{\tau\gamma}}\G$.
We can consider the $\s$\=/closed subgroup $G$ of $\sk\G$ such that for a $k$\=/$\s$\=/algebra $R$,\begin{align*}
        G(R)=\{g\in (\sk\G)(R)\ |\ \tau(g)=g\}.
    \end{align*}
In particular, when $\tau=\id$, $G=\sk\G$. We will see throughout this article, that with various assumptions on $\G$ and $k$, the $\s$\=/algebraic group $G$ has many desirable properties. 
    \end{example}

For an algebraic group $\G$ over $k$, the way that the $k$\=/$\s$\=/Hopf algebra $k\{\sk\G\}=\sk (k[\G])$ is constructed (see the proof of \Cref{lem: universal property}) produces a rich structure on the $\s$\=/algebraic group $\sk\G$. For each $\tau\in T_\s$, notice that ${^\tau}k[\G]=k[\G]\otimes_k k$, where we use $\tau\colon k\rightarrow k$ on the right hand side, is the representing $k$\=/Hopf algebra for the algebraic group ${^\tau}\G$ obtained from $\G$ by base change via $\tau\colon k\rightarrow k$. 
Then for each $i\in\mathbb{N}$,  \begin{align*}
    \big(k[\G]\big)[i]=\bigotimes_{\tau\in T_\s[i]}{^\tau}k[\G]
\end{align*} is the representing $k$\=/algebra for the algebraic group \begin{align}\label{eq: alg G[i]}
    \G[i]=\prod_{\tau\in T_\s[i]}{^\tau}\G
\end{align}
over $k$. Then the representing $k$\=/$\s$\=/Hopf algebra for $\sk\G$ is \begin{align*}
    k\{\sk\G\}=\sk\big(k[\G]\big)=\bigcup_{i\in\mathbb{N}}\big(k[\G]\big)[i].
\end{align*}
See \cite[Section 4.2]{mcgrath2026dimension} for more details on these constructions.

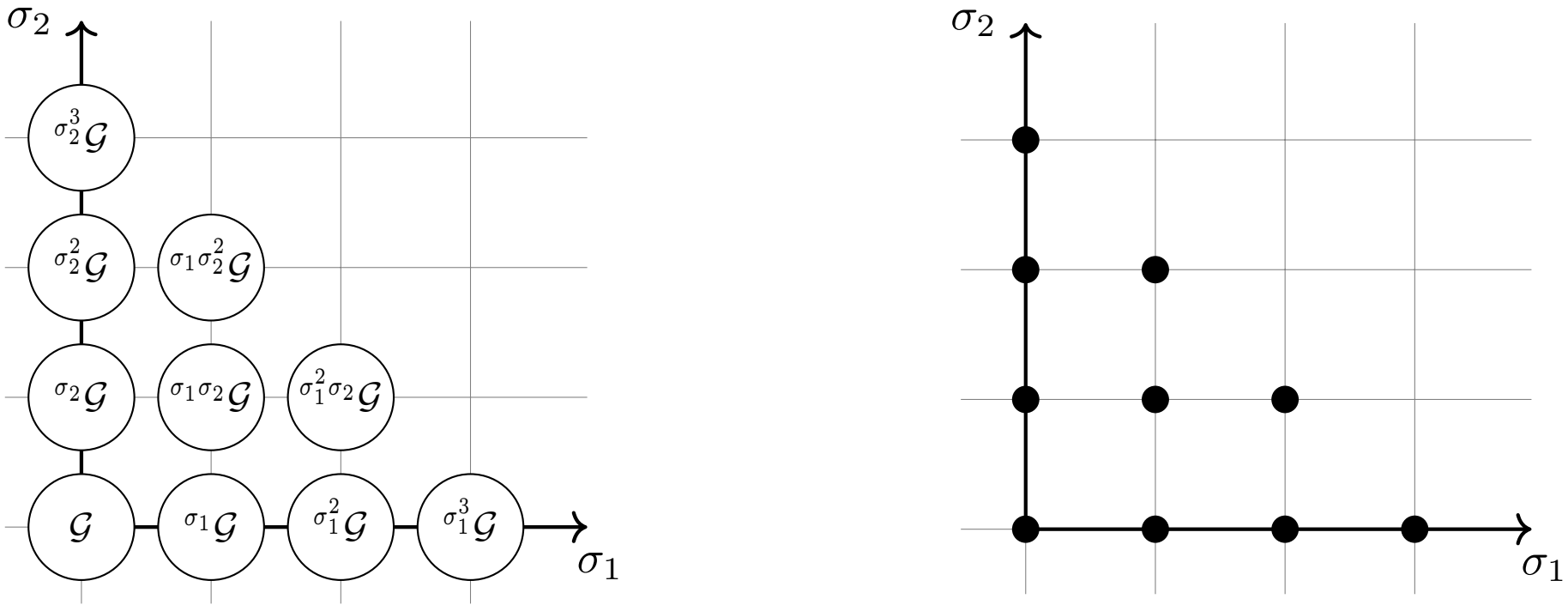
\begin{figure}[!htbp]
\centering
\begin{subfigure}[b]{0.45\textwidth}
\centering
\centering
\begin{tikzpicture}
\draw[step=1cm,gray,very thin] (-0.59,-0.59) grid (3.9,3.9);
\draw[thick,->] (0,0) -- (3.9,0);
\node at (4,-0.3) {$\s_1$};
\draw[thick,->] (0,0) -- (0,3.9);
\node at (-0.4,3.9) {$\s_2$};
\node[fill,circle,radius=0.4cm,inner sep=0pt,white] at (0,0) {\footnotesize ${^{\s_1\s_2}}\G$};
\node[draw,circle,radius=0.4cm,inner sep=0pt,black] at (0,0) {\footnotesize \textcolor{white}{${^{\s_1\s_2}}\G$}};
\node at (0,0) { \footnotesize $\G$};
\node[fill,circle,radius=0.4cm,inner sep=0pt,white] at (1,0) {\footnotesize ${^{\s_1\s_2}}\G$};
\node[draw,circle,radius=0.4cm,inner sep=0pt,black] at (1,0) {\footnotesize \textcolor{white}{${^{\s_1\s_2}}\G$}};
\node at (1,0) {\footnotesize\scalebox{.75}[1.0]{$^{\s_1}$}$\G$};
\node[fill,circle,radius=0.4cm,inner sep=0pt,white] at (2,0) {\footnotesize ${^{\s_1\s_2}}\G$};
\node[draw,circle,radius=0.4cm,inner sep=0pt,black] at (2,0) {\footnotesize \textcolor{white}{${^{\s_1\s_2}}\G$}};
\node at (2,0.057) {\footnotesize\scalebox{.75}[1.0]{$^{\s_1^2}$}$\G$};
\node[fill,circle,radius=0.4cm,inner sep=0pt,white] at (3,0) {\footnotesize ${^{\s_1\s_2}}\G$};
\node[draw,circle,radius=0.4cm,inner sep=0pt,black] at (3,0) {\footnotesize \textcolor{white}{${^{\s_1\s_2}}\G$}};
\node at (3,0.057) {\footnotesize\scalebox{.75}[1.0]{$^{\s_1^3}$}$\G$};
\node[fill,circle,radius=0.4cm,inner sep=0pt,white] at (0,1) {\footnotesize ${^{\s_1\s_2}}\G$};
\node[draw,circle,radius=0.4cm,inner sep=0pt,black] at (0,1) {\footnotesize \textcolor{white}{${^{\s_1\s_2}}\G$}};
\node at (0,1) {\footnotesize\scalebox{.75}[1.0]{$^{\s_2}$}$\G$};
\node[fill,circle,radius=0.4cm,inner sep=0pt,white] at (1,1) {\footnotesize ${^{\s_1\s_2}}\G$};
\node[draw,circle,radius=0.4cm,inner sep=0pt,black] at (1,1) {\footnotesize \textcolor{white}{${^{\s_1\s_2}}\G$}};
\node at (1,1) {\footnotesize\scalebox{.75}[1.0]{$^{\s_1\s_2}$}$\G$};
\node[fill,circle,radius=0.4cm,inner sep=0pt,white] at (2,1) {\footnotesize ${^{\s_1\s_2}}\G$};
\node[draw,circle,radius=0.4cm,inner sep=0pt,black] at (2,1) {\footnotesize \textcolor{white}{${^{\s_1\s_2}}\G$}};
\node at (2,1.057) {\footnotesize\scalebox{.75}[1.0]{$^{\s_1^2\s_2}$}$\G$};
\node[fill,circle,radius=0.4cm,inner sep=0pt,white] at (0,2) {\footnotesize ${^{\s_1\s_2}}\G$};
\node[draw,circle,radius=0.4cm,inner sep=0pt,black] at (0,2) {\footnotesize \textcolor{white}{${^{\s_1\s_2}}\G$}};
\node at (0,2.057) {\footnotesize\scalebox{.75}[1.0]{$^{\s_2^2}$}$\G$};
\node[fill,circle,radius=0.4cm,inner sep=0pt,white] at (1,2) {\footnotesize ${^{\s_1\s_2}}\G$};
\node[draw,circle,radius=0.4cm,inner sep=0pt,black] at (1,2) {\footnotesize \textcolor{white}{${^{\s_1\s_2}}\G$}};
\node at (1,2.057) {\footnotesize\scalebox{.75}[1.0]{$^{{\s_1}\s_2^2}$}$\G$};
\node[fill,circle,radius=0.4cm,inner sep=0pt,white] at (0,3) {\footnotesize ${^{\s_1\s_2}}\G$};
\node[draw,circle,radius=0.4cm,inner sep=0pt,black] at (0,3) {\footnotesize \textcolor{white}{${^{\s_1\s_2}}\G$}};
\node at (0,3.057) {\footnotesize\scalebox{.75}[1.0]{$^{\s_2^3}$}$\G$};
\end{tikzpicture}
\caption{Dots Correspond to ${^\tau}\G$ for some $\tau\in T_\s$}
\label{fig: describing figures}
\end{subfigure}
\begin{subfigure}[b]{0.45\textwidth}
\centering
\begin{tikzpicture}
\draw[step=1cm,gray,very thin] (-0.5,-0.5) grid (3.9,3.9);
\node at (4,-0.35) {\textcolor{white}{g}};
\draw[thick,->] (0,0) -- (3.9,0);
\node at (4,-0.3) {$\s_1$};
\draw[thick,->] (0,0) -- (0,3.9);
\node at (-0.4,3.9) {$\s_2$};
\fill (0,0) circle(3pt);
\fill (1,0) circle(3pt) (0,1) circle(3pt);
\fill (2,0) circle(3pt) (1,1) circle(3pt) (0,2) circle(3pt);
\fill [radius=3pt] (3,0) circle[] (2,1) circle[] (1,2) circle[] (0,3) circle[];
\end{tikzpicture}
\caption{Visualising $\G[3]$ when $n=2$}
\label{fig: g3 when n=2 example}
\end{subfigure}
\caption{Explaining Visualisation Diagrams}
\end{figure}

Throughout \cite{mcgrath2026dimension}, diagrams such as \Cref{fig: g3 when n=2 example} are used to visualise various constructions with algebraic groups and $\s$\=/algebraic groups in the two endomorphism case. 
 A dot on a particular part of the grid means this construction has information in this given ${^\tau}\G$ (see \Cref{fig: describing figures}), and a $1$ (or $0$, for an additive algebraic group $\G$) would mean that the projection of this construction to the ${^\tau}\G$ component is $1_{^\tau\G}$ ($0_{^\tau\G}$) (see \Cref{fig: zariskis H example}). In other places, 
 such as \Cref{fig: zariskis G example}, to visualise the $i$-th order Zariski closure $G[i]$ of a $\s$\=/algebraic group $G$ in $\G$, we label the ${^\tau}\G$ entry of $G[i]$ by $g_\tau$ to clearly show for which $\tau\in T_\s$ the projections of $G[i]$ onto ${^\tau}\G$ are equal. 
 For more explanation and examples of these diagrams, see \cite[Section 4.2]{mcgrath2026dimension}.

 The construction of $\sk\G$ is compatible with base change. That is, if $k\rightarrow K$ is a morphism of $\s$\=/fields and $\G$ is an algebraic group over $k$, then $[\s]_K(\G_K)=(\sk\G)_K$.

\begin{example}
Consider the additive and multiplicative algebraic groups $\mathbb{G}_a$ and $\mathbb{G}_m$ over a $\s$\=/field $k$. Then for a $k$\=/$\s$\=/algebra $R$, $(\sk\mathbb{G}_a)(R)=\mathbb{G}_a(R^\#)=R$ and $(\sk\mathbb{G}_m)(R)=\mathbb{G}_m(R^\#)=R^\times$. In particular,     \begin{align*}
            k\bigl[\mathbb{G}_a[i]\bigr]=k\bigl[\{\tau(y)\ |\ \tau\in T_\s[i]\}\bigr] \text{ and }k\bigl[\mathbb{G}_m[i]\bigr]=k\bigl[\{\tau(x),\tau(x^{-1})\ |\ \tau\in T_\s[i]\}\bigr]
        \end{align*}
        for each $i\in \mathbb{N}$. Notice that $\mathbb{G}_a[i]\cong (\mathbb{G}_a)^{|T_\s[i]|}$ and similarly $\mathbb{G}_m[i]\cong (\mathbb{G}_m)^{|T_\s[i]|}$ for each $i\in\mathbb{N}$. Clearly $k\{\sk\mathbb{G}_a\}=k\{y\}$ and $k\{\sk\mathbb{G}_m\}=k\{x,x^{-1}\}$.
\end{example}

That is, algebraic groups over $\s$\=/fields provide a wealth of examples of $\s$\=/algebraic groups with very rich structure, and a notion of an order on the $k$\=/$\s$\=/Hopf algebra $k\{\sk\G\}$. We now see that we can use this class of $\s$\=/algebraic groups to study a general $\s$\=/algebraic group.

\begin{proposition}\label[proposition]{prop: embedding into GLs}
    Any $\s$\=/algebraic group $G$ over $k$ is isomorphic to a $\s$\=/closed subgroup of $\sk\operatorname{GL}_s$ for some $s\geq 1$.
\end{proposition}
\begin{proof}
    See \cite[Proposition 2.16]{wibmer2022finiteness} for the ordinary case and \cite[Proposition 4.13]{mcgrath2026dimension} for the partial case.
\end{proof}

We would like to `split' up a general $\s$\=/algebraic group into algebraic groups the way that we can `split' $\sk\G$ into $(\G[i])_{i\in\mathbb{N}}$.

\begin{definition}\label[definition]{def: zariski closures}
    Let $G$ be a $\s$\=/algebraic group over $k$, so $G$ is a $\s$\=/closed subgroup of $\sk\G$ for some algebraic group $\G$ over $k$. That is, $G$ is defined by a $\s$\=/Hopf ideal $\I(G)\subseteq k\{\sk\G\}=\cup_{i\in\mathbb{N}}k[\G[i]]$. For each $i\in\mathbb{N}$, let $G[i]$ be the closed subgroup of $\G[i]$ defined by \begin{align*}
        \I(G[i])=\I(G)\cap k[\G[i]].
    \end{align*}
    We call the sequence $(G[i])_{i\in\mathbb{N}}$ the \textbf{Zariski closures} of $G$ in $\G$, and the algebraic group $G[i]$ the \textbf{$i$-th order Zariski closure} of $G$ in $\G$.
\end{definition}

\begin{example}\label[example]{ex: zariskis}
    The $\s$\=/algebraic groups $H$ and $G$ introduced in \Cref{ex: H first def,ex: G first def} are $\s$\=/closed subgroups of $\sk\mathbb{G}_a$ and $\sk\mathbb{G}_m$ respectively. Then \begin{align*}
        \I(H[0])&=(0)\subseteq k[y], \text{ and}\\
        \I(H[i])&=[\s_1(y)]\cap k\bigl[\{\tau(y)\ |\ \tau\in T_\s[i]\}\bigr]=\bigl(\{\tau(\s_1(y))\ |\ \tau\in T_\s[i-1]\}\bigr) &&\text{for $i\geq 1$}
    \end{align*}
    are the defining ideals for the Zariski closures of $H$ in $\mathbb{G}_a$. See \Cref{fig: zariskis H example} for a visualisation of $H[0]$, $H[1]$ and $H[2]$. 
    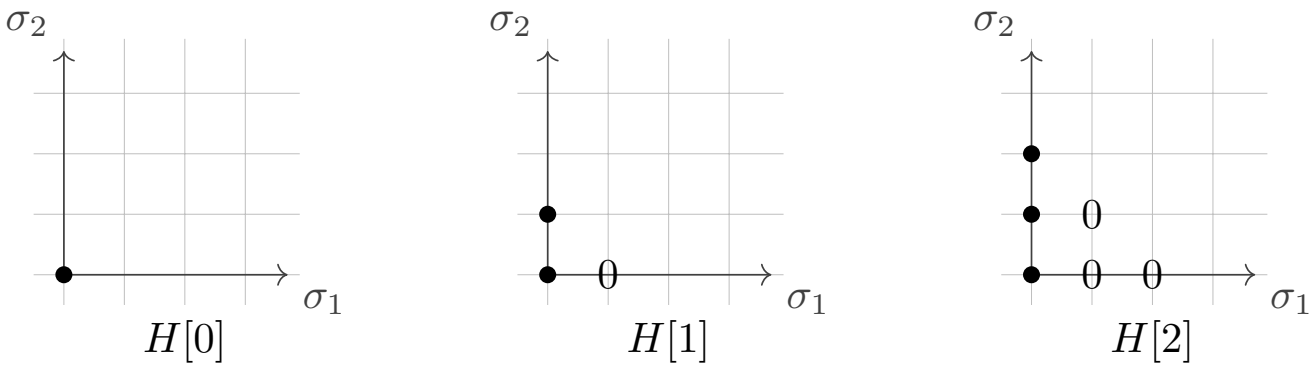
\begin{figure}[!htbp]
    \centering
    \scalebox{0.8}{
        \begin{tikzpicture}
        \draw[step=0.5cm,lightgray,very thin] (-4.25,-0.25) grid (-2.05,1.95);
\draw[darkgray,->] (-4,0) -- (-2.15,0) node[anchor=north west] {$\s_1$};
\draw[darkgray,->] (-4,0) -- (-4,1.85) node[anchor=south east] {$\s_2$};
\fill (-4,0) circle(2pt);
\node at (-3,-0.55) {$H[0]$};
\draw[step=0.5cm,lightgray,very thin] (-0.25,-0.25) grid (1.95,1.95);
\draw[darkgray,->] (0,0) -- (1.85,0) node[anchor=north west] {$\s_1$};
\draw[darkgray,->] (0,0) -- (0,1.85) node[anchor=south east] {$\s_2$};
\fill (0,0) circle(2pt) (0,0.5) circle(2pt);
\node(a) at (0.5,0) {0};
\node at (1,-0.55) {$H[1]$};
\draw[step=0.5cm,lightgray,very thin] (3.75,-0.25) grid (5.95,1.95);
\draw[darkgray,->] (4,0) -- (5.85,0) node[anchor=north west] {$\s_1$};
\draw[darkgray,->] (4,0) -- (4,1.85) node[anchor=south east] {$\s_2$};
\fill (4,0) circle(2pt) (4,0.5) circle(2pt) (4,1) circle(2pt);
\node(a) at (4.5,0) {0};
\node(b) at ([xshift=0.5cm]$(a)$) {0};
\node(c) at ([yshift=0.5cm]$(a)$) {0};
\node at (5,-0.55) {$H[2]$};
\end{tikzpicture}}
\caption{\Cref{ex: zariskis}: Visualising the Zariski closures of $H$ in $\mathbb{G}_a$}
\label{fig: zariskis H example}
\end{figure}
    Notice that for each $i\in\mathbb{N}$, $H[i]\cong \mathbb{G}_a^{i+1}$. 
    Similarly, one can see that the $i$-th order Zariski closure $G[i]$ of $G$ in $\mathbb{G}_m$ is isomorphic to $\mathbb{G}_m^{i+1}$. 
\end{example}

\begin{example}\label[example]{ex: fixed subgroup zariskis}
Let $\tau\in T_\s$ and let $\G$ be an algebraic group over $k$ such that $\G=(\G_0)_k$, where $\G_0$ is an algebraic group over $k^\tau$. 
Consider the $\s$\=/closed subgroup $G$ of $\sk\G$ such that for a $k$\=/$\s$\=/algebra $R$,\begin{align*}
        G(R)=\{g\in (\sk\G)(R)\ |\ \tau(g)=g\}
    \end{align*}
    introduced in \Cref{ex: intro of fixed subgroup}. 
    When $\tau=\id$, $G=\sk\G$, so assume that $\tau\neq \id$ and let $(G[i])_{i\in\mathbb{N}}$ be the Zariski closures of $G$ in $\G$. Let $m=\ord(\tau)\geq 1$, and let $i\geq m$. 
    An element of $G[i]$ is of the form $(g_\gamma)_{\gamma\in T_\s[i]}$ where each $g_\gamma\in {^\gamma}\G$, such that for all $\gamma\in T_\s[i-m]$, $g_\gamma=g_{\tau\gamma}$. See \Cref{fig: zariskis G example} for a visualisation of this for $n=2$, $\tau=\s_1\s_2$.
    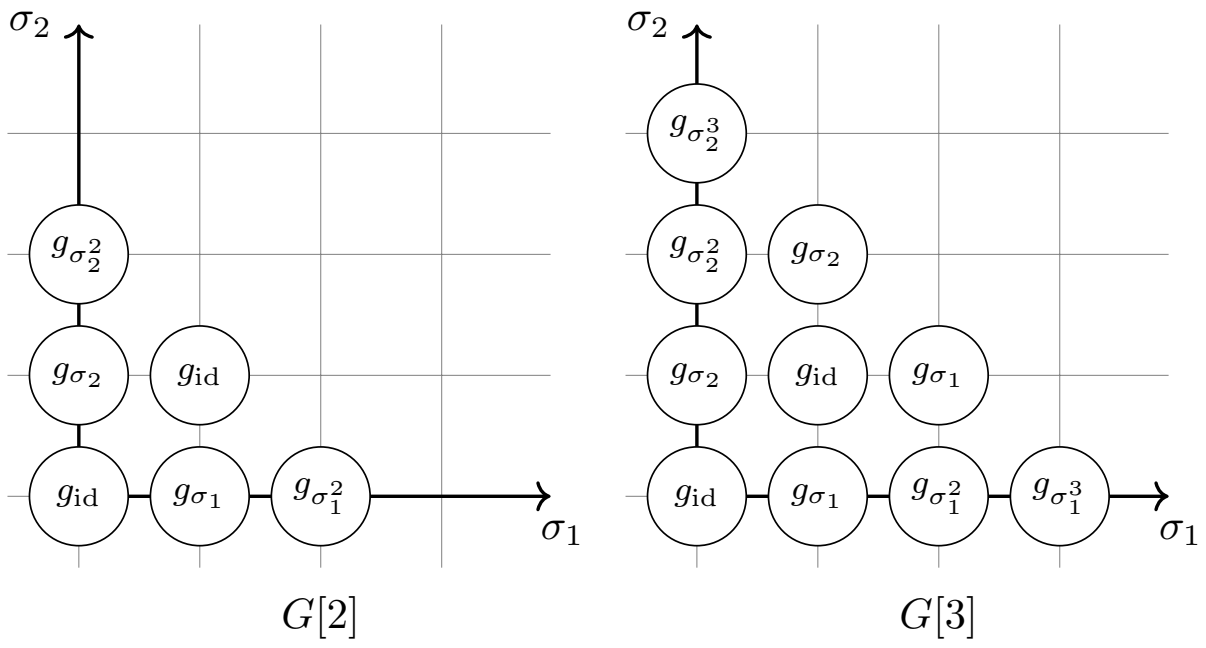
\begin{figure}[!htbp]
    \centering
    \scalebox{0.8}{
\begin{tikzpicture}
\draw[step=1cm,gray,very thin] (-0.59,-0.59) grid (3.9,3.9);
\draw[thick,->] (0,0) -- (3.9,0);
\node at (4,-0.3) {$\s_1$};
\draw[thick,->] (0,0) -- (0,3.9);
\node at (-0.4,3.9) {$\s_2$};
\node[fill,circle,radius=0.4cm,inner sep=0pt,white] at (0,0) {\footnotesize ${^{\s_1\s_2}}\G$};
\node[draw,circle,radius=0.4cm,inner sep=0pt,black] at (0,0) {\footnotesize \textcolor{white}{${^{\s_1\s_2}}\G$}};
\node at (0,0) { \footnotesize $g_{\id}$};
\node[fill,circle,radius=0.4cm,inner sep=0pt,white] at (1,0) {\footnotesize ${^{\s_1\s_2}}\G$};
\node[draw,circle,radius=0.4cm,inner sep=0pt,black] at (1,0) {\footnotesize \textcolor{white}{${^{\s_1\s_2}}\G$}};
\node at (1,0) {\footnotesize $g_{\s_1}$};
\node[fill,circle,radius=0.4cm,inner sep=0pt,white] at (2,0) {\footnotesize ${^{\s_1\s_2}}\G$};
\node[draw,circle,radius=0.4cm,inner sep=0pt,black] at (2,0) {\footnotesize \textcolor{white}{${^{\s_1\s_2}}\G$}};
\node at (2,0) {\footnotesize $g_{\s_1^2}$};
\node[fill,circle,radius=0.4cm,inner sep=0pt,white] at (0,1) {\footnotesize ${^{\s_1\s_2}}\G$};
\node[draw,circle,radius=0.4cm,inner sep=0pt,black] at (0,1) {\footnotesize \textcolor{white}{${^{\s_1\s_2}}\G$}};
\node at (0,1) {\footnotesize $g_{\s_2}$};
\node[fill,circle,radius=0.4cm,inner sep=0pt,white] at (1,1) {\footnotesize ${^{\s_1\s_2}}\G$};
\node[draw,circle,radius=0.4cm,inner sep=0pt,black] at (1,1) {\footnotesize \textcolor{white}{${^{\s_1\s_2}}\G$}};
\node at (1,1) {\footnotesize $g_{\id}$};
\node[fill,circle,radius=0.4cm,inner sep=0pt,white] at (0,2) {\footnotesize ${^{\s_1\s_2}}\G$};
\node[draw,circle,radius=0.4cm,inner sep=0pt,black] at (0,2) {\footnotesize \textcolor{white}{${^{\s_1\s_2}}\G$}};
\node at (0,2) {\footnotesize $g_{\s_2^2}$};
\node at (2,-1) {$G[2]$};
\end{tikzpicture}
\begin{tikzpicture}
\draw[step=1cm,gray,very thin] (-0.59,-0.59) grid (3.9,3.9);
\draw[thick,->] (0,0) -- (3.9,0);
\node at (4,-0.3) {$\s_1$};
\draw[thick,->] (0,0) -- (0,3.9);
\node at (-0.4,3.9) {$\s_2$};
\node[fill,circle,radius=0.4cm,inner sep=0pt,white] at (0,0) {\footnotesize ${^{\s_1\s_2}}\G$};
\node[draw,circle,radius=0.4cm,inner sep=0pt,black] at (0,0) {\footnotesize \textcolor{white}{${^{\s_1\s_2}}\G$}};
\node at (0,0) { \footnotesize $g_{\id}$};
\node[fill,circle,radius=0.4cm,inner sep=0pt,white] at (1,0) {\footnotesize ${^{\s_1\s_2}}\G$};
\node[draw,circle,radius=0.4cm,inner sep=0pt,black] at (1,0) {\footnotesize \textcolor{white}{${^{\s_1\s_2}}\G$}};
\node at (1,0) {\footnotesize $g_{\s_1}$};
\node[fill,circle,radius=0.4cm,inner sep=0pt,white] at (2,0) {\footnotesize ${^{\s_1\s_2}}\G$};
\node[draw,circle,radius=0.4cm,inner sep=0pt,black] at (2,0) {\footnotesize \textcolor{white}{${^{\s_1\s_2}}\G$}};
\node at (2,0) {\footnotesize $g_{\s_1^2}$};
\node[fill,circle,radius=0.4cm,inner sep=0pt,white] at (3,0) {\footnotesize ${^{\s_1\s_2}}\G$};
\node[draw,circle,radius=0.4cm,inner sep=0pt,black] at (3,0) {\footnotesize \textcolor{white}{${^{\s_1\s_2}}\G$}};
\node at (3,0) {\footnotesize $g_{\s_1^3}$};
\node[fill,circle,radius=0.4cm,inner sep=0pt,white] at (0,1) {\footnotesize ${^{\s_1\s_2}}\G$};
\node[draw,circle,radius=0.4cm,inner sep=0pt,black] at (0,1) {\footnotesize \textcolor{white}{${^{\s_1\s_2}}\G$}};
\node at (0,1) {\footnotesize $g_{\s_2}$};
\node[fill,circle,radius=0.4cm,inner sep=0pt,white] at (1,1) {\footnotesize ${^{\s_1\s_2}}\G$};
\node[draw,circle,radius=0.4cm,inner sep=0pt,black] at (1,1) {\footnotesize \textcolor{white}{${^{\s_1\s_2}}\G$}};
\node at (1,1) {\footnotesize $g_{\id}$};
\node[fill,circle,radius=0.4cm,inner sep=0pt,white] at (2,1) {\footnotesize ${^{\s_1\s_2}}\G$};
\node[draw,circle,radius=0.4cm,inner sep=0pt,black] at (2,1) {\footnotesize \textcolor{white}{${^{\s_1\s_2}}\G$}};
\node at (2,1) {\footnotesize $g_{\s_1}$};
\node[fill,circle,radius=0.4cm,inner sep=0pt,white] at (0,2) {\footnotesize ${^{\s_1\s_2}}\G$};
\node[draw,circle,radius=0.4cm,inner sep=0pt,black] at (0,2) {\footnotesize \textcolor{white}{${^{\s_1\s_2}}\G$}};
\node at (0,2) {\footnotesize $g_{\s_2^2}$};
\node[fill,circle,radius=0.4cm,inner sep=0pt,white] at (1,2) {\footnotesize ${^{\s_1\s_2}}\G$};
\node[draw,circle,radius=0.4cm,inner sep=0pt,black] at (1,2) {\footnotesize \textcolor{white}{${^{\s_1\s_2}}\G$}};
\node at (1,2) {\footnotesize $g_{\s_2}$};
\node[fill,circle,radius=0.4cm,inner sep=0pt,white] at (0,3) {\footnotesize ${^{\s_1\s_2}}\G$};
\node[draw,circle,radius=0.4cm,inner sep=0pt,black] at (0,3) {\footnotesize \textcolor{white}{${^{\s_1\s_2}}\G$}};
\node at (0,3) {\footnotesize $g_{\s_2^3}$};
\node at (2,-1) {$G[3]$};
\end{tikzpicture}}
\caption{\Cref{ex: intro of fixed subgroup}: Visualising the Zariski closures of $G$ in $\G$ with $\tau=\s_1\s_2$}
\label{fig: zariskis G example}
\end{figure}
\end{example}

If $G$ is a $\s$\=/algebraic group and $(G[i])_{i\in\mathbb{N}}$ are its Zariski closures in some algebraic group $\G$ over $k$, then for each $i\in\mathbb{N}$ and each $1\leq j\leq n$, \begin{align*}
    \I(G[i])\subseteq \I(G[i+1]),\ \s_j\big(\I(G[i])\big)\subseteq \I(G[i+1]).
\end{align*}
The chain $\I(G[0])\subseteq \I(G[1])\subseteq \cdots$ is unlikely to become an equality, but we do have the following \textbf{ideal generation property}, that is, at some point, there is no truly `new' information in the chain.

\begin{theorem}\label{the: ideal gen prop}
    Let $G$ be a $\s$\=/closed subgroup of $\sk\G$ for some algebraic group $\G$ over $k$, and let $(G[i])_{i\in\mathbb{N}}$ be the Zariski closures of $G$ in $\G$. Then for large $i\in\mathbb{N}$, \begin{align*}
        \I(G[i+1])=\bigl(\I(G[i]),\s_1(\I(G[i])),\dots,\s_n(\I(G[i]))\bigr).
    \end{align*}
\end{theorem}
\begin{proof}
    See \cite[Corollary 4.2]{wibmer2022finiteness} for the ordinary case and \cite[Theorem 7.4]{mcgrath2026dimension} for the partial case.
\end{proof}

The duality between $\s$\=/Hopf ideals and $\s$\=/algebraic groups means that we have the following corollary to \Cref{the: ideal gen prop}, which in turn gives us a descending chain condition for $\s$\=/algebraic groups.

\begin{corollary}\label[corollary]{cor: hopf ideal fin gen}
    Any $\s$\=/Hopf ideal of a finitely $\s$\=/generated $k$\=/$\s$\=/Hopf algebra is finitely $\s$\=/generated.
\end{corollary}

\begin{corollary}\label[corollary]{cor: descending chain stabilises}
    Any descending chain of $\s$\=/algebraic groups over $k$ must stabilise. 
\end{corollary}

Similarly to how a $k$\=/subalgebra of a finitely generated $k$\=/algebra need not be finitely generated, a $k$\=/$\s$\=/subalgebra of a finitely $\s$\=/generated $k$\=/$\s$\=/algebra need not be finitely $\s$\=/generated. However, a $k$\=/Hopf subalgebra of a finitely generated $k$\=/Hopf algebra is in fact finitely generated \cite[Corollary 3.11]{takeuchi1972correspondence}. We get the analogous result for $k$\=/$\s$\=/Hopf algebras.

\begin{theorem}\label{the: sub alg fin gen}
    Any $k$\=/$\s$\=/Hopf subalgebra of a finitely $\s$\=/generated $k$\=/$\s$\=/Hopf algebra is finitely $\s$\=/generated.
\end{theorem}
\begin{proof}
    See \cite[Corollary 4.5]{wibmer2022finiteness} for the ordinary case and \cite[Theorem 7.9]{mcgrath2026dimension} for the partial case.
\end{proof}

\section{Dimension Polynomials and Invariants}\label{sec: dim polys}

Here, we recall the existence of a dimension polynomial for the Zariski closures of a $\s$\=/algebraic group, and the invariants of the $\s$\=/algebraic group that arise from it. 

Let $G$ be a $\s$\=/closed subgroup of $\sk\G$ for an algebraic group $\G$ over $k$. Since each Zariski closure $G[i]$ for $i\in\mathbb{N}$ is an algebraic group, one can consider its dimension $\dim(G[i])$, which is the Krull dimension of its representing algebra $k[G[i]]$.
While the dimensions $(\dim(G[i]))_{i\in\mathbb{N}}$ do not necessarily stabilise, we do have the following result. 

\begin{theorem}\label{the: exist dim poly}
    Let $G$ be a $\s$\=/closed subgroup of $\sk\G$ for an algebraic group $\G$, and let $(G[i])_{i\in\mathbb{N}}$ be the Zariski closures of $G$ in $\G$. Then there exists a numerical polynomial $\omega(t)\in\mathbb{Q}[t]$ of degree at most $n$ such that for large enough $i\in\mathbb{N}$, $\omega(i)=\dim(G[i])$. We call $\omega(t)$ the \textbf{dimension polynomial} of $G$ with respect to $\G$.
\end{theorem}
\begin{proof}
    This follows from \Cref{the: ideal gen prop}. See \cite[Theorem 3.7]{wibmer2022finiteness} for the ordinary case and \cite[Corollary 9.6]{mcgrath2026dimension} for the partial case.
\end{proof}

Recall that a numerical polynomial is a polynomial $\omega(t)\in \mathbb{Q}[t]$ such that $\omega(i)\in\mathbb{Z}$ for large enough $i\in\mathbb{N}$. In particular, if $\omega(t)\in \mathbb{Q}[t]$ is a numerical polynomial of degree $d$, then $\omega$ can be written \begin{align}\label{numerical poly form}
         \omega(t)=\sum_{j=0}^dc_j\binom{t+j}{j}
     \end{align}
     where $c_0,\dots,c_d\in\mathbb{Z}$ are uniquely defined by $\omega(t)$, and $c_d\neq 0$ \cite[Section 1.4]{levin2008difference}. 

     While the dimension polynomial of a $\s$\=/closed subgroup $G$ of $\sk\G$ depends on the choice of the embedding $G\hookrightarrow \sk\G$, the degree and leading coefficient are invariants of the $\s$\=/algebraic group $G$ (\cite[Lemma 9.10]{mcgrath2026dimension}). We just refer to a dimension polynomial for the $\s$\=/algebraic group $G$, when either the embedding $G\hookrightarrow \sk\G$ is obvious, or it doesn't matter, and we are only interested in the degree and leading coefficient for the dimension polynomial.
     Now, we can define the difference analogues to differential type and typical differential dimension \cite[Section 2.1, page 194]{cassidy2011ajordan}, which are key tools in the Jordan\=/H\"older decomposition of a differential algebraic group.

    \begin{definition}\label[definition]{def: invariants}
    Let $G$ be a $\s$\=/algebraic group, and let $\omega(t)\in\mathbb{Q}[t]$ be a dimension polynomial for $G$. Then $\omega$ is of the form (\ref{numerical poly form}), and the integers $d,c_d\geq 0$ are invariants of $G$. If $\omega\neq 0$, then the integer $d$ is called the \textbf{difference type} ($\st(G)$) of $G$, and $c_d$ is the \textbf{typical difference dimension} ($\tsd(G)$) of $G$. Finally, we define the \textbf{difference dimension} ($\s\=/\dim(G)$) of $G$ to be $c_d$ if $d=n$, and $0$ if $d<n$. In the case where $\omega(t)=0$, we say that $\st(G)=-1$, and in this case, $\tsd(G)=\sd(G)=0$.
\end{definition}

\begin{example}\label[example]{ex: algebraic group stype}
    Let $\G$ be an algebraic group over a $\s$\=/field $k$. The Zariski closures $(\G[i])_{i\in\mathbb{N}}$ of $\sk\G$ in itself are the algebraic groups (\ref{eq: alg G[i]}). For each $i\in\mathbb{N}$, \begin{align*}
        \dim(\G[i])=\dim(\G)|T_\s[i]|=\dim(\G)\binom{i+n}{n}.
    \end{align*} 
    since for each $\tau\in T_\s[i]$, $\dim({^\tau}\G)=\dim(\G)$. That is, 
    if $\dim(\G)>0$, $\st(\sk\G)=n$ and $\sd(\sk\G)=\dim(\G)$, and if $\dim(\G)=0$, then $\st(\sk\G)=-1$.
\end{example}

In the introduction, we said that given $s\in\mathbb{N}$, the $\s$\=/closed subgroup $G$ of $\sk\operatorname{GL}_s$ such that for each $k$\=/$\s$\=/algebra $R$, $G(R)=\{g\in (\sk\operatorname{GL}_s)(R)\ |\ \s_1(g)=g\}$, has $\st(G)=n-1$ and $\tsd(G)=\dim(\operatorname{GL}_s)$. Let us formalise and generalise this statement.

\begin{example}\label[example]{ex: invariants of fixed subgroup}
Let $\tau\in T_\s$ and let $\G$ be an algebraic group over $k$ such that $\G=(\G_0)_k$, where $\G_0$ is an algebraic group over $k^\tau$. Consider the $\s$\=/closed subgroup $G$ of $\sk\G$ such that for a $k$\=/$\s$\=/algebra $R$,\begin{align*}
        G(R)=\{g\in (\sk\G)(R)\ |\ \tau(g)=g\},
    \end{align*}
    as introduced in \Cref{ex: intro of fixed subgroup}.
    When $\tau=\id$, $G=\sk\G$, so assume that $\tau\neq \id$ and let us find the $\st$ and $\operatorname{typical}\ \sd$ of $G$.
    Let $(G[i])_{i\in\mathbb{N}}$ be the Zariski closures of $G$ in $\G$, which are described in \Cref{ex: fixed subgroup zariskis}, see \Cref{fig: zariskis G example} for a visualisation of $G[2]$ and $G[3]$ for $n=2$, $\tau=\s_1\s_2$.
Notice that $(g_{\gamma})_{\gamma\in T_\s[i]}\in G[i]$ is uniquely determined by the entries $g_\gamma$ for which $\tau\nmid \gamma$.
That is,
    \begin{align*}
        G[i]\cong \prod_{\substack{\gamma\in T_\s[i]\\\tau\nmid \gamma}}{^\gamma}\G.
    \end{align*}
    Therefore, for all $i\geq m$, since $|\{\gamma\in T_\s[i]\ |\ \tau|\gamma\}|=|T_\s[i-m]|$, \begin{align*}
        \dim(G[i])=\dim(\G)\bigl(|T_\s[i]|-|T_\s[i-m]|\bigr)=(\dim\G)\sum_{k=0}^{n-1}(-1)^{n-k-1}\binom{m}{n-k}\binom{i+k}{k},
    \end{align*}  
    using $|T_\s[i]|=\binom{i+n}{n}$. That is, $\st(G)=n-1$, and $\tsd(G)=m\dim(\G)$. 
\end{example}

Suppose that we have a $\s$\=/closed subgroup $H$ of a $\s$\=/algebraic group $G$. Clearly, $\st(H)\leq \st(G)$, and $\sd(H)\leq \sd(G)$. If $\st(H)<\st(G)$, it is not meaningful to compare the typical difference dimension of $H$ and $G$ (we may have $\tsd(H)> \tsd(G)$). Therefore, we introduce a notation, adapted from the differential case \cite[page 195]{cassidy2011ajordan}, to provide a meaningful comparison.

Let $-1\leq d\leq n$. For any $\s$\=/algebraic group $G$, let \begin{align*}
    a_d(G)=\begin{cases}
    0 &\text{if $\st(G)<d$}\\
        \tsd(G) &\text{if $\st(G)=d$}\\
        \infty &\text{if $\st(G)>d$}.
    \end{cases}
\end{align*}
For any $\s$\=/closed subgroup $H$ of $G$, $a_d(H)\leq a_d(G)$ for each $-1\leq d\leq n$. In particular, \begin{align*}
    a_n(G)=\sd(G)\text{ and } a_{\s\text{-}\operatorname{type}(G)}(G)=\tsd(G).
\end{align*} If $n=1$, $a_0(G)$ is the \textbf{order} of the ordinary $\s$\=/algebraic group $G$ as defined in \cite[Definition 3.8]{wibmer2022finiteness}. For each $-1\leq d\leq n$, $a_d(G)$ is an invariant of the $\s$\=/algebraic group $G$. 
Two $\s$\=/algebraic groups $G$ and $H$ have the same $\s$\=/type and typical $\s$\=/dimension if and only if $a_d(G)=a_d(H)$ for each $-1\leq d\leq n$.

We will establish various results on these invariants (see \Cref{lem: dim of prod}, \Cref{prop: intersection property}, and \Cref{the: invariants of quotient}), where we use the usual rules for calculating with $\infty$.

\begin{lemma}\label[lemma]{lem: dim of prod}
    Let $G$ and $H$ be $\s$\=/algebraic groups over $k$, so $G\times H$ is also a $\s$\=/algebraic group. Then 
        for each $-1\leq d\leq n$, 
        $a_d(G\times H)=a_d(G)+a_d(H)$.
\end{lemma}
\begin{proof}
    This is analogous to the result in the ordinary case \cite[Lemma 1.10]{wibmer2021almost} and follows from the fact that if $\G$, $\H$ are algebraic groups over a field $k$, then $\dim(\G\times \H)=\dim(\G)+\dim(\H)$.
\end{proof}

Similarly to how base change preserves the dimension of an algebraic group, it preserves these notions of difference dimension for a $\s$\=/algebraic group.

\begin{lemma}\label[lemma]{lem: dimension preserved after base change}
    For a $\s$\=/algebraic group $G$ over $k$, the value of $a_d(G)$ is preserved by base change for each $-1\leq d\leq n$. In particular, $\s$\=/dimension, typical $\s$\=/dimension and $\s$\=/type of a $\s$\=/algebraic group are preserved by base change.
\end{lemma}
\begin{proof}
    This holds for both base change via an endomorphism on the base $\s$\=/field $\tau\colon k\rightarrow k$, and via $\s$\=/extensions $k\rightarrow K$ of the base field. This is because the formation of Zariski closures is compatible with base change. 
    For example, suppose that $G$ is a $\s$\=/closed subgroup of $\sk\G$ for an algebraic group $\G$, and that $k\rightarrow K$ is a $\s$\=/field extension of $k$. Then $G_K$ is a $\s$\=/closed subgroup of $[\s]_K(\G_K)$, where $\G_K$ is the algebraic group obtained from $\G$ by base change via $k\rightarrow K$. If $(G[i])_{i\in\mathbb{N}}$ and $(G_K[i])_{i\in\mathbb{N}}$ are the Zariski closures of $G$ and $G_K$ in $\G$ and $\G_K$ respectively, for each $i\in\mathbb{N}$, $(G[i])_K=G_K[i]$. The result then follows since the dimension of an algebraic group is preserved by base change.
\end{proof}

\subsection{Generalised Difference Algebraic Groups}

In \cite{mcgrath2026dimension}, more general versions of \Cref{the: ideal gen prop,the: exist dim poly} are proven. The required properties for a chain $(G[i])_{i\in\mathbb{N}}$ of closed subgroups $G[i]$ of $\G[i]$ for an algebraic group $\G$ to be Zariski closures are fairly restrictive, and often, important difference structures arise which don't satisfy this, but for which analogues to \Cref{the: ideal gen prop,the: exist dim poly} still hold. For this reason, we relax this condition, and introduce the concept of  a generalised $\s$\=/algebraic group. In fact, these generalised constructions are used in \cite{mcgrath2026dimension} to prove the main results. We introduce them here as they will be useful in some proofs in this article (for example, in the proof of \Cref{prop: intersection property}).
Firstly, we establish a condition for a chain $(G[i])_{i\in\mathbb{N}}$ of closed subgroups $G[i]$ of $\G[i]$ to be the Zariski closures of a $\s$\=/closed subgroup $G$ of $\sk\G$.

\begin{figure}[!htbp]
\centering
\begin{tikzpicture}  
\node (x)   {$\G[i]$};
\node (y) at ([xshift=4cm]$(x)$)   {$\G[i-1]$};
  \node (z) at ([yshift=-1.5cm]$(x)$) {${^{\s_j}}\G[i-1]$};  
   \node (w) at ([xshift=4cm]$(z)$) {${^{\s_j}}\G[i-2]$}; 
  \draw[line] (x)--(y) node[midway,above, color=black] {$\pi_i$};  
  \draw[line] (x)--(z) node[midway,left, color=black] {$(\s_j)_i$};
  \draw[line] (y)--(w) node[midway,right, color=black] {$(\s_j)_{i-1}$};
  \draw[line] (z)--(w) node[midway,below, color=black] {${^{\s_j}}(\pi_{i-1})$};
\end{tikzpicture} 
\caption{Commutative diagram for an algebraic group $\G$, $1\leq j\leq n$, $i\geq 2$.}
\label{fig: commutative diag}
\end{figure}
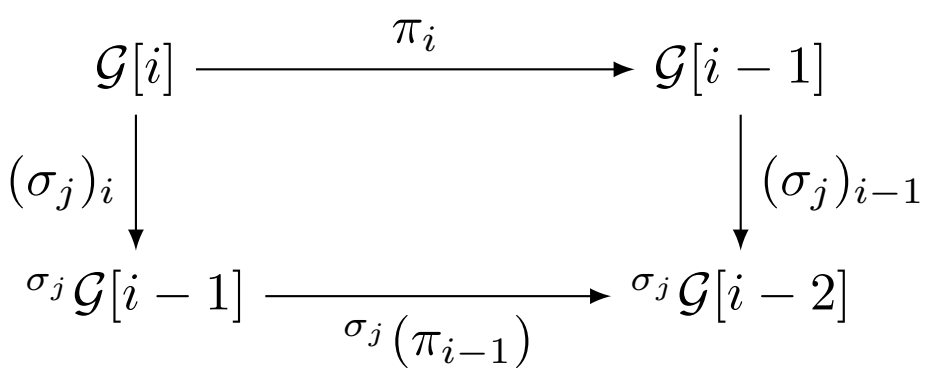

Let $\G$ be an algebraic group over $k$. For each $i\geq 1$ and $1\leq j\leq n$, consider the morphisms\begin{align}\label{eq: def of pi map}
    \pi_i\colon  \G[i]&\rightarrow\G[i-1], \qquad
    (g_\tau)_{\tau\in T_\s[i]}\mapsto (g_\tau)_{\tau\in T_\s[i-1]} &&\text{and}\\\label{eq: def of sigma map} (\s_j)_i\colon  \G[i]&\rightarrow{^{\s_j}}\G[i-1],\quad\hspace{0.4mm}
    (g_\tau)_{\tau\in T_\s[i]}\mapsto (g_{\s_j\tau})_{\tau\in T_\s[i-1]}.
\end{align}
See \cite[Section 4.3, page 20]{mcgrath2026dimension} for more details on these maps. In particular, notice that for each $i\geq 2$, $1\leq j\leq n$, the diagram in \Cref{fig: commutative diag} commutes. 

\begin{lemma}\label[lemma]{lem: alt def zariskis}
Let $\G$ be an algebraic group over $k$. 
    A chain $(G[i])_{i\in\mathbb{N}}$ of closed subgroups $G[i]$ of $\G[i]$ are the Zariski closures of a $\s$\=/closed subgroup $G$ of $\sk\G$ if and only if for each $i\geq 1$ and each $1\leq j\leq n$, \begin{itemize}
        \item we have induced restriction $\pi_i\colon G[i]\rightarrow G[i-1]$ of (\ref{eq: def of pi map}), and this is a quotient morphism,
        \item we have induced restriction $(\s_j)_i\colon G[i]\rightarrow {^{\s_j}}G[i-1]$ of (\ref{eq: def of sigma map}).
    \end{itemize}
\end{lemma}
\begin{proof}
That the induced restriction $\pi_i\colon G[i]\rightarrow G[i-1]$ exists  and is a quotient morphism for $i\geq 1$ is equivalent to the condition $\I(G[i])\cap k[\G[i-1]]=\I(G[i-1])$ for the defining ideals. Similarly, that the induced restriction $(\s_j)_i\colon G[i]\rightarrow {^{\s_j}}G[i-1]$ exists is equivalent to $\s_j(\I(G[i-1]))\subseteq \I(G[i])$ for each $i\geq 1$, $1\leq j\leq n$.

Therefore, if $(G[i])_{i\in\mathbb{N}}$ are the Zariski closures of a $\s$\=/closed subgroup $G$ of $\sk\G$, clearly these induced restrictions exist and have the required properties.
Conversely, given a chain $(G[i])_{i\in\mathbb{N}}$ of closed subgroups $G[i]$ of $\G[i]$ such that we have these induced restrictions, then $\cup_{i\in\mathbb{N}}\I(G[i])$ is a $\s$\=/Hopf ideal of $k\{\sk\G\}$ and hence defines a $\s$\=/closed subgroup $G$ of $\sk\G$. Since $\I(G)\cap k[\G[i]]=\I(G[i+1])\cap k[\G[i]]=\I(G[i])$ for each $i\in\mathbb{N}$, the closed subgroup $G[i]$ of $\G[i]$ is in fact the $i$-th order Zariski closure of $G$ in $\G$ as required. 
\end{proof}

We now see an example of a construction of a chain of closed subgroups of $\G[i]$ for each $i\in\mathbb{N}$ that are not the Zariski closures of some $\s$\=/closed subgroup of $\sk\G$, but for which strong properties still hold, motivating the definition of a generalised $\s$\=/algebraic group.

\begin{example}\label[example]{ex: kernels gen grps}
Let $G$ be a $\s$\=/closed subgroup of $\sk\G$ for some algebraic group $\G$. That is, we have induced restriction $\pi_i\colon G[i]\rightarrow G[i-1]$ of (\ref{eq: def of pi map}) for each $i\geq 1$. For each $i\geq 1$, consider $H_i=\ker(\pi_i|_{G_i})$, and let $H_0=G[0]$. Due to the fact that the diagram in \Cref{fig: commutative diag} commutes, we have induced restriction $(\s_j)_i\colon H_i\rightarrow {^{\s_j}}H_{i-1}$ for each $i\geq 1$, $1\leq j\leq n$.
Furthermore, for each $i\geq1$, $\pi_i(H_i)=1\leq H_{i-1}$, so we also have induced restriction $\pi_i\colon H_i\rightarrow H_{i-1}$, note though that this restriction need not be a quotient morphism of algebraic groups. 
Looking at \Cref{lem: alt def zariskis}, the chain $(H_i)_{i\in\mathbb{N}}$ satisfies many but not all required properties to be the Zariski closures of a $\s$\=/closed subgroup of $\sk\G$, motivating the following generalised definition. 

For more information on this kernel construction, see \cite[Section 6]{mcgrath2026dimension}, where these chains of kernels prove to be a key tool in establishing properties of $\s$\=/algebraic groups. 
\end{example}

\begin{definition}
    Let $\G$ be an algebraic group over $k$. A \textbf{generalised $\s$\=/algebraic group} $(G_i)_{i\in\mathbb{N}}$ with respect to $\G$ is a sequence of closed subgroups $G_i\leq \G[i]$ such that for each $i\geq 1$, $1\leq j\leq n$, we have induced restrictions \begin{align*}
        \pi_i\colon G_i\rightarrow G_{i-1},\ (\s_j)_i\colon G_i\rightarrow {^{\s_j}}G_{i-1}.
    \end{align*}
\end{definition}

Equivalently, a chain $(G_i)_{i\in\mathbb{N}}$ of closed subgroups $G_i$ of $\G[i]$ is a generalised $\s$\=/algebraic group if for each $i\in\mathbb{N}$, $1\leq j\leq n$, $\I(G_i)\subseteq \I(G_{i+1})$, and $\s_j(\I(G_i))\subseteq \I(G_{i+1})$.

In particular, the Zariski closures of a $\s$\=/algebraic group with respect to an algebraic group $\G$ are an example of a generalised $\s$\=/algebraic group with respect to $\G$. See \cite[Section 5]{mcgrath2026dimension} for more explanation and examples of generalised $\s$\=/algebraic groups.
The key results of the ideal generation property and the existence of a dimension polynomial hold for this more generalised notion, and these are the results that will be useful in this article.

\begin{theorem}\label{the: generalised results}
    Let $(G_i)_{i\in\mathbb{N}}$ be a generalised $\s$\=/algebraic group with respect to an algebraic group $\G$. Then for large $i\in\mathbb{N}$, \begin{align*}
        \I(G_{i+1})=\big(\I(G_i),\s_1(\I(G_i)),\dots,\s_n(\I(G_i))\big)
    \end{align*}
    and further there exists a numerical polynomial $\omega(t)\in\mathbb{Q}[t]$ of degree at most $n$ such that for large $i\in\mathbb{N}$, $\omega(i)=\dim(G_i)$.
\end{theorem}
\begin{proof}
    See \cite[Theorem 7.4]{mcgrath2026dimension} and \cite[Theorem 9.6]{mcgrath2026dimension}.
\end{proof}

Given a generalised $\s$\=/algebraic group $(G_i)_{i\in\mathbb{N}}$, if $\omega(t)\in\mathbb{Q}[t]$ is a numerical polynomial such that for large $i\in\mathbb{N}$, $\omega(i)=\dim(G_i)$, we call $\omega$ a \textbf{dimension polynomial} for $(G_i)_{i\in\mathbb{N}}$.

\begin{example}\label[example]{ex: kernels degree less}
Suppose that $(G[i])_{i\in\mathbb{N}}$ are the Zariski closures of a $\s$\=/algebraic group $G$ with respect to an algebraic group $\G$. The chain $(H_i)_{i\in\mathbb{N}}$ such that $H_0=G[0]$ and $H_i=\ker(\pi_i|_{G[i]})$ for each $i\geq 1$ formed in \Cref{ex: kernels gen grps} is a generalised $\s$\=/algebraic group. Since for each $i\geq 1$, $\pi_i\colon G[i]\rightarrow G[i-1]$ is a quotient morphism, if $\omega_G(t)\in\mathbb{Q}[t]$ is the dimension polynomial for $G$, then for large enough $i\in\mathbb{N}$, \begin{align*}
    \omega_H(i)=\dim(H_i)=\dim(G[i])-\dim(G[i-1])=\omega_G(i)-\omega_G(i-1),
\end{align*}
and $\omega_H(t)=\omega_G(t)-\omega_G(t-1)$ is the dimension polynomial for $(H_i)_{i\in\mathbb{N}}$. In particular, note that the degree of $\omega_H$ is strictly less than the degree of $\omega_G$.

In the proof of \Cref{prop: intersection property}, we will use the kernels of a more general projection map. For some $m\in\mathbb{Z}$, $p\geq m$, consider for each $j\geq -m$, the morphism  \begin{align*}
    \Pi_j\colon \G[p+j]\rightarrow\G[m+j],\ (g_\tau)_{\tau\in T_\s[p+j]}\mapsto (g_\tau)_{\tau\in T_\s[m+j]}
\end{align*}
of algebraic groups. (Notice that when $m=-1$, $p=0$, $\Pi_i=\pi_i$).
    Since $\I(G[m+j])=\I(G[p+j])\cap k[\G[m+j]]$ for the Zariski closures $(G[i])_{i\in\mathbb{N}}$ of a $\s$\=/algebraic group $G$ with respect to $\G$, for each $j\geq -m$, the induced restriction $\Pi_j\colon G[p+j]\rightarrow G[m+j]$ is a quotient morphism. Letting $K_i=G[i]$ for each $i\leq p$ and $K_i=\ker(\Pi_{i-p}|_{G[i]})$ for each $i\geq p$, again we can see that $(K_i)_{i\in\mathbb{N}}$ is a generalised $\s$\=/algebraic group with respect to $\G$. Similarly to the case for $(H_i)_{i\in\mathbb{N}}$, for large enough $i\in\mathbb{N}$, $\omega_K(i)=\omega_G(i)-\omega_G(i-(p-m))$. That is, we can find a dimension polynomial for $(K_i)_{i\in\mathbb{N}}$ with degree strictly less than the degree of $\omega_G$.
\end{example}

\subsection{Intersections}

For $\s$\=/closed subgroups $G_1$, $G_2$ of a $\s$\=/algebraic group $G$ defined by $\s$\=/Hopf ideals $\I(G_1),\I(G_2)$ of $k\{G\}$, we can consider their intersection $G_1\cap G_2$, which is a $\s$\=/closed subgroup of $G$ defined by $\I(G_1)+\I(G_2)\subseteq k\{G\}$. We now see a generalisation of a result from \cite[Theorem 4.6]{wibmer2022finiteness} relating the difference dimensions of these $\s$\=/algebraic groups, and we will follow a similar technique for the proof. The differential algebraic group analogue can be found in \cite[Theorem 4.1]{sit1974typical}.

In order to prove this result, we will consider how the intersections of the Zariski closures of $G_1$ and $G_2$ with respect to some algebraic group $\G$ relate to the Zariski closures of $G_1\cap G_2$ with respect to $\G$.

\begin{example}
    Let $\G=\mathbb{G}_m$ over a $\s$\=/field $k$ where $\s=\{\s_1,\s_2\}$, and let $G=\sk\G$. Consider the $\s$\=/closed subgroups $G_1$ and $G_2$ of $G$ defined by the $\s$\=/Hopf ideals \begin{align*}
        \I(G_1)=[\s_1(x)-\s_2^2(x)],\ \I(G_2)=[\s_2(x)-1]
    \end{align*}
    of $k\{G\}=k\{x,x^{-1}\}$. Then $\I(G_1\cap G_2)=[\s_1(x)-1,\s_2(x)-1]$. That is, for each $i\geq 1$, \begin{align*}
        \I((G_1\cap G_2)[i])=\bigl(\{\tau(x)-1\ |\ \tau\in T_\s[i]\backslash\{\id\}\}\bigr).
    \end{align*}
    Notice that for each $i\geq 1$, \begin{align*}
        \s_1^i(x)-1=\s_1^{i-1}\bigl(\s_1(x)-\s_2^2(x)\bigr)+\s_1^{i-1}\s_2\bigl(\s_2(x)-1\bigr)\in \I(G_1)+ \I(G_2)=\I(G_1\cap G_2)
    \end{align*}
    lies in $\I(G_1[i+1])+\I(G_2[i+1])$, but not in $\I(G_1[i])+\I(G_2[i])$.
    So for each $i\geq 1$, $\s_1^i(x)-1\in \I((G_1\cap G_2)[i])$ but $\s_1^i(x)-1\not\in \I(G_1[i]\cap G_2[i])$. 
\end{example}

The previous example shows us that for some $\s$\=/closed subgroups $G_1$ and $G_2$ of $G$ with respect to an algebraic group $\G$, while it is immediate that $\I((G_1\cap G_2)[i])\supseteq \I(G_1[i]\cap G_2[i])$ (since $\cup_{i\in\mathbb{N}}\I(G_1[i]\cap G_2[i])=\I(G_1\cap G_2)$), the opposite inclusion does not necessarily hold. However, notice that these closed subgroups of $\G[i]$ were not too far from each other. In particular, we had that \begin{align*}
    \bigl(\I(G_1[i+1])+\I(G_2[i+1])\bigr)\cap k[\G[i]]=\I((G_1\cap G_2)[i]).
\end{align*} We will formalise this idea of the groups being `similar' in \Cref{prop: intersection property}, in particular, we will prove that the dimension polynomials for $((G_1\cap G_2)[i])_{i\in\mathbb{N}}$ and $(G_1[i]\cap G_2[i])_{i\in\mathbb{N}}$ have the same coefficient of $t^d$, where $d=\st(G)$. Firstly, we need to show that a dimension polynomial for $(G_1[i]\cap G_2[i])_{i\in\mathbb{N}}$ exists. To this end, we prove that $(G_1[i]\cap G_2[i])_{i\in\mathbb{N}}$ is a generalised $\s$\=/algebraic group.

\begin{lemma}\label[lemma]{lem: intersections gener}
    Let $G$ be a $\s$\=/closed subgroup of $\sk\G$ for an algebraic group $\G$. Let $G_1$ and $G_2$ be $\s$\=/closed subgroups of $G$. Let $(G_1[i])_{i\in\mathbb{N}}$ and $(G_2[i])_{i\in\mathbb{N}}$ be the Zariski closures of $G_1$ and $G_2$ with respect to $\G$ respectively. 
Then $(G_1[i]\cap G_2[i])_{i\in\mathbb{N}}$ is a generalised $\s$\=/algebraic group with respect to $\G$.
\end{lemma}
\begin{proof}
    Since for all $i\in\mathbb{N}$, $\I(G_1[i])\subseteq \I(G_1[i+1])$ and $\I(G_2[i])\subseteq \I(G_2[i+1])$, it is clear that $\I(G_1[i]\cap G_2[i])\subseteq\I(G_1[i+1]\cap G_2[i+1])$.
    Similarly, since for each $i\in\mathbb{N}$, $1\leq j\leq n$, \begin{align*}
        \s_j(\I(G_1[i])+\I(G_2[i]))\subseteq \s_j(\I(G_1[i]))+\s_j(\I(G_2[i])),
    \end{align*}
    it is clear that $\s_j(\I(G_1[i]\cap G_2[i]))\subseteq \I(G_1[i+1]\cap G_2[i+1])$. That is, $(G_1[i]\cap G_2[i])_{i\in\mathbb{N}}$ is a generalised $\s$\=/algebraic group with respect to $\G$.
\end{proof}

We are now ready to prove the desired result on the difference dimensions of the intersection of some $\s$\=/closed subgroups of $G$.

 \begin{proposition}\label[proposition]{prop: intersection property}
    Let $G$ be a $\s$\=/algebraic group and let $G_1$ and $G_2$ be $\s$\=/closed subgroups of $G$. Then 
        $a_d(G)+ a_d(G_1\cap G_2)\geq a_d(G_1)+a_d(G_2)$
    for each $-1\leq d\leq n$. In particular, \begin{align*}
        \sd(G)+\sd(G_1\cap G_2)\geq \sd(G_1)+\sd(G_2).
    \end{align*}
\end{proposition}
\begin{proof}
    Firstly, if $\st(G)>d$, then $a_d(G)=\infty$ and the result follows immediately. If $\st(G)<d$, then $\st(G_1),\st(G_2)<d$ also. In particular, both sides of the desired inequality are equal to zero and we are done. If $\st(G)=-1$, again both sides of the inequality are equal to zero. So suppose that $\st(G)=d>-1$.

    Let $\G$ be an algebraic group over $k$ such that $G$ is a $\s$\=/closed subgroup of $\sk\G$ and consider the Zariski closures $(G[i])_{i\in\mathbb{N}}$, $(G_1[i])_{i\in\mathbb{N}}$, $(G_2[i])_{i\in\mathbb{N}}$, $(H[i])_{i\in\mathbb{N}}$ of $G$, $G_1$, $G_2$ and $H=G_1\cap G_2$ with respect to $\G$ respectively. Let $H_i=G_1[i]\cap G_2[i]$ for $i\in\mathbb{N}$, $(H_i)_{i\in\mathbb{N}}$ is a generalised $\s$\=/algebraic group with respect to $\G$ by \Cref{lem: intersections gener}. There exist dimension polynomials $\omega(t), \chi(t)\in\mathbb{Q}[t]$ for $(H[i])_{i\in\mathbb{N}}$ and $(H_i)_{i\in\mathbb{N}}$ respectively (by \Cref{the: exist dim poly,the: generalised results}). Note that $\omega$ and $\chi$ both have degree less than or equal to $d$.
    Now, for each $i\in\mathbb{N}$,  \begin{align}\label{eq: immediate for alg grps}
        \dim(G[i])+\dim(H_i)\geq \dim(G_1[i])+\dim(G_2[i]).
    \end{align}
    (See \cite[Lemma 43.13.4, Tag 0AZL]{stacks} for this result for irreducible varieties. To induce the statement for algebraic groups, note that the dimension of an algebraic group is equal to that of its connected component, which is irreducible.) 

    Suppose that $a_d(\chi)/d!$ is the coefficient of $t^d$ in $\chi$. Then letting $i$ tend to infinity for (\ref{eq: immediate for alg grps}) tells us that $a_d(G)+a_d(\chi)\geq a_d(G_1)+a_d(G_2)$. Let us prove that $a_d(\chi)=a_d(H)$, that is, that $\chi$ and $\omega$ have the same coefficient of $t^d$.

    By \Cref{the: ideal gen prop}, there exists $m\in\mathbb{N}$ such that for all $i\geq m$, \begin{align*}
        \I(H[i+1])=\bigl(\I(H[i]),\s_1(\I(H[i])),\dots,\s_n(\I(H[i]))\bigr).
    \end{align*}
    While it does not necessarily hold that $\I(H[m])\subseteq \I(H_m)$, since $\bigcup_{i\in\mathbb{N}}\I(H_i)=\bigcup_{i\in\mathbb{N}}\I(H[i])$, and $\I(H[m])$ is finitely generated, there exists $p\geq m$ such that $\I(H[m])\subseteq \I(H_p)$. By choice of $m$, $\I(H[m+j])\subseteq \I(H_{p+j})$ for all $j\in\mathbb{N}$. In particular, \begin{align*}
        \I\big(H[m+j]\big)= \I(H_{p+j})\cap k\big[\G[m+j]\big]
    \end{align*}
    for all $j\in\mathbb{N}$. That is, 
    for each $j\in\mathbb{N}$, the restriction 
        $\Pi_j\colon H_{p+j}\rightarrow H[m+j]$
    of the morphism of algebraic groups introduced in \Cref{ex: kernels degree less} is a quotient morphism. Therefore, there exists a numerical polynomial $\eta_H\in\mathbb{Q}[t]$ such that for large enough $j\in\mathbb{N}$, \begin{align}\label{eq: polys equality}
        \eta_H(p+j)=\dim\bigl(\ker(\Pi_j|_{H_{p+j}})\bigr)=\dim(H_{p+j})-\dim(H[m+j])=\chi(p+j)-\omega(m+j).
    \end{align}
We saw in \Cref{ex: kernels degree less} that there exists a numerical polynomial $\eta_G\in\mathbb{Q}[t]$ such that for large enough $j\in\mathbb{N}$, $\eta_G(p+j)=\dim\bigl(\ker(\Pi_j|_{G[p+j]})\bigr)$, and moreover $\eta_G$ has degree strictly less than $d$. 
    Since for each $j\in\mathbb{N}$, $\dim(\ker(\Pi_j|_{H_{p+j}}))\leq \dim\bigl(\ker(\Pi_j|_{G[p+j]})\bigr)$, for large enough $j\in\mathbb{N}$, $\eta_H(p+j)\leq \eta_G(p+j)$. That is, $\eta_H$ has degree strictly less than $d$. Letting $j$ tend to infinity for (\ref{eq: polys equality}) implies that $\chi$ and $\omega$ have the same coefficients of $t^d$, yielding the required result. 
\end{proof}

\section{Quotients of Difference Algebraic Groups}\label{sec: quotients}

We now recall the existence of the quotient of a $\s$\=/algebraic group by a normal $\s$\=/closed subgroup. This is the difference analogue to the corresponding constructions for algebraic groups. For a detailed explanation of the Hopf algebra duality to the quotient of an algebraic group, see \cite[Section 4]{takeuchi1972correspondence}.

    A $\s$\=/closed subgroup $N$ of a $\s$\=/algebraic group $G$ over $k$ is called \textbf{normal} if for every $k$\=/$\s$\=/algebra $R$, $N(R)$ is a normal subgroup of $G(R)$.
    Let us recall the relevant condition for a $\s$\=/Hopf ideal of $k\{G\}$ to define a normal $\s$\=/closed subgroup of $G$. 
    For a $k$\=/Hopf algebra $A$, consider the morphism \begin{align*}
    \psi^*\colon A\rightarrow A\otimes_k A,\ a\mapsto \sum(a_1S(a_3)\otimes a_2),
\end{align*}
where for $a\in A$, $\sum (a_1\otimes a_2\otimes a_3)=((\Delta\otimes \id)\circ\Delta)(a)=((\id\otimes \Delta)\circ\Delta)(a)$.

Notice that if $\G$ is an algebraic group and $A=k[\G]$, $\psi^*$ is the dual to $\G\times \G\rightarrow \G$, $(g,n)\mapsto gng^{-1}$. In particular, a closed subgroup $\N$ of $\G$ is normal if and only if $\psi^*(\I(\N))\subseteq k[\G]\otimes_k \I(\N)$.
Further, if $A$ is a $k$\=/$\s$\=/Hopf algebra, $\psi^*$ is a morphism of $k$\=/$\s$\=/Hopf algebras, and therefore it is clear that a $\s$\=/closed subgroup $N$ of a $\s$\=/algebraic group $G$ is normal if and only if $\psi^*(\I(N))\subseteq k\{G\}\otimes_k \I(N)$.

\begin{lemma}\label[lemma]{lem: rel between N[i] normal and N normal}
    Let $G$ be a $\s$\=/algebraic group and let $N$ be a $\s$\=/closed subgroup of $G$. Let $(G[i])_{i\in\mathbb{N}}$ and $(N[i])_{i\in\mathbb{N}}$ be the Zariski closures of $G$ and $N$ in some algebraic group $\G$ respectively. Then $N$ is a normal $\s$\=/closed subgroup of $G$ if and only if $N[i]$ is a normal closed subgroup of $G[i]$ for each $i\in\mathbb{N}$. 
\end{lemma}
\begin{proof}
    This is analogous to the ordinary case \cite[Lemma 3.10]{wibmer2021almost}. If $N$ is defined as a $\s$\=/closed subgroup of $G$ by $\I(N)\subseteq k\{G\}$, then $N[i]$ is defined as a closed subgroup of $G[i]$ by $\I(N[i])=\I(N)\cap k[G[i]]$. Due to the fact that $\psi^*\colon k\{G\}\rightarrow k\{G\}\otimes_k k\{G\}$ is a morphism of $k$\=/$\s$\=/algebras, $\psi^*(k[G[i]])\subseteq k[G[i]]\otimes_k k[G[i]]$ for each $i\in\mathbb{N}$. Therefore, since
    $k\{G\}=\cup_{i\in\mathbb{N}}k[G[i]]$ and $\I(N)=\cup_{i\in\mathbb{N}}\I(N[i])$, $\psi^*(\I(N))\subseteq k\{G\}\otimes_k \I(N)$ if and only if $\psi^*(\I(N[i]))\subseteq k[G[i]]\otimes_k \I(N[i])$ for every $i\in\mathbb{N}$, as required. 
\end{proof}

For a $k$\=/Hopf algebra $A$, denote by $\mathfrak{m}_A$ the kernel of the counit $\epsilon_A\colon A\rightarrow k$. This is a Hopf ideal of $A$, and when $A$ is a $k$\=/$\s$\=/Hopf algebra, this is a $\s$\=/Hopf ideal.
For a morphism $\phi\colon G\rightarrow H$ of $\s$\=/algebraic groups, one can consider its \textbf{kernel} $\ker(\phi)$, the functor from $k$\=/$\s$\=/$\operatorname{Alg}$ to $\operatorname{Sets}$ such that for each $k$\=/$\s$\=/algebra $R$, $(\ker(\phi))(R)=\ker(\phi_R)\leq G(R)$. This is a normal $\s$\=/closed subgroup of $G$, defined by the $\s$\=/Hopf ideal $\phi^*(\mathfrak{m}_{k\{H\}})k\{G\}$ of $k\{G\}$.

\begin{theorem}\label{the: existence of quotients}
    Let $G$ be a $\s$\=/algebraic group over $k$, and let $N$ be a normal $\s$\=/closed subgroup of $G$. Then there exists a $\s$\=/algebraic group $G/N$ and a morphism $\pi\colon G\rightarrow G/N$ of $\s$\=/algebraic groups with $N\leq\ker(\pi)$ such that for any morphism $\phi\colon G\rightarrow H$ of $\s$\=/algebraic groups with $N\leq \ker(\phi)$, there exists a unique morphism of $\s$\=/algebraic groups $\phi'\colon G/N\rightarrow H$ such that $\phi'\circ \pi=\phi$.  
\end{theorem}
\begin{proof}
    Suppose that $N$ is a normal $\s$\=/closed subgroup of $G$ defined by $\s$\=/Hopf ideal $I\subseteq k\{G\}$, then \begin{align}\label{eq: quotient coord ring}
        k\{G\}(I)=\{f\in k\{G\}\ |\ \Delta(f)-f\otimes 1\in k\{G\}\otimes_k I\}
    \end{align} is a $k$\=/$\s$\=/Hopf subalgebra of $k\{G\}$. By \Cref{the: sub alg fin gen}, $k\{G\}(I)$ is finitely $\s$\=/generated, and hence is the representing algebra for a $\s$\=/algebraic group, which we call $G/N$.
    That $G/N$ satisfies the required properties follows from the fact that $k\{G\}(I)$ is the unique $k$\=/$\s$\=/Hopf subalgebra of $k\{G\}$ such that $I=\mathfrak{m}_{k\{G\}(I)}k\{G\}$ \cite[Section 4, pages 11-12]{takeuchi1972correspondence}. We see that in particular, $\ker(\pi)=N$. See \cite[Theorem 3.3]{wibmer2021almost} and \cite[Theorem 8.3]{mcgrath2026dimension} for the full proofs in the ordinary and partial case respectively. 
\end{proof}

For a $\s$\=/algebraic group $G$ over $k$ and a normal $\s$\=/closed subgroup $N$ of $G$, a morphism $\pi\colon G\rightarrow G/N$ satisfying the universal property in \Cref{the: existence of quotients} is called a \textbf{quotient} of $G \operatorname{mod} N$. The $\s$\=/algebraic group $G/N$ is unique up to isomorphism.

\begin{lemma}\label[lemma]{lem: quotient injective}
    A morphism $\phi\colon G\rightarrow H$ of $\s$\=/algebraic groups is a quotient of $G \operatorname{mod} N$ for some normal $\s$\=/closed subgroup $N\leq G$ if and only if $\ker(\phi)=N$ and the dual morphism $\phi^*\colon k\{H\}\rightarrow k\{G\}$ is injective.
\end{lemma}
\begin{proof}
    See \cite[Lemma 8.4]{mcgrath2026dimension}.
\end{proof}

\begin{example}\label[example]{ex: quotients example}
    Consider the $\s$\=/algebraic group $H\rtimes G$ introduced in \Cref{ex: H rtimes G first def}. 
    Notice that \begin{align*}
        (h_1,g_1)\cdot (h_2,g_2)\cdot (h_1,g_1)^{-1}=(h_1+g_1h_2-g_2h_1,g_2).
    \end{align*}
    for $(h_1,g_1),(h_2,g_2)\in H\rtimes G$.
    Consider the normal $\s$\=/closed subgroup $N$ of $H$ such that \begin{align*}
        N(R)=\{n\in R\ |\ \s_1(n)=0,\ \s_2(n)=0\}
    \end{align*} for any $k$\=/$\s$\=/algebra $R$. Then $N\rtimes G$ is a normal $\s$\=/closed subgroup of $H\rtimes G$. 
    Let us find the quotient $(H\rtimes G)/(N\rtimes G)$. 
    Consider the morphism $\phi\colon H\rtimes G\rightarrow H$, such that \begin{align*}
    \phi\colon H\rtimes G\rightarrow H,\ (h,g)\mapsto \s_2(h).
\end{align*}
The dual map to this is the unique $k$\=/$\s$\=/algebra morphism $\phi^*\colon k\{H\}\rightarrow k\{H\rtimes G\}$ such that 
    $y\mapsto \s_2(y)$.
Notice that this dual map is injective, and the kernel of $\phi$ is precisely $N\rtimes G$, so we see that $(H\rtimes G)\rightarrow H$ is a quotient of $(H\rtimes G)\operatorname{mod} (N\rtimes G)$, so $(H\rtimes G)/(N\rtimes G)=H$. 
\end{example}

A morphism $\phi\colon G\rightarrow H$ is a \textbf{quotient morphism} if it is a quotient of $G\operatorname{mod} \ker(\phi)$. This occurs exactly when the dual morphism $\phi^*\colon k\{H\}\rightarrow k\{G\}$ is injective, or equivalently if $\phi(G)=H$.

\begin{lemma}\label[lemma]{lem: quotienting by ker gives embedding}
    Let $\phi\colon G\rightarrow H$ be a morphism of $\s$\=/algebraic groups over $k$. Then the induced morphism $G/\ker(\phi)\rightarrow H$ is a $\s$\=/closed embedding.
\end{lemma}
\begin{proof} 
Let $I=\I(\ker(\phi))=\phi^*(\mathfrak{m}_{k\{H\}})k\{G\}$. Recall that $k\{G/\ker(\phi)\}=k\{G\}(I)$ is the unique 
$k$\=/$\s$\=/Hopf subalgebra of $k\{G\}$ such that $\mathfrak{m}_{k\{G\}(I)}k\{G\}=I$ \cite[page 12]{takeuchi1972correspondence}. As $\phi^*$ is a morphism of $k$\=/$\s$\=/Hopf algebras, $\mathfrak{m}_{\phi^*(k\{H\})}k\{G\}=\phi^*(\mathfrak{m}_{k\{H\}})k\{G\}=I$, and hence $\phi^*(k\{H\})=k\{G\}(I)=k\{G/\ker(\phi)\}$. That is, $\phi^*\colon k\{H\}\rightarrow k\{G/\ker(\phi)\}$ is surjective, and $G/\ker(\phi)\rightarrow H$ is a $\s$\=/closed embedding.
\end{proof}

As a result of this lemma, we get the $\s$\=/algebraic group analogue of the first isomorphism theorem.

\begin{corollary}\label[corollary]{cor: first iso thm}
    Let $\phi\colon G\rightarrow H$ be a morphism of $\s$\=/algebraic groups over $k$. Then $\phi\colon G/\ker(\phi)\rightarrow\phi(G)$ is an isomorphism.
\end{corollary}

\subsection{Invariants}

We would like to relate the dimension invariants of $G$, $N$ and $G/N$.
As $G/N$ is a $\s$\=/algebraic group, it must embed into $\sk\G$ for some algebraic group $\G$ (\Cref{prop: embedding into GLs}). In order to find the value of $a_d(G/N)$, we must find an example of such an algebraic group, and what the Zariski closures of $G/N$ in this algebraic group are.

\begin{proposition}\label[proposition]{prop: zariskis of quotient}
    Let $G$ be a $\s$\=/algebraic group and let $N$ be a normal $\s$\=/closed subgroup of $G$. Let $(G[i])_{i\in\mathbb{N}}$ and $(N[i])_{i\in\mathbb{N}}$ be the Zariski closures of $G$ and $N$ in some algebraic group $\G$ respectively. Then there exists an integer $m\in\mathbb{N}$ such that $G/N$ is a $\s$\=/closed subgroup of $\sk\bigl(G[m]/N[m]\bigr)$ and for $i\geq 0$, the $i$-th order Zariski closure of $G/N$ in $\sk\bigl(G[m]/N[m]\bigr)$ is \begin{align*}
        \bigl(G/N\bigr)[i]=G[m+i]/N[m+i].
    \end{align*} 
\end{proposition}
\begin{proof}
    This proof is adapted from the ordinary case \cite[Proposition 3.11]{wibmer2021almost}. Firstly, since the comultiplication is compatible with the difference structure on $k\{G\}=\cup_{i\in\mathbb{N}}k\bigl[G[i]\bigr]$, \begin{align*}
        k\{G/N\}&=\big\{f\in k\{G\}\ |\ \Delta(f)-f\otimes 1\in k\{G\}\otimes_k \I(N)\big\} &&\text{by (\ref{eq: quotient coord ring})}\\
    &=\bigcup_{i\in\mathbb{N}}\big\{f\in k[G[i]]\ |\ \Delta(f)-f\otimes 1\in k[G[i]]\otimes_k \I(N[i])\big\}\\
    &=\bigcup_{i\in\mathbb{N}} k\bigl[ G[i]/N[i]\bigr].
    \end{align*}
    Notice that for each $i\in\mathbb{N}$, $k\bigl[G[i]/N[i]\bigr]\subseteq k\bigl[G[i+1]/N[i+1]\bigr]$.
    By \Cref{the: ideal gen prop}, there exists $m\in\mathbb{N}$ such that for all $i\geq m$, 
        $\I(N[i+1])=\bigl(\I(N[i]),\s_1(\I(N[i])),\dots,\s_n(\I(N[i]))\bigr)$.
    Then, $G[m]/N[m]$ is an algebraic group, and for each $i\in\mathbb{N}$ we can consider the algebraic group and corresponding coordinate ring \begin{align*}
        \bigl(G[m]/N[m]\bigr)[i]=\prod_{\tau\in T_\s[i]}{^\tau}\bigl(G[m]/N[m]\bigr),\quad k\bigl[\bigl(G[m]/N[m]\bigr)[i]\bigr]=\bigotimes_{\tau\in T_\s[i]}k\bigl[{^\tau}\bigl(G[m]/N[m]\bigr)\bigr].
    \end{align*}
     Further, we have the $\s$\=/algebraic group $\sk\bigl(G[m]/N[m]\bigr)$ with representing $k$\=/$\s$\=/algebra \begin{align*}
        k\left\{\sk\bigl(G[m]/N[m]\bigr)\right\}=\bigcup_{i\in\mathbb{N}}k\bigl[\bigl(G[m]/N[m]\bigr)[i]\bigr].
    \end{align*} 
    Let $i\in\mathbb{N}$. Let us show that $G[m+i]/N[m+i]$ is a $\s$\=/closed subgroup of $\bigl(G[m]/N[m]\bigr)[i]$. 
    
    For each $\tau\in T_\s[i]$, we can consider the morphism of algebraic groups \begin{align*}
        \tau_{m+i,i}\colon \G[m+i]\rightarrow{^\tau}\G[m],\ (g_\gamma)_{\gamma\in T_\s[m+i]}\mapsto (g_{\tau\gamma})_{\gamma\in T_\s[m]}.
    \end{align*}
    Since $\tau(\I(G[m]))\subseteq\I(G[m+i])$, for each $\tau\in T_\s[i]$ we have induced restriction $\tau_{m+i,i}\colon G[m+i]\rightarrow{^\tau}G[m]$. That is, for each $\tau\in T_\s[i]$ we have a morphism \begin{align*}
        G[m+i]\xrightarrow{\tau_{m+i,i}} {^\tau}G[m]\rightarrow{^\tau}\bigl(G[m]/N[m]\bigr),
    \end{align*}  whose kernel is the closed subgroup of $G[m+i]$ defined by $\tau(\I(N[m]))\subseteq k\bigl[G[m+i]\bigr]$. Then the kernel of the product morphism \begin{align*}
        G[m+i]\rightarrow\prod_{\tau\in T_\s[i]}{^\tau}\bigl(G[m]/N[m]\bigr)=\bigl(G[m]/N[m]\bigr)[i]
    \end{align*} is defined by 
        $\bigl(\{\tau(\I(N[m]))\ |\ \tau\in T_\s[i]\}\bigr)$, which, by the choice of $m$, is equal to $\I(N[m+i])$. Therefore, \begin{align*}
            G[m+i]/N[m+i]\hookrightarrow \bigl(G[m]/N[m]\bigr)[i]
        \end{align*}
        is a closed embedding, and hence for each $i\in\mathbb{N}$, $G[m+i]/N[m+i]$ is a closed subgroup of $\bigl(G[m]/N[m]\bigr)[i]$. 
        That is, the dual morphism of $k$\=/algebras \begin{align}\label{eq: surjective}
            k\bigl[\bigl(G[m]/N[m]\bigr)[i]\bigr]\rightarrow k\bigl[G[m+i]/N[m+i]\bigr]
        \end{align}
    is surjective, and hence the induced morphism of $k$\=/$\s$\=/algebras \begin{align*}
        k\bigl\{\sk\bigl(G[m]/N[m]\bigr)\bigr\}=\bigcup_{i\in\mathbb{N}}k\bigl[\bigl(G[m]/N[m]\bigr)[i]\bigr]\rightarrow\bigcup_{i\in\mathbb{N}}k\bigl[G[m+i]/N[m+i]\bigr]=k\{G/N\}
    \end{align*}
    is also surjective. Therefore, $G/N\hookrightarrow\sk\bigl(G[m]/N[m]\bigr)$ is a $\s$\=/closed embedding, and $G/N$ is a $\s$\=/closed subgroup of $\sk\bigl(G[m]/N[m]\bigr)$ as required. 
    
    The coordinate ring for $(G/N)[i]$, the $i$-th order Zariski closure of $G/N$ in $\sk\bigl(G[m]/N[m]\bigr)$, is the image of $k[(G[m]/N[m])[i]]$ in $k\{G/N\}$, which, by (\ref{eq: surjective}), is $k\bigl[G[m+i]/N[m+i]\bigr]$ as required.
\end{proof}

\begin{example}
    Let us use the quotient group $(H\rtimes G)/(N\rtimes G)\cong H$ described in \Cref{ex: quotients example} to demonstrate \Cref{prop: zariskis of quotient}. Let $N[i]$ and $H[i]$ denote the $i$-th order Zariski closures of $N$ and $H$ in $\mathbb{G}_a$ respectively, and let $G[i]$ denote the $i$-th order Zariski closure of $G$ in $\mathbb{G}_m$. Recall (\Cref{ex: zariskis}) that for each $i\in\mathbb{N}$, $H[i]\cong \mathbb{G}_a^{i+1}$ and $G[i]\cong \mathbb{G}_m^{i+1}$, and notice that $N[i]\cong \mathbb{G}_a$ for all $i\in\mathbb{N}$. 
    Therefore, in $\mathbb{G}_a\rtimes \mathbb{G}_m$, for each $i\in\mathbb{N}$, \begin{align*}
        (H\rtimes G)[i]=H[i]\rtimes G[i]=\mathbb{G}_a^{i+1}\rtimes \mathbb{G}_m^{i+1} \text{ and } (N\rtimes G)[i]=N[i]\rtimes G[i]=\mathbb{G}_a\rtimes \mathbb{G}_m^{i+1}.
    \end{align*}
    That is, $(H\rtimes G)[0]/(N\rtimes G)[0]\cong 0\rtimes 1$, and for each $i\geq 1$, \begin{align*}
        (H\rtimes G)[i]/(N\rtimes G)[i]&\cong\mathbb{G}_a^{i}\rtimes 1.
    \end{align*}
    Notice that $(H\rtimes G)/(N\rtimes G)$ is not a $\s$\=/closed subgroup of $\sk\bigl((H\rtimes G)[0]/(N\rtimes G)[0]\bigr)$, but it is a $\s$\=/closed subgroup of $\sk\bigl((H\rtimes G)[1]/(N\rtimes G)[1]\bigr)$.
\end{example}

\begin{corollary}\label[corollary]{the: invariants of quotient}
    Let $G$ be a $\s$\=/algebraic group and let $N$ be a normal $\s$\=/closed subgroup of $G$. Then
        $a_d(G)=a_d(N)+a_d(G/N)$
    for each $-1\leq d\leq n$, and in particular, \begin{align*}
        \sd(G)=\sd(N)+\sd(G/N)\text{ and }\st(G)=\max\{\st(N),\st(G/N)\}.\end{align*}
\end{corollary}
\begin{proof}
Let $(G[i])_{i\in\mathbb{N}}$ and $(N[i])_{i\in\mathbb{N}}$ be the Zariski closures of $G$ and $N$ in some algebraic group $\G$ respectively.
    By \Cref{prop: zariskis of quotient}, there exists $m\in\mathbb{N}$ such that $G/N$ is a $\s$\=/closed subgroup of $\sk\bigl(G[m]/N[m]\bigr)$, and such that for each $i\in\mathbb{N}$, the $i$-th order Zariski closure of $G/N$ in $G[m]/N[m]$ is $(G/N)[i]=G[m+i]/N[m+i]$. 
    By \Cref{the: exist dim poly}, there exist dimension polynomials $\omega_G$, $\omega_N$ and $\omega_{G/N}$, for $G$, $N$ and $G/N$ respectively. For all $i\in\mathbb{N}$, $\dim((G/N)[i])=\dim(G[m+i]/N[m+i])=\dim(G[m+i])-\dim(N[m+i])$ and hence for large $i\in\mathbb{N}$, \begin{align*}
        \omega_G(m+i)=\omega_N(m+i)+\omega_{G/N}(i).
    \end{align*}
    By letting $i$ tend to infinity, we see that $\omega_G$ and $\omega_N+\omega_{G/N}$ must have the same degree and leading coefficient, which yields the required result.    
\end{proof}

\begin{example}\label[example]{ex: invariants of example}
    Let us demonstrate \Cref{the: invariants of quotient} via \Cref{ex: quotients example}. The dimension polynomials of the Zariski closures of $H\rtimes G$ and $N\rtimes G$ with respect to $\mathbb{G}_a\rtimes \mathbb{G}_m$ are $2(i+1)$ and $(i+1)+1$ respectively (See \Cref{fig: invariants of ex} for a visualisation of $(H\rtimes G)[3]$ and $(N\rtimes G)[3]$). Now, $(H\rtimes G)/(N\rtimes G)=H$, and the dimension polynomial for the Zariski closures of $H$ in $\mathbb{G}_a$ is $(i+1)$. 
That is, $a_0(H\rtimes G)=a_0((H\rtimes G)/(N\rtimes G))=a_0(N\rtimes G)=\infty$, and $a_2(H\rtimes G)=a_2((H\rtimes G)/(N\rtimes G))=a_2(N\rtimes G)=0$. Further, $2=a_1(H\rtimes G)=a_1(N\rtimes G)+a_1((H\rtimes G)/(N\rtimes G))=1+1$ as expected.
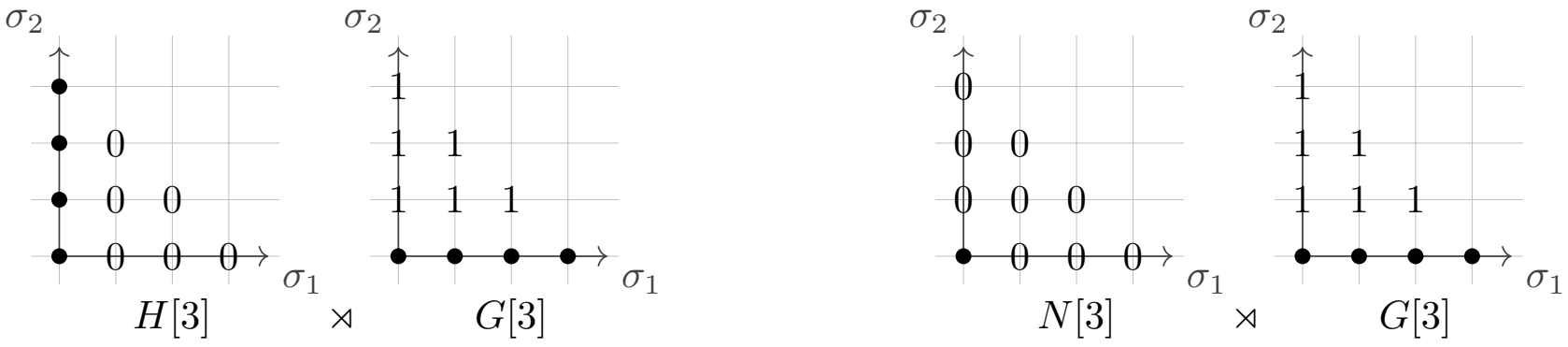
\begin{figure}[!htbp]
    \centering
    \scalebox{0.8}{
        \begin{tikzpicture}
        \draw[step=0.5cm,lightgray,very thin] (-4.25,-0.25) grid (-2.05,1.95);
\draw[darkgray,->] (-4,0) -- (-2.15,0) node[anchor=north west] {$\s_1$};
\draw[darkgray,->] (-4,0) -- (-4,1.85) node[anchor=south east] {$\s_2$};
\fill (-4,0) circle(2pt) (-4,0.5) circle(2pt) (-4,1) circle(2pt) (-4,1.5) circle(2pt);
\node(a) at (-3.5,0) {0};
\node(b) at ([xshift=0.5cm]$(a)$) {0};
\node(c) at ([yshift=0.5cm]$(a)$) {0};
\node(d) at ([xshift=0.5cm]$(b)$) {0};
\node(d) at ([xshift=0.5cm]$(c)$) {0};
\node(d) at ([yshift=0.5cm]$(c)$) {0};
\node at (-3,-0.55) {$H[3]$};
\node at (-1.5,-0.55) {$\rtimes$};
\draw[step=0.5cm,lightgray,very thin] (-1.25,-0.25) grid (0.95,1.95);
\draw[darkgray,->] (-1,0) -- (0.85,0) node[anchor=north west] {$\s_1$};
\draw[darkgray,->] (-1,0) -- (-1,1.85) node[anchor=south east] {$\s_2$};
\fill (-1,0) circle(2pt) (-0.5,0) circle(2pt) (0,0) circle(2pt) (0.5,0) circle(2pt);
\node(a) at (-1,0.5) {1};
\node(b) at ([xshift=0.5cm]$(a)$) {1};
\node(c) at ([yshift=0.5cm]$(a)$) {1};
\node(d) at ([xshift=0.5cm]$(b)$) {1};
\node(d) at ([xshift=0.5cm]$(c)$) {1};
\node(d) at ([yshift=0.5cm]$(c)$) {1};
\node at (0,-0.55) {$G[3]$};
\draw[step=0.5cm,lightgray,very thin] (3.75,-0.25) grid (5.95,1.95);
\draw[darkgray,->] (4,0) -- (5.85,0) node[anchor=north west] {$\s_1$};
\draw[darkgray,->] (4,0) -- (4,1.85) node[anchor=south east] {$\s_2$};
\fill (4,0) circle(2pt);
\node(a) at (4.5,0) {0};
\node(b) at ([xshift=0.5cm]$(a)$) {0};
\node(c) at ([yshift=0.5cm]$(a)$) {0};
\node(d) at ([xshift=0.5cm]$(b)$) {0};
\node(d) at ([xshift=0.5cm]$(c)$) {0};
\node(d) at ([yshift=0.5cm]$(c)$) {0};
\node(x) at (4,0.5) {0};
\node(y) at ([yshift=0.5cm]$(x)$) {0};
\node(z) at ([yshift=0.5cm]$(y)$) {0};
\node at (5,-0.55) {$N[3]$};
\node at (6.5,-0.55) {$\rtimes$};
\draw[step=0.5cm,lightgray,very thin] (6.75,-0.25) grid (8.95,1.95);
\draw[darkgray,->] (7,0) -- (8.85,0) node[anchor=north west] {$\s_1$};
\draw[darkgray,->] (7,0) -- (7,1.85) node[anchor=south east] {$\s_2$};
\fill (7,0) circle(2pt) (7.5,0) circle(2pt) (8,0) circle(2pt) (8.5,0) circle(2pt);
\node(a) at (7,0.5) {1};
\node(b) at ([xshift=0.5cm]$(a)$) {1};
\node(c) at ([yshift=0.5cm]$(a)$) {1};
\node(d) at ([xshift=0.5cm]$(b)$) {1};
\node(d) at ([xshift=0.5cm]$(c)$) {1};
\node(d) at ([yshift=0.5cm]$(c)$) {1};
\node at (8,-0.55) {$G[3]$};
\end{tikzpicture}}
\caption{\Cref{ex: invariants of example}: Visualising the Zariski closures of $H\rtimes G$ and $N\rtimes G$}
\label{fig: invariants of ex}
\end{figure}
\end{example}

\subsection{Fat Subfunctors}

While $\phi\colon G\rightarrow H$ being a quotient morphism of $\s$\=/algebraic groups means that $\phi(G)=H$, it does not mean that for each $k$\=/$\s$\=/algebra $R$, $\phi_R(G(R))=H(R)$ (see \Cref{ex: fat subfunctor}). Indeed, the functor $R\mapsto \phi_R(G(R))$ need not be a $\s$\=/variety. We will see that $\phi\colon G\rightarrow H$ being a quotient morphism corresponds to the functor $R\mapsto \phi_R(G(R))$ being fat as a subfunctor of $H$. This characterisation of quotient morphisms will prove to be useful for establishing the second and third isomorphism theorems for $\s$\=/algebraic groups, as generalisations of the corresponding results for abstract groups. 
See \cite[Section 4]{wibmer2021almost} for the ordinary $\s$\=/algebraic group analogue, and \cite[Section 5b]{milne2017algebraic} for the algebraic group analogue.

For $k$\=/algebras $R$ and $S$, a morphism $\varphi\colon R\rightarrow S$ is called faithfully flat if for every morphism $\psi\colon A\rightarrow B$ of $R$\=/modules, 
        $\psi\colon A\rightarrow B$ is injective if and only if $(\psi\otimes S)\colon A\otimes_R S\rightarrow B\otimes_R S$ is injective.
    Then we call $S$ a faithfully flat $R$\=/algebra.
    If $\varphi\colon R\rightarrow S$ is a morphism of $k$\=/$\s$\=/algebras such that the underlying morphism of $k$\=/algebras is faithfully flat, we call $S$ a \textbf{faithfully flat $R$\=/$\s$\=/algebra}.

    \begin{definition}
        Let $F$ be a functor from $k$\=/$\s$\=/$\operatorname{Alg}$ to $\operatorname{Sets}$. A subfunctor $D$ of $F$ is called \textbf{fat} if for each $k$\=/$\s$\=/algebra $R$ and each $f\in F(R)$, there exists a faithfully flat $R$\=/$\s$\=/algebra $S$ such that the image of $f$ in $F(S)$ lies in $D(S)$.
    \end{definition}

    It is clear that if $D$ is a fat subfunctor of $E$ and $E$ is a fat subfunctor of $F$, then $D$ is a fat subfunctor of $F$. This follows from the fact that if $S$ is a faithfully flat $R$\=/$\s$\=/algebra and $S'$ is a faithfully flat $S$\=/$\s$\=/algebra, then $S'$ is a faithfully flat $R$\=/$\s$\=/algebra.

    \begin{example}\label[example]{ex: fat subfunctor}
        Consider the quotient morphism $\phi\colon H\rtimes G\rightarrow H$ from \Cref{ex: quotients example}. Then \begin{align*}
            \phi_R((H\rtimes G)(R))=\{\s_2(r)\ |\ r\in R,\ \s_1(r)=0\}.
        \end{align*}
        for each $k$\=/$\s$\=/algebra $R$.
        Suppose that we have a $k$\=/$\s$\=/algebra $R$ and $h\in R$ such that $\s_1(h)=0$ but there is no $r\in R$ with $\s_2(r)=h$ (for example, consider $R=k\{y\}/[\s_1(y)]$ and take $h=y$). Then $h\in H(R)$ but $h\not\in \phi_R((H\rtimes G)(R))$, so $\phi_R((H\rtimes G)(R))\neq H(R)$.
        In this case, \begin{align*}
            S=R\{x\}/[\s_2(x)-h]\cong R[x,\s_1(x),\s_1^2(x),\dots]
        \end{align*} is a free $R$\=/module, and hence is a faithfully flat $R$\=/$\s$\=/algebra. Further, the image of $h$ in $H(S)$ lies in $\phi_S((H\rtimes G)(S))$. So $R\rightsquigarrow \phi_R((H\rtimes G)(R))$ is fat in $H$.
    \end{example}

    \begin{lemma}\label[lemma]{lem: GR over NR fat in G over N}
        Let $G$ be a $\s$\=/algebraic group and let $N$ be a normal $\s$\=/closed subgroup of $G$. Then $R\rightsquigarrow G(R)/N(R)$ is a fat subfunctor of $G/N$.
    \end{lemma}
    \begin{proof}
    This is analogous to \cite[Lemma 4.8]{wibmer2021almost}. 
    For any $k$\=/$\s$\=/algebra $R$, the group morphism $G(R)\rightarrow (G/N)(R)$ is given by restricting $k\{G\}\rightarrow R$ to $k\{G/N\}\rightarrow R$. Since $N(R)=\ker\bigl(G(R)\rightarrow (G/N)(R)\bigr)$, $G(R)\rightarrow (G/N)(R)$ factors through $G(R)/N(R)$. That is, we can consider $R\rightsquigarrow G(R)/N(R)$ to be a subfunctor of $G/N$. Further, any element in $(G/N)(R)$ that is the image of an element in $G(R)$ lies in the subgroup $G(R)/N(R)\leq (G/N)(R)$. Let us show that $R\rightsquigarrow G(R)/N(R)$ is a fat subfunctor of $G/N$.

        Let $R$ be a $k$\=/$\s$\=/algebra and let $\bar{g}\in (G/N)(R)$, so $\bar{g}\colon k\{G/N\}\rightarrow R$ is a $k$\=/$\s$\=/algebra morphism. Let us find a faithfully flat $R$\=/$\s$\=/algebra $S$ such that $\bar{g}\in G(S)/N(S)$. Since the inclusion $k\{G/N\}\rightarrow k\{G\}$ is a morphism of $k$\=/Hopf algebras, $k\{G\}$ is a faithfully flat $k\{G/N\}$\=/$\s$\=/algebra \cite[Section 14.1, page 109]{waterhouse2012introduction}.
        We can form the tensor product $S=k\{G\}\otimes_{k\{G/N\}}R$ using the inclusion on the left hand side and $\bar{g}$ on the right hand side. This is a faithfully flat $R$\=/$\s$\=/algebra via $r\mapsto 1\otimes r$ \cite[Section 13.3, page 105]{waterhouse2012introduction}. The image of $\bar{g}$ in $(G/N)(S)$ is the morphism $k\{G/N\}\rightarrow R\rightarrow  S$, $a\mapsto 1\otimes \bar{g}(a)=a\otimes 1$. 
        Consider the element $g\in G(S)$, such that $g\colon k\{G\}\rightarrow S$, $a\mapsto a\otimes 1$, Clearly $\bar{g}$ is the restriction of $g$ to $k\{G/N\}$, so $\bar{g}$ is the image of an element in $G(S)$ and hence lies in $G(S)/N(S)$ as required.        
    \end{proof}

    \begin{lemma}\label[lemma]{lem: quotient iff fat}
        A morphism $\phi\colon G\rightarrow H$ of $\s$\=/algebraic groups is a quotient morphism if and only if the subfunctor $R\rightsquigarrow \phi_R(G(R))$ of $H$ is a fat subfunctor.
    \end{lemma}
    \begin{proof}
        This is analogous to a result in the ordinary case \cite[Proposition 4.10]{wibmer2021almost}. 
        Suppose that $\phi$ is a quotient morphism, and $N=\ker(\phi)$. Then $H\cong G/N$, and since by \Cref{lem: GR over NR fat in G over N}, $R\rightsquigarrow G(R)/N(R)$ is fat in $G/N$, $R\rightsquigarrow \phi_R(G(R))$ is fat in $H$.
        Now, suppose that the subfunctor $R\rightsquigarrow \phi_R(G(R))$ of $H$ is fat, we will prove that $\phi^*\colon k\{H\}\rightarrow k\{G\}$ is injective. Consider $\id_{k\{H\}}\in H(k\{H\})$. 
        There exists a faithfully flat morphism $h\colon k\{H\}\rightarrow S$ such that the image of $\id_{k\{H\}}$ in $H(S)$, which is $h$ itself, lies in $G(S)$. That is to say, there exists $g\colon k\{G\}\rightarrow S$ such that $h=g\circ \phi^*$. Since $h$ is faithfully flat, it is injective, hence $\phi^*$ is injective. That is, $\phi$ is a quotient morphism as required. 
    \end{proof}

    \section{Isomorphism Theorems}\label{sec: iso thms}

    We will now use \Cref{lem: quotient iff fat} to prove the second and third isomorphism theorems for $\s$\=/algebraic groups. The steps taken here are analogous to the ordinary case (see \cite[Section 5]{wibmer2021almost}). We firstly recall and prove some necessary preliminaries.

    Notice that if $\psi\colon R\rightarrow S$ is injective, and $X$ is a $\s$\=/variety, then $X(R)\rightarrow X(S)$ is injective, so we can consider $X(R)\subseteq X(S)$. This is not the case for a general functor from $k$\=/$\s$\=/$\operatorname{Alg}$ to $\operatorname{Sets}$.

    \begin{lemma}\label[lemma]{lem: intersecting varieties}
        Let $Y$ be a $\s$\=/closed $\s$\=/subvariety of a $\s$\=/variety $X$ over $k$. Let $\psi\colon R\rightarrow S$ be a faithfully flat morphism of $k$\=/$\s$\=/algebras. Then, as subsets of $X(S)$, \begin{align*}
            Y(R)=X(R)\cap Y(S).
        \end{align*}
    \end{lemma}
    \begin{proof}
        Since $Y(R)\rightarrow Y(S)$ is injective, as subsets of $X(S)$, $Y(R)\subseteq Y(S)$, and the $\subseteq$ inclusion follows.
Let $f\in X(S)$ such that $f\in X(R)$ and $f\in Y(S)$. This means that there exists $g\colon k\{X\}\rightarrow R$, and $h\colon k\{Y\}\rightarrow S$ such that $f=\psi\circ g=h\circ \iota^*$, where $\iota^*\colon k\{X\}\rightarrow k\{Y\}$ is the dual to the inclusion $Y\subseteq X$. We would like to show that there exists $f'\colon k\{Y\}\rightarrow R$ such that $f=\psi\circ f'\circ \iota^*$. Let $a\in k\{Y\}$. As $\iota^*$ is surjective, there exists $b\in k\{X\}$ such that $\iota^*(b)=a$. Let $f'(a)=g(b)\in R$. This is well\=/defined as $\psi$ is injective, and for all $b\in k\{X\}$, $f(b)=(\psi\circ f'\circ \iota^*)(b)$ as required. Hence we can consider $f\in Y(R)$.
    \end{proof}

    For a $k$\=/$\s$\=/algebra $R$ and a morphism $\phi\colon G\rightarrow H$ of $\s$\/algebraic groups, by \Cref{lem: quotient iff fat}, for every $g\in \phi(G)(R)$ there is a faithfully flat $R$\=/$\s$\=/algebra $S$ such that $g\in \phi_S(G(S))$. It follows from the previous lemma that, the elements of $\phi(G)(R)$ are precisely the elements of $H(R)$ with this property (this is analogous to \cite[Lemma 5.4]{wibmer2021almost}).

We recall an important property of faithfully flat algebras.
    Let $R$ be a $k$\=/$\s$\=/algebra and let $S$ be a faithfully flat $R$\=/$\s$\=/algebra. One can consider $\alpha,\beta\colon S\rightarrow S\otimes_R S$, $\alpha(s)=1\otimes s$, $\beta(s)=s\otimes 1$. Clearly, for any element $s\in S$ that is the image of an element in $R$, $\alpha(s)=\beta(s)$. 
    In fact, the elements $s\in S$ such that $\alpha(s)=\beta(s)$ are precisely the elements in $S$ that lie in the image of $R$, and since $R\rightarrow S$ is injective, there is a unique choice of $r\in R$ mapping to such an $s$ \cite[Section 13.1, page 104]{waterhouse2012introduction}. It follows that if $X$ is a $\s$\=/variety, then the sequence
        $X(R)\rightarrow X(S)\rightrightarrows X(S\otimes_R S)$
    is exact.

    \begin{lemma}\label[lemma]{lem: extension of morphism}
        Let $X$ and $Y$ be $\s$\=/varieties and let $D$ be a fat subfunctor of $X$. Then a morphism $\phi\colon D\rightarrow Y$ of functors extends uniquely to a morphism $\tilde{\phi}\colon X\rightarrow Y$ of $\s$\=/varieties.
    \end{lemma}
    \begin{proof}
This is analogous to a result in the ordinary case \cite[Lemma 5.5]{wibmer2021almost}.
        Let $R$ be a $k$\=/$\s$\=/algebra and let $x\in X(R)$. There exists a faithfully flat $R$\=/$\s$\=/algebra $S$ such that the image $d$ of $x$ in $X(S)$ lies in $D(S)$.
Since $d\in D(S)\subseteq X(S)$ is the image of an element $x\in X(R)$, its images under $D(\alpha)$ and $D(\beta)$ in $D(S\otimes_R S)\subseteq X(S\otimes_R S)$ are equal (see the discussion above). Therefore, the images of $\phi_S(d)$ in $Y(S\otimes_RS)$ under $Y(\alpha)$ and $Y(\beta)$ are equal. Hence, there is a unique $y\in Y(R)$ whose image in $Y(S\otimes_R S)$ is equal to $\phi_S(d)$. Then $y$ is the unique choice of $\tilde{\phi}_R(x)$ so that $\tilde{\phi}$ extends $\phi$.

        Let us show that this construction doesn't depend on the choice of the faithfully flat $R$\=/$\s$\=/algebra $S$.
        Suppose that $S_1$, $S_2$ are two faithfully flat $R$\=/$\s$\=/algebras such that the images $d_1$ and $d_2$ of $x$ in $X(S_1)$ and $X(S_2)$ lie in $D(S_1)$ and $D(S_2)$ respectively. There are unique elements $y_1,y_2\in Y(R)$ such that their images in $Y(S_1)$ and $Y(S_2)$ are equal to $\phi_{S_1}(d_1)$ and $\phi_{S_2}(d_2)$ respectively. Now, $S=S_1\otimes_R S_2$ is a faithfully flat $R$\=/$\s$\=/algebra \cite[Section 13.3, page 106]{waterhouse2012introduction}, and the images of $d_1$ and $d_2$ in $D(S)\subseteq X(S)$ are both equal to $x$. That is, $\phi_S(d_1)=\phi_S(d_2)$, and there is a unique element in $Y(R)$ mapping to this element in $Y(S)$. Since both $y_1$ and $y_2$ map to this, they are equal and hence the choice of $\tilde{\phi}_R(x)=y\in Y(R)$ is well-defined.
    \end{proof}

    \begin{corollary}\label[corollary]{cor: isomorphism extends}
        Let $X$ and $Y$ be $\s$\=/varieties over $k$, and let $D$ and $D'$ be fat subfunctors of $X$ and $Y$ respectively. Then any isomorphism $\phi\colon D\rightarrow D'$ of functors extends uniquely to an isomorphism $X\rightarrow Y$ of $\s$\=/varieties.
    \end{corollary}
    \begin{proof}
    By \Cref{lem: extension of morphism}, we can find unique extensions $X\rightarrow Y$ and $Y\rightarrow X$ of the maps $D\rightarrow D'\hookrightarrow Y$ and $D'\rightarrow D\hookrightarrow X$ respectively. It is by uniqueness of the extensions of $\id_D=\phi^{-1}\circ \phi$ and $\id_{D'}=\phi\circ\phi^{-1}$ that we can see that $X\rightarrow Y$ and $Y\rightarrow X$ must be inverses.
    \end{proof}

    \begin{lemma}\label[lemma]{lem: extension reprects groups}
    Let $G$ and $H$ be $\s$\=/algebraic groups over $k$, let $D$ be a fat subfunctor of $G$, and let $\phi\colon D\rightarrow H$ be a morphism of functors. Suppose that for every $k$\=/$\s$\=/algebra $R$, $D(R)$ is a subgroup of $G(R)$, and that $\phi_R$ is a group morphism. Then the extension $\tilde{\phi}\colon G\rightarrow H$ whose existence is proven in \Cref{lem: extension of morphism} is a morphism of $\s$\=/algebraic groups.
    \end{lemma}
    \begin{proof}
        Let $R$ be a $k$\=/$\s$\=/algebra and let $g_1,g_2\in G(R)$. There exist faithfully flat $R$\=/$\s$\=/algebras $S_1$ and $S_2$ such that the images $d_1$ and $d_2$ of $g_1$ and $g_2$ in $G(S_1)$ and $G(S_2)$ lie in $D(S_1)$ and $D(S_2)$ respectively. Then $S=S_1\otimes_R S_2$ is a faithfully flat $R$\=/$\s$\=/algebra and we can consider $d_1$ and $d_2$ to be in $D(S)\subseteq X(S)$. Then $\tilde{\phi}_R(g_1)$, $\tilde{\phi}_R(g_2)$ and $\tilde{\phi}_R(g_1g_2)$ are elements in $H(R)$ whose images in $H(S)$ are equal to $\phi_S(d_1)$, $\phi_S(d_2)$ and $\phi_S(d_1d_2)$ respectively. Since $\phi_S(d_1)\phi_S(d_2)=\phi_S(d_1d_2)$, the images of $\tilde{\phi}_R(g_1)\tilde{\phi}_R(g_2)$ and $\tilde{\phi}_R(g_1g_2)$ in $H(S)$ are equal. That is, $\tilde{\phi}_R(g_1)\tilde{\phi}_R(g_2)=\tilde{\phi}_R(g_1g_2)$ in $H(R)$ as required.
    \end{proof}

\begin{lemma}\label[lemma]{lem: image of normal normal}
    Let $\phi\colon G\rightarrow H$ be a quotient morphism of $\s$\=/algebraic groups and let $N$ be a normal $\s$\=/closed subgroup of $G$. Then $\phi(N)$ is a normal $\s$\=/closed subgroup of $H$.
\end{lemma}
\begin{proof}
    We know that $\phi(N)$ is a $\s$\=/closed subgroup of $H$. Let $R$ be a $k$\=/$\s$\=/algebra and let $h\in H(R)$, $n'\in \phi(N)(R)$. There exist faithfully flat $R$\=/$\s$\=/algebras $S_1$ and $S_2$ and elements $g\in G(S_1)$, $n\in N(S_2)$ such that $h=\phi_{S_1}(g)$ and $n'=\phi_{S_2}(n)$. Then $S=S_1\otimes_R S_2$ is a faithfully flat $R$\=/$\s$\=/algebra, and we can consider $g\in G(S)$ and $n\in N(S)$. Since $N$ is normal in $G$, $gng^{-1}\in N(S)$, and hence $hn'h^{-1}\in \phi_{S}(N(S))\subseteq \phi(N)(S)$. Then \begin{align*}
        hn'h^{-1}\in H(R)\cap \phi(N)(S)=\phi(N)(R)
    \end{align*}
    by \Cref{lem: intersecting varieties}. That is, $\phi(N)(R)$ is normal in $H(R)$ and hence $\phi(N)$ is normal in $H$.
\end{proof}

For the second isomorphism theorem, we introduce the product of subgroups (when one normalises the other).

\begin{definition}\label[definition]{def: product subgroups}
    Let $G$ be a $\s$\=/algebraic group and let $H$ and $N$ be $\s$\=/closed subgroups of $G$ such that $H$ normalises $N$ (that is, for all $k$\=/$\s$\=/algebras $R$, $h\in H(R)$, $n\in N(R)$, $hnh^{-1}\in N(R)$). Consider the semi\=/direct product $N\rtimes H$, the $\s$\=/algebraic group with underlying $\s$\=/variety $N\times H$ and group law $(n_1,h_1)\cdot (n_2,h_2)=(n_1h_1n_2h_1^{-1},h_1h_2)$. 
    With this group law, \begin{align*}
        m\colon N\rtimes H\rightarrow G,\ (n,h)\mapsto nh
    \end{align*}
    is a morphism of $\s$\=/algebraic groups, and we can consider 
    its image $m(N\rtimes H)=HN=NH$. This is a $\s$\=/closed subgroup of $G$, in fact it is the smallest $\s$\=/closed subgroup of $G$ containing both $N$ and $H$.
\end{definition}

Since $m\colon N\rtimes H\rightarrow HN$ is a quotient morphism, by \Cref{lem: quotient iff fat},
$R\rightsquigarrow H(R)N(R)=N(R)H(R)$ is a fat subfunctor of $HN$. Further, as $N\rtimes 1$ is normal in $N\rtimes H$, $m(N\rtimes 1)=N$ is normal in $HN$ by \Cref{lem: image of normal normal}.

We are now ready to state the partial difference algebraic group analogue to the second isomorphism theorem. 

\begin{theorem}\label{the: second iso thm}
    Let $G$ be a $\s$\=/algebraic group and let $H$ and $N$ be $\s$\=/closed subgroups of $G$ such that $H$ normalises $N$. Then there is a canonical isomorphism \begin{align*}
        H/(H\cap N)\rightarrow HN/N
    \end{align*}
    of $\s$\=/algebraic groups.
\end{theorem}
\begin{proof}
This is analogous to a result in the ordinary case \cite[Theorem 5.8]{wibmer2021almost}, as well as the classical result for algebraic groups \cite[Theorem 5.52]{milne2017algebraic}. 
Of course for each $k$\=/$\s$\=/algebra $R$ there is a canonical group morphism $\phi_R\colon H(R)/((H\cap N)(R))\rightarrow H(R)N(R)/N(R)$, giving rise to a morphism \begin{align*}
        \phi\colon (R\rightsquigarrow H(R)/(H\cap N)(R))\rightarrow(R\rightsquigarrow H(R)N(R)/N(R))
    \end{align*} of functors. By \Cref{lem: quotient iff fat}, $R\rightsquigarrow H(R)/(H\cap N)(R)$ is fat in $H/(H\cap N)$. Since $R\rightsquigarrow H(R)N(R)$ is fat in $HN$, $R\rightsquigarrow H(R)N(R)/N(R)$ is fat in $R\rightsquigarrow (HN)(R)/N(R)$. Again by \Cref{lem: quotient iff fat}, $R\rightsquigarrow (HN)(R)/N(R)$ is fat in $HN/N$, and since a fat subfunctor of a fat subfunctor is fat, $R\rightsquigarrow H(R)N(R)/N(R)$ is fat in $HN/N$. By \Cref{cor: isomorphism extends}, $\phi$ extends uniquely to an isomorphism $H/(H\cap N)\rightarrow HN/N$ of $\s$\=/varieties, which is a morphism of $\s$\=/algebraic groups by \Cref{lem: extension reprects groups}.
\end{proof} 

We now see the analogue to the third isomorphism theorem. In particular, the correspondence between normal $\s$\=/closed subgroups of $G$ containing $N$ and normal $\s$\=/closed subgroups of $G/N$ will be useful for later proofs in this article concerning almost\=/simple $\s$\=/algebraic groups (see, for example, \Cref{prop: h1 h2 almost simple iff} and \Cref{the: jordan holder theorem}).
    
\begin{theorem}\label{the: third iso thm}
    Let $G$ be a $\s$\=/algebraic group and let $N$ be a normal $\s$\=/closed subgroup of $G$, so there is a canonical quotient morphism (\Cref{the: existence of quotients}) $\pi\colon G\rightarrow G/N$. There is a one to one correspondence between $\s$\=/closed subgroups $H$ of $G$ containing $N$ and $\s$\=/closed subgroups $H'$ of $G/N$. This restricts to a correspondence between normal $\s$\=/closed subgroups $H$ of $G$ containing $N$ and  normal $\s$\=/closed subgroups $H'$ of $G/N$, in which case there is an isomorphism \begin{align*}
        G/H\rightarrow(G/N)/(H/N).
    \end{align*}
\end{theorem}
\begin{proof}
This is analogous to a result in the ordinary case \cite[Theorem 5.9]{wibmer2021almost}, as well as the classical result for algebraic groups \cite[Theorem 5.55]{milne2017algebraic}. The correspondence of $\s$\=/closed subgroups $H$ of $G$ containing $N$ and $\s$\=/closed subgroups $H'$ of $G/N$ is given by $H\mapsto \pi(H)=H/N$, and $H'\mapsto \pi^{-1}(H')$. Let us prove that these are in fact inverses to each other. 
    
    Let $H$ be a $\s$\=/closed subgroup of $G$. Let $R$ be a $k$\=/$\s$\=/algebra, and let $h\in (\pi^{-1}(\pi(H)))(R)$. That is, $\pi_R(h)\in (\pi(H))(R)$. There exists a faithfully flat $R$\=/$\s$\=/algebra $S$ and $g\in H(S)$ such that $\pi_R(h)=\pi_S(g)$. Then $hg^{-1}$ is in the kernel of $\pi_S$, which is $N(S)\subseteq H(S)$. Therefore $h\in H(S)$, so $h\in G(R)\cap H(S)=H(R)$ by \Cref{lem: intersecting varieties}. Therefore $\pi^{-1}(\pi(H))\leq H$, and since the other inclusion is obvious, $H=\pi^{-1}(\pi(H))$.

    Let $H'$ be a $\s$\=/closed subgroup of $G/N$. For a $k$\=/$\s$\=/algebra $R$, $\pi_R\bigl(\pi^{-1}(H')(R)\bigr)\subseteq H'(R)$. Since $\pi(\pi^{-1}(H'))$ is the smallest $\s$\=/closed $\s$\=/subvariety of $G/N$ with $\pi_R\bigl(\pi^{-1}(H')(R)\bigr)\subseteq \bigl( \pi(\pi^{-1}(H'))\bigr)(R)$ for all $k$\=/$\s$\=/algebras $R$, we have $\pi(\pi^{-1}(H'))\leq H'$. Conversely, let $R$ be a $k$\=/$\s$\=/algebra and let $h\in H'(R)\subseteq (G/N)(R)$. By \Cref{lem: quotient iff fat}, there exists a faithfully flat $R$\=/$\s$\=/algebra $S$ and $g\in G(S)$ such that $\pi_S(g)=h$. Clearly, $g\in \pi_S^{-1}(H'(S))=\bigl(\pi^{-1}(H')\bigr)(S)$, hence $h\in \pi_S\bigl(\bigl(\pi^{-1}(H')\bigr)(S)\bigr)\subseteq \bigl(\pi(\pi^{-1}(H'))\bigl)(S)$. Then, $h\in \bigl(\pi(\pi^{-1}(H'))\bigl)(S)\cap H'(R)=\bigl(\pi(\pi^{-1}(H'))\bigl)(R)$ by \Cref{lem: intersecting varieties}. Therefore, $\pi(\pi^{-1}(H'))= H'$.
    
    So we have a one to one correspondence between $\s$\=/closed subgroups $H$ of $G$ containing $N$ and $\s$\=/closed subgroups $H'$ of $G/N$.
    By \Cref{lem: image of normal normal}, if $H$ is a normal $\s$\=/closed subgroup of $G$ (containing $N$), $\pi(H)=H/N$ is a normal $\s$\=/closed subgroup of $G/N$. Conversely, if $H'(R)$ is normal in $(G/N)(R)$ for a $k$\=/$\s$\=/algebra $R$, then $\pi^{-1}_R(H'(R))$ is normal in $G(R)$. So the correspondence restricts to normal $\s$\=/closed subgroups as required. 

    Now, suppose that $H$ is normal in $G$. For each $k$\=/$\s$\=/algebra $R$ we have the isomorphism of functors \begin{align}\label{eq: morphism of functors}
        \bigl(R\rightsquigarrow G(R)/H(R)\bigr)\rightarrow \bigl(R\rightsquigarrow (G(R)/N(R))/(H(R)/N(R))\bigr)
    \end{align}
    given by the canonical isomorphism of groups for each $k$\=/$\s$\=/algebra $R$. Since for each $k$\=/$\s$\=/algebra $R$, $G(R)/N(R)\hookrightarrow (G/N)(R)\rightarrow ((G/N)(R))/((H/N)(R))$ has kernel $H(R)/N(R)$, the functor $R\rightsquigarrow (G(R)/N(R))/(H(R)/N(R))$ can be considered a subfunctor of $R\rightsquigarrow((G/N)(R))/((H/N)(R))$. Let us show it is fat.
    Let $\bar{g}\in (G/N)(R)/(H/N)(R)$. There exists $g\in (G/N)(R)$ such that $\bar{g}$ is the image of $g$. There exists a faithfully flat $R$\=/$\s$\=/algebra $S$ such that $g$ lies in $G(S)/N(S)\subseteq (G/N)(S)$. The image of $g$ in $(G(S)/N(S))/(H(S)/N(S))\subseteq (G/N)(S)/(H/N)(S)$ is therefore equal to the image of $\bar{g}$ in $(G/N)(S)/(H/N)(S)$. That is, $R\rightsquigarrow (G(R)/N(R))/(H(R)/N(R))$ is a fat subfunctor of $R\rightsquigarrow((G/N)(R))/((H/N)(R))$ which is fat in $(G/N)/(H/N)$. Further,
    $R\rightsquigarrow G(R)/H(R)$ is a fat subfunctor of $G/H$. Therefore, the isomorphism (\ref{eq: morphism of functors}) extends to a unique isomorphism $G/H\rightarrow (G/N)/(H/N)$ of $\s$\=/varieties by \Cref{cor: isomorphism extends}, which by \Cref{lem: extension reprects groups} is a morphism of 
    $\s$\=/algebraic groups as required.
\end{proof}

\section{Classes of Difference Algebraic Groups}\label{sec: classes}

We will now consider certain classes of $\s$\=/algebraic groups depending on conditions satisfied by the zero ideals of their representing $k$\=/$\s$\=/algebras. These properties are adapted from the analogous properties in the ordinary case \cite[Section 2]{wibmer2021almost}. In particular, we introduce a difference algebraic analogue to a reduced algebraic group, a perfectly $\s$\=/reduced $\s$\=/algebraic group. The Jordan\=/H\"older property will be proven for this class of $\s$\=/algebraic groups, as this assumption is necessary for certain steps in the proof of \Cref{the: jordan holder theorem}. 

An algebraic group $\G$ over $k$ is reduced if its coordinate ring $k[\G]$ is reduced, that is, if the zero ideal of $k[\G]$ is a radical ideal. 
An algebraic group $\G$ need not be reduced. In particular, consider the algebraic group $\G$ over a field $k$ of positive characteristic $p$ represented by the $k$\=/algebra $k[x,x^{-1}]/(x^p-1)$.
Given an algebraic group $\G$, one can consider the largest reduced closed subscheme of $\G$, denoted $\G_{\operatorname{red}}$. If the $\s$\=/field $k$ is perfect (or in particular, algebraically closed), then $\G_{\operatorname{red}}$ is a closed subgroup of $\G$, and in particular, $\dim(\G_{\operatorname{red}})=\dim(\G)$. 
We will explore largest $\s$\=/closed $\s$\=/subvarieties of a $\s$\=/variety satisfying various desirable properties, and, with particular assumptions on the base $\s$\=/field, find analogous results on the difference dimension invariants.

\begin{definition}
    A $\s$\=/ideal $I$ of a $\s$\=/ring $R$ is \begin{itemize}
    \item \textbf{$\s_j$\=/reflexive} for some $1\leq j\leq n$ if for $f\in R$, $\s_j(f)\in I$ implies $f\in I$,
        \item \textbf{reflexive} if for $f\in R$, $1\leq j\leq n$, $\s_j(f)\in I$ implies $f\in I$,
        \item \textbf{perfect} if for $f\in R$, $r\in\mathbb{N}$ and $\tau_1,\dots,\tau_r\in T_\s$, $\tau_1(f)\cdots\tau_r(f)\in I$ implies $f\in I$.
        \item \textbf{$\s$\=/prime} if it is prime and reflexive.
    \end{itemize}
\end{definition}

It is clear that if a $\s$\=/ideal is $\s$\=/prime, then it is perfect, but the converse is not necessarily true.
For a $\s$\=/ideal $I$ of a $\s$\=/ring $R$, we use $\{I\}$ to denote the perfect closure of $I$, the smallest perfect $\s$\=/ideal containing $I$. For an element $a\in R$, we use $\{[a]\}$ to denote the perfect closure of the $\s$\=/ideal $\s$\=/generated by $a$, to distinguish this from the singleton $\{a\}$. See \cite[Section 2.3, page 121]{levin2008difference} for more information on this construction.

\begin{definition}
    A $k$\=/$\s$\=/algebra $R$ is called reduced/$\s_j$\=/reduced (for some $1\leq j\leq n$)/$\s$\=/reduced/perfectly $\s$\=/reduced/a $\s$\=/domain if its zero ideal is radical/$\s_j$\=/reflexive/reflexive/perfect/$\s$\=/prime. 
    A $\s$\=/variety $X$ is called \textbf{reduced}/\textbf{$\s_j$\=/reduced} (for some $1\leq j\leq n$)/\textbf{$\s$\=/reduced}/\textbf{perfectly $\s$\=/reduced} if its coordinate ring $k\{X\}$ has the corresponding property. 
\end{definition}

We now see the required assumptions on an algebraic group $\G$ for $\sk\G$ to be $\s$\=/reduced and perfectly $\s$\=/reduced.

\begin{lemma}\label[lemma]{lem: alg grp per sigma red}
    For any algebraic group $\G$, $\sk\G$ is $\s$\=/reduced (and hence is $\s_j$\=/reduced for each $1\leq j\leq n$). If $\G$ is smooth and connected, then $\sk\G$ is perfectly $\s$\=/reduced.
\end{lemma}
\begin{proof}
This is analogous to \cite[Example 2.4]{wibmer2021almost}. The zero ideal of $k\{\sk\G\}=\cup_{i\in\mathbb{N}}k[\G[i]]$ is reflexive by construction, it is generated as a $\s$\=/ideal by the zero ideal of $k[\G[0]]=k[\G]$. 
    If $\G$ is smooth and connected, then for each $i\in\mathbb{N}$, $\G[i]=\prod_{\tau\in T_\s[i]}{^\tau}\G$ is smooth and connected. Therefore, $k[\G[i]]$ is an integral domain for each $i\in\mathbb{N}$, and hence $k\{\sk\G\}$ is an integral domain. That is, the zero ideal of $k\{\sk\G\}$ is prime and reflexive, $\sk\G$ is perfectly $\s$\=/reduced. 
\end{proof}

We now introduce the analogous concepts to the maximal reduced closed subscheme $\X_{\operatorname{red}}$ of an affine scheme $\X$, the maximal $\s$\=/closed $\s$\=/subvariety of a $\s$\=/variety $X$ with certain desirable properties. 

\begin{lemma}
    For a $\s$\=/variety $X$ over $k$, there exists a maximal $\s$\=/closed $\s$\=/subvariety that is reduced/$\s_j$\=/reduced (for some $1\leq j\leq n$)/$\s$\=/reduced/perfectly $\s$\=/reduced, denoted $X_{\operatorname{red}}$/$X_{\s_j\text{-}\operatorname{red}}$/$X_{\s\text{-}\operatorname{red}}$/$X_{\operatorname{per}}$ respectively.
\end{lemma}
\begin{proof}
The intersection of radical/$\s_j$\=/reflexive (for $1\leq j\leq n$)/reflexive/perfect $\s$\=/ideals is again a radical/$\s_j$\=/reflexive (for $1\leq j\leq n$)/reflexive/perfect $\s$\=/ideal. Therefore,
for a $\s$\=/ideal $I$, there is a unique smallest radical/$\s_j$\=/reflexive (for $1\leq j\leq n$)/reflexive/perfect $\s$\=/ideal containing it. The required $\s$\=/closed $\s$\=/subvarieties are then those defined by the respective closures of the zero ideal of $k\{X\}$. 
\end{proof}

Clearly, $X$ is $\s$\=/reduced if and only if it is $\s_j$\=/reduced for each $1\leq j\leq n$.
Further, if $X$ is a $\s$\=/variety over $k$, and $1\leq j,l\leq n$, then $(X_{\s_j\text{-}\operatorname{red}})_{\s_l\text{-}\operatorname{red}}=(X_{\s_l\text{-}\operatorname{red}})_{\s_j\text{-}\operatorname{red}}$. Therefore, $X_{\s\text{-}\operatorname{red}}=((X_{\s_1\text{-}\operatorname{red}})_{...})_{\s_n\text{-}\operatorname{red}}$.

Now, it is not necessarily the case that for a $\s$\=/algebraic group $G$, that the $\s$\=/closed $\s$\=/subvarieties $G_{\operatorname{red}}$, $G_{\s_j\text{-}\operatorname{red}}$, $G_{\s\text{-}\operatorname{red}}$ and $G_{\operatorname{per}}$ are $\s$\=/closed subgroups of $G$. One must impose assumptions on the base $\s$\=/field $k$. Even in the ordinary case, one can find a $\s$\=/algebraic group $G$ over a non-inversive $\s$\=/field such that $G_{\s\text{-}\operatorname{red}}$ is not a $\s$\=/closed subgroup of $G$, see \cite[Example 2.12]{wibmer2021almost}. These assumptions are explored in the next lemma.

\begin{lemma}\label[lemma]{lem: tensor of alg preserves props}
    Let $R$ and $S$ be $k$\=/$\s$\=/algebras. \begin{itemize}
        \item[(i)] If $k$ is perfect, and $R$ and $S$ are reduced, then $R\otimes_k S$ is reduced. 
        \item[(ii)] Let $1\leq j\leq n$. If $\s_j\colon k\rightarrow k$ is a bijection, and $R$ and $S$ are $\s_j$\=/reduced, then $R\otimes_k S$ is $\s_j$\=/reduced.
        \item[(iii)] If $k$ is inversive, and $R$ and $S$ are $\s$\=/reduced, then $R\otimes_k S$ is $\s$\=/reduced.
        \item[(iv)] If $k$ is inversive and algebraically closed, and $R$ and $S$ are perfectly $\s$\=/reduced, then $R\otimes_k S$ is perfectly $\s$\=/reduced.
    \end{itemize}
\end{lemma}
\begin{proof}
Part (i) is a standard result of $k$\=/algebras (see \cite[Theorem 3, Section 15.5, A.V.125]{bourbaki1990algebra}).
For Part (ii), we can consider $k$ as an inversive ordinary $\s_j$\=/field, in which case this is a result of ordinary difference algebras, see
\cite[Proposition 2.7(ii)]{wibmer2021almost}.
    Part (iii) follows by applying (ii) for each $1\leq j\leq n$.

    Let us prove part (iv), adapting the method from the ordinary case \cite[Lemma 2.7]{wibmer2021almost}. Firstly notice that combining the fact that over an algebraically closed field, the tensor product of integral domains is again an integral domain, and part (iii), we see that over an inversive algebraically closed $\s$\=/field, the tensor product of $\s$\=/domains is again a $\s$\=/domain. Therefore, since \begin{align*}
        (R\otimes_k S)/(R\otimes_k \mathfrak{q}+\mathfrak{p}\otimes_k S)\cong R/\mathfrak{p}\otimes_k S/\mathfrak{q},
    \end{align*}
    if $\mathfrak{p}$ and $\mathfrak{q}$ are $\s$\=/prime $\s$\=/ideals of $R$ and $S$ respectively, then $R\otimes_k \mathfrak{q}+\mathfrak{p}\otimes_k S$ is a $\s$\=/prime $\s$\=/ideal of $R\otimes_k S$. 
    Now, a $\s$\=/ideal is perfect if and only if it is the intersection of $\s$\=/prime $\s$\=/ideals (see \cite[Proposition 2.3.4, page 122]{levin2008difference}, although note that there the result is stated just as the intersection of prime $\s$\=/ideals, but it is clear from the proof that these prime $\s$\=/ideals are reflexive). The zero ideal of $R\otimes_k S$ is $R\otimes_k 0+0\otimes_k S$ and hence is the intersection of $\s$\=/ideals of $R\otimes_k S$ of the form $R\otimes_k \mathfrak{q}+\mathfrak{p}\otimes_k S$ where $\mathfrak{p}$ and $\mathfrak{q}$ are $\s$\=/prime $\s$\=/ideals of $R$ and $S$ respectively. That is, the zero ideal of $R\otimes_k S$ is the intersection of $\s$\=/prime $\s$\=/ideals and hence is perfect as required.
\end{proof}

For future use, we state a result from the proof of (iv) separately.

\begin{corollary}\label[corollary]{cor: tensor of domains}
    The tensor product of $\s$\=/domains over an algebraically closed, inversive $\s$\=/field is again a $\s$\=/domain. 
\end{corollary}

Suppose that $X$ and $Y$ are $\s$\=/varieties. With no extra assumptions on the base $\s$\=/field, we know that $(X\times Y)_{\operatorname{per}}$ is contained in $X_{\operatorname{per}}\times Y_{\operatorname{per}}$ (this follows from the fact that a $\s$\=/ideal is perfect if and only if it is the intersection of $\s$\=/prime $\s$\=/ideals). However, the other inclusion may not hold if, for example, $X_{\operatorname{per}}\times Y_{\operatorname{per}}$ isn't perfectly $\s$\=/reduced. We know from \Cref{lem: tensor of alg preserves props} that we can make assumptions on the base $\s$\=/field to ensure that $X_{\operatorname{per}}\times Y_{\operatorname{per}}$ is perfectly $\s$\=/reduced.

\begin{lemma}\label[lemma]{lem: isoms between product varieties}
    Let $X$ and $Y$ be $\s$\=/varieties over $k$. \begin{itemize}
        \item[(i)] If $k$ is perfect, then $(X\times Y)_{\operatorname{red}}\cong X_{\operatorname{red}}\times Y_{\operatorname{red}}$. 
        \item[(ii)] Let $1\leq j\leq n$. If $\s_j\colon k\rightarrow k$ is a bijection, then $(X\times Y)_{\s_j\text{-}\operatorname{red}}\cong X_{\s_j\text{-}\operatorname{red}}\times Y_{\s_j\text{-}\operatorname{red}}$. 
        \item[(iii)] If $k$ is inversive, then $(X\times Y)_{\s\text{-}\operatorname{red}}\cong X_{\s\text{-}\operatorname{red}}\times Y_{\s\text{-}\operatorname{red}}$.
        \item[(iv)] If $k$ is inversive and algebraically closed, then $(X\times Y)_{\operatorname{per}}\cong X_{\operatorname{per}}\times Y_{\operatorname{per}}$.
    \end{itemize}
\end{lemma}
\begin{proof}
    This is adapted from the ordinary case \cite[Corollary 2.8]{wibmer2021almost}. Similarly to the ordinary case, all four claims are proven in a similar way. 
    Let us prove (iv). We know that $(X\times Y)_{\operatorname{per}}$ is a $\s$\=/closed $\s$\=/subvariety of $X\times Y$ defined by $\{[0]\}\subseteq k\{X\}\otimes_k k\{Y\}$, the perfect closure of the zero ideal of $k\{X\}\otimes_k k\{Y\}$. Then $X_{\operatorname{per}}\times Y_{\operatorname{per}}$ is a $\s$\=/closed $\s$\=/subvariety of $X\times Y$ defined by $\{[0]\}\otimes_k k\{Y\}+k\{X\}\otimes_k\{[0]\}$, where now $\{[0]\}$ denotes the perfect closure of the zero ideal of $k\{X\}$ and $k\{Y\}$ respectively. It is clear that $\{[0]\}\otimes_k k\{Y\}+k\{X\}\otimes_k\{[0]\}\subseteq \{[0]\}$, and since by \Cref{lem: tensor of alg preserves props}, $\{[0]\}\otimes_k k\{Y\}+k\{X\}\otimes_k\{[0]\}$ is perfect, we have $\{[0]\}\subseteq \{[0]\}\otimes_k k\{Y\}+k\{X\}\otimes_k\{[0]\}$ as well. That is, $X_{\operatorname{per}}\times Y_{\operatorname{per}}$ is a perfectly $\s$\=/reduced $\s$\=/closed $\s$\=/subvariety of $X\times Y$, hence $X_{\operatorname{per}}\times Y_{\operatorname{per}}\subseteq (X\times Y)_{\operatorname{per}}$. 
\end{proof}

\begin{lemma}\label[lemma]{lem: morphisms restrict}
    Given a morphism $\phi\colon X\rightarrow Y$ of $\s$\=/varieties, we have induced restrictions \begin{align*}
    X_{\operatorname{red}}\rightarrow Y_{\operatorname{red}},\ X_{\s_j\text{-}\operatorname{red}}\rightarrow Y_{\s_j\text{-}\operatorname{red}} \text{ for each $1\leq j\leq n$},\  X_{\s\text{-}\operatorname{red}}\rightarrow Y_{\s\text{-}\operatorname{red}},\ X_{\operatorname{per}}\rightarrow Y_{\operatorname{per}}.\end{align*}
\end{lemma}
\begin{proof}
    This follows from the fact that if $\psi\colon R \rightarrow S$ is a morphism of $\s$\=/rings, and $\mathfrak{a}\subseteq S$ is a $\s$\=/ideal, $\psi^{-1}(\mathfrak{a})$ is radical/$\s_j$\=/reflexive (for some $1\leq j\leq n$)/$\s$\=/reflexive/perfect if $\mathfrak{a}$ is. For example, the image $\phi(X_{\operatorname{per}})$ is the $\s$\=/closed $\s$\=/subvariety of $Y$ defined by $(\phi^*)^{-1}(\{[0]\})$, where $\{[0]\}$ is the perfect closure of the zero ideal in $k\{X\}$. Then $(\phi^*)^{-1}(\{[0]\})$ is perfect, so $\phi(X_{\operatorname{per}})$ is perfectly $\s$\=/reduced and hence $\phi(X_{\operatorname{per}})\subseteq Y_{\operatorname{per}}$ as required.
\end{proof}

We are now ready to prove that with the relevant assumptions on the base $\s$\=/field, if $G$ is a $\s$\=/algebraic group, these maximal $\s$\=/closed $\s$\=/subvarieties with the various properties are $\s$\=/closed subgroups.

\begin{proposition}\label[proposition]{prop: closures are subgroups}
    Let $G$ be a $\s$\=/algebraic group over $k$. \begin{itemize}
        \item If $k$ is perfect, $G_{\operatorname{red}}$ is a $\s$\=/closed subgroup of $G$.
        \item If $\s_j\colon k\rightarrow k$ is a bijection, $G_{\s_j\text{-}\operatorname{red}}$ is a $\s$\=/closed subgroup of $G$.
        \item If $k$ is inversive, $G_{\s\text{-}\operatorname{red}}$ is a $\s$\=/closed subgroup of $G$.
        \item If $k$ is inversive and algebraically closed, $G_{\operatorname{per}}$ is a $\s$\=/closed subgroup of $G$.
    \end{itemize}
\end{proposition}
\begin{proof}
Again, this is adapted from the ordinary case \cite[Corollary 2.9]{wibmer2021almost}. 
We know that these are $\s$\=/closed $\s$\=/subvarieties of $G$, we need to show that with the relevant assumptions, we can restrict the group structure maps. For example, we can restrict the multiplication $m\colon G\times G\rightarrow G$ to $(G\times G)_{\operatorname{per}}\rightarrow G_{\operatorname{per}}$ by \Cref{lem: morphisms restrict}. Then, by \Cref{lem: isoms between product varieties}, $(G\times G)_{\operatorname{per}}\cong G_{\operatorname{per}}\times G_{\operatorname{per}}$, so we have multiplication $m\colon G_{\operatorname{per}}\times G_{\operatorname{per}}\rightarrow G_{\operatorname{per}}$ as required. 
\end{proof}

Now, for an algebraic group $\G$, passing to $\G_{\operatorname{red}}$ preserves certain properties, for example, over a perfect field, for a normal closed subgroup $\N$ of $\G$, $\N_{\operatorname{red}}$ is a normal closed subgroup of $\G$. For a normal $\s$\=/closed subgroup $N$ of a $\s$\=/algebraic group, we will see that we have the analogous result, that $N_{\operatorname{red}}$ is also normal in $G$.

\begin{lemma}\label[lemma]{lem: Nred normal}
    Let $G$ be a reduced $\s$\=/algebraic group over a perfect $\s$\=/field, and let $N$ be a normal $\s$\=/closed subgroup of $G$. Then $N_{\operatorname{red}}$ is a normal $\s$\=/closed subgroup of $G$.
\end{lemma}
\begin{proof}
    This is analogous to a result in the ordinary case \cite[Lemma 8.4]{wibmer2021almost}, and to a result for algebraic groups \cite[Corollary 1.87]{milne2017algebraic}.
    Let $(G[i])_{i\in\mathbb{N}}$ and $(N[i])_{i\in\mathbb{N}}$ be the Zariski closures of $G$ and $N$ in some algebraic group $\G$ respectively. By \Cref{lem: rel between N[i] normal and N normal}, for each $i\in\mathbb{N}$, $N[i]$ is normal in $G[i]$. As $G$ is reduced, each $G[i]$ is reduced, and over a perfect field, a reduced algebraic group is smooth \cite[Proposition 1.26]{milne2017algebraic}. Since $k$ is perfect, $N[i]_{\operatorname{red}}$ is a closed subgroup of $G[i]$, and since $G[i]$ is smooth, $N[i]_{\operatorname{red}}$ is normal in $G[i]$. Further, $N_{\operatorname{red}}$ is a $\s$\=/closed subgroup of $G$, and if $(N_{\operatorname{red}}[i])_{i\in\mathbb{N}}$ are the Zariski closures of $N_{\operatorname{red}}$ in $\G$, $N_{\operatorname{red}}[i]=N[i]_{\operatorname{red}}$ for each $i\in\mathbb{N}$, since factoring by the nilradical respects the difference structure. Again by \Cref{lem: rel between N[i] normal and N normal}, since each $N_{\operatorname{red}}[i]$ is normal in $G[i]$ for each $i\in\mathbb{N}$, $N_{\operatorname{red}}$ is normal in $G$.
\end{proof}

For an algebraic group $\G$, $\dim(\G)=\dim(\G_{\operatorname{red}})$. We get a similar result for a $\s$\=/algebraic group. 

\begin{lemma}\label[lemma]{lem: G red invariants}
    Let $G$ be a $\s$\=/algebraic group over a perfect $\s$\=/field $k$. Then $a_d(G_{\operatorname{red}})=a_d(G)$ for each $-1\leq d\leq n$. In particular, $G$ and $G_{\operatorname{red}}$ have the same $\s$\=/type and typical $\s$\=/dimension.
\end{lemma}
\begin{proof}
    This is analogous to a result in the ordinary case, \cite[Lemma 6.14]{wibmer2021almost}. Let $G[i]$ and $G_{\operatorname{red}}[i]$ denote the $i$-th order Zariski closure of $G$ and $G_{\operatorname{red}}$ in some algebraic group $\G$ respectively.
    For each $i\in\mathbb{N}$, $\dim(G[i])=\dim((G[i])_{\operatorname{red}})$. Since factoring by the nilradical respects the difference structure on $k\{G\}$, we have $(G_{\operatorname{red}})[i]=(G[i])_{\operatorname{red}}$ for each $i\in\mathbb{N}$, and the result follows.
\end{proof}

\begin{example}\label[example]{ex: example sigma type not same}
    It is not necessarily the case that for a $\s$\=/algebraic group $G$, $\st(G)=\st(G_{\s_j\text{-}\operatorname{red}})$ (and therefore it is not necessarily the case that $\st(G)=\st(G_{\operatorname{per}})$).
    Take $H$ from \Cref{ex: H first def}, we know that $\st(H)=1$. Now, $H_{\s_1\text{-}\operatorname{red}}$ is the trivial subgroup of $\sk\mathbb{G}_a$, and clearly $\st(H)=-1$. 
\end{example}

The previous example shows that the direct analogue to \Cref{lem: G red invariants} for $G_{\s\text{-}\operatorname{red}}$ does not hold. Notice however that in the example, $\sd(H)=\sd(H_{\s_1\text{-}\operatorname{red}})$. We will see (\Cref{prop: sd(G)=sd(Gsjred)}) that this is true in general, first we have a preparatory lemma, a characterisation of $\s_j$\=/reduced $\s$\=/algebraic groups.

\begin{lemma}\label[lemma]{lem: morphism quotient sj reduced}
    Let $1\leq j\leq n$. Suppose that $\s_j\colon k\rightarrow k$ is a bijection and that $G$ is a $\s$\=/algebraic group over $k$. Then $G$ is $\s_j$\=/reduced if and only if the morphism \begin{align}\label{eq: sj morphism}
        \s_j\colon G\rightarrow{^{\s_j}}G
    \end{align}
    introduced in \Cref{ex: tau morphism} is a quotient morphism. 
\end{lemma}
\begin{proof}
    Recall that $k\{^{\s_j}G\}=k\{G\}\otimes_k k$, where the tensor product is formed using $\s_j\colon k\rightarrow k$ on the right hand side. Since $\s_j\colon k\rightarrow k$ is a bijection, a general element of $k\{^{\s_j}G\}$ is of the form $f\otimes 1$ for some $f\in k\{G\}$.
    The dual to (\ref{eq: sj morphism}) is $\s_j^*\colon k\{^{\s_j}G\}=k\{G\}\otimes_k k\rightarrow k\{G\}$, $f\otimes 1\mapsto\s_j(f)$ (see \Cref{ex: tau morphism}). 
    Therefore, $\s_j^*$ is injective if and only if for $f\in k\{G\}$, $\s_j(f)=0$ implies $f=0$. That is, if $k\{G\}$ is $\s_j$\=/reduced.
\end{proof}

\Cref{lem: morphism quotient sj reduced} does not necessarily hold when $\s_j\colon k\rightarrow k$ is not a bijection. 
In the ordinary case, this property of the morphism $\s\colon G\rightarrow{^{\s}}G$ being a quotient is equivalent to a different condition on $G$, namely that $G$ is $\s$\=/separable. See \cite{divizio2014difference} for more details on $\s$\=/separability.

The previous characterisation of $\s_j$\=/reduced $\s$\=/algebraic groups allows us to give a class of examples of perfectly $\s_j$\=/reduced $\s$\=/algebraic groups.

\begin{example}\label[example]{ex: fixed subgroup per sigma red}
    Let $\G$ be a smooth connected algebraic group over an inversive $\s$\=/field $k$. Let $\tau\in T_\s$ and suppose that $\G=(\G_0)_k$, where $\G_0$ is an algebraic group over $k^{\tau}$. Therefore, one can consider the $\s$\=/closed subgroup $G$ of $\sk\G$ such that for a $k$\=/$\s$\=/algebra $R$, \begin{align*}
        G(R)=\{g\in (\sk\G)(R)\ |\ \tau(g)=g\},
    \end{align*}
    as introduced in \Cref{ex: intro of fixed subgroup}. Let us show that $G$ is perfectly $\s$\=/reduced.
If $\tau=\id$, $G=\sk\G$ and $G$ is perfectly $\s$\=/reduced by \Cref{lem: alg grp per sigma red}, so assume that $\tau\neq \id$. Let $m=\ord(\tau)\geq 1$. We know that \begin{align*}
        G[i]\cong \prod_{\substack{\gamma\in T_\s[i]\\\tau\nmid \gamma}}{^\gamma}\G
    \end{align*}
    for all $i\geq m$ (see \Cref{ex: fixed subgroup zariskis}).
    Since $\G$ is smooth and connected, by the same argument as the proof of \Cref{lem: alg grp per sigma red}, the zero ideal of $k[G[i]]$ is prime for each $i\in\mathbb{N}$, so $k\{G\}=\cup_{i\in\mathbb{N}}k[G[i]]$ is an integral domain.

    Let $1\leq j\leq n$, let us prove that $G$ is $\s_j$\=/reduced. By \Cref{lem: morphism quotient sj reduced}, it suffices to show that (\ref{eq: sj morphism}) is a quotient morphism, or equivalently, by \Cref{lem: quotient injective}, that the dual morphism
    $\s_j^*\colon k\{{^{\s_j}}G\}\rightarrow k\{G\}$, $f\otimes 1\rightarrow \s_j(f)$ of $k$\=/$\s$\=/algebras is injective. For each $i\geq 1$, there is a restriction $(\s_j^*)_i\colon k[{^{\s_j}}G[i-1]]\rightarrow k[G[i]]$ of $\s_j^*$ which is a morphism of $k$\=/algebras. Further, $\s_j^*$ is injective if and only if $(\s_j^*)_i$ is injective for each $i\geq 1$. Now, for each $i\geq 1$, the dual morphism to $(\s_j^*)_i$ is $(\s_j)_i\colon G[i]\rightarrow {^{\s_j}}G[i-1]$, the restriction of the morphism (\ref{eq: def of sigma map}). That is, \begin{align}\label{eq: sji maps}
        ((\s_j)_i)_R \colon G[i](R)\rightarrow {^{\s_j}}G[i-1](R),\ (g_\gamma)_{\gamma\in T_\s[i]}\mapsto (g_{\s_j\gamma})_{\gamma\in T_\s[i-1]},
    \end{align} for each $k$\=/algebra $R$. We will prove that $(\s_j)_i\colon G[i]\rightarrow {^{\s_j}}G[i-1]$ is a quotient morphism for each $i\geq 1$. In fact, we prove something stronger, that for each $k$\=/algebra $R$, (\ref{eq: sji maps}) is surjective. Then we will have that $(\s_j^*)_i$ is injective for each $i\geq 1$, and hence that $\s_j^*\colon k\{{^{\s_j}}G\}\rightarrow k\{G\}$ is injective as required. 

    An element of $G[i](R)$ for some $k$\=/algebra $R$ is an element $(g_\gamma)_{\gamma\in T_\s[i]}\in \G[i](R)$ such that for all $\gamma\in T_\s[i-m]$, $g_\gamma=g_{\tau\gamma}$ (see \Cref{ex: fixed subgroup zariskis}). Similarly, an element in ${^{\s_j}}G[i-1](R)$ is an element $(g_{\s_j\gamma})_{\gamma\in T_\s[i-1]}\in {^{\s_j}}\G[i-1](R)$, such that for all $\gamma\in T_\s[i-1-m]$, $g_{\s_j\gamma}=g_{\s_j\tau\gamma}$.
    For $1\leq i<m=\ord(\tau)$, $G[i]=\G[i]$, and $(\s_j)_i\colon G[i]\rightarrow {^{\s_j}}G[i-1]$ is a quotient morphism by construction (\ref{eq: def of sigma map}). Assume that $i\geq m$, let $R$ be a $k$\=/algebra and let $g=(g_{\s_j\gamma})_{\gamma\in T_\s[i-1]}\in {^{\s_j}}G[i-1](R)$. Let us construct an element $h$ of $G[i](R)$ whose image under $(\s_j)_i$ is $g$. We split the argument into two cases, $\s_j\nmid \tau$ and $\s_j|\tau$.

    Suppose that $\s_j\nmid \tau$. Then for each $\gamma\in T_\s[i]$, let \begin{align*}
        h_\gamma=\begin{cases}
            g_\gamma &\text{if } \s_j|\gamma\\
            1 &\text{otherwise}.
        \end{cases}
    \end{align*}
    The image of $h=(h_\gamma)_{\gamma\in T_\s[i]}$ under (\ref{eq: sji maps}) is $(h_{\sigma_j\gamma})_{\gamma\in T_\s[i-1]}=(g_{\sigma_j\gamma})_{\gamma\in T_\s[i-1]}$, see \Cref{fig: per sigma red where sj notdiv tau} for a visualisation of this construction where $n=2$, $\tau=\s_2$, $\s_j=\s_1$. We need to show that $h\in G[i](R)$, that is, that for $\gamma\in T_\s[i-m]$, $h_{\gamma}=h_{\tau\gamma}$. If $\s_j|\gamma$, then $\s_j|\tau\gamma$ and $h_{\gamma}=g_\gamma=g_{\tau\gamma}=h_{\tau\gamma}$. If $\s_j\nmid \gamma$, then $\s_j\nmid \tau\gamma$ and  $h_{\gamma}=1=h_{\tau\gamma}$. So $(g_{\s_j\gamma})_{\gamma\in T_\s[i-1]}\in {^{\s_j}}G[i-1](R)$ is the image of $(h_\gamma)_{\gamma\in T_\s[i]}\in G[i](R)$, for each $i\geq 1$, (\ref{eq: sji maps}) is surjective. 
        \begin{figure}[!htbp]
    \centering\scalebox{0.9}{
\begin{tikzpicture}
\draw[step=1cm,gray,very thin] (-0.59,-0.59) grid (3.9,3.9);
\draw[thick,->] (0,0) -- (3.9,0);
\node at (4,-0.3) {$\s_1$};
\draw[thick,->] (0,0) -- (0,3.9);
\node at (-0.4,3.9) {$\s_2$};
\node[fill,circle,radius=0.4cm,inner sep=0pt,white] at (0,0) {\footnotesize ${^{\s_1\s_2}}\G$};
\node[draw,circle,radius=0.4cm,inner sep=0pt,black] at (0,0) {\footnotesize \textcolor{white}{${^{\s_1\s_2}}\G$}};
\node at (0,0) { \footnotesize $1$};
\node[fill,circle,radius=0.4cm,inner sep=0pt,white] at (1,0) {\footnotesize ${^{\s_1\s_2}}\G$};
\node[draw,circle,radius=0.4cm,inner sep=0pt,black] at (1,0) {\footnotesize \textcolor{white}{${^{\s_1\s_2}}\G$}};
\node at (1,0) {\footnotesize $g_{\s_1}$};
\node[fill,circle,radius=0.4cm,inner sep=0pt,white] at (2,0) {\footnotesize ${^{\s_1\s_2}}\G$};
\node[draw,circle,radius=0.4cm,inner sep=0pt,black] at (2,0) {\footnotesize \textcolor{white}{${^{\s_1\s_2}}\G$}};
\node at (2,0) {\footnotesize $g_{\s_1^2}$};
\node[fill,circle,radius=0.4cm,inner sep=0pt,white] at (3,0) {\footnotesize ${^{\s_1\s_2}}\G$};
\node[draw,circle,radius=0.4cm,inner sep=0pt,black] at (3,0) {\footnotesize \textcolor{white}{${^{\s_1\s_2}}\G$}};
\node at (3,0) {\footnotesize $g_{\s_1^3}$};
\node[fill,circle,radius=0.4cm,inner sep=0pt,white] at (0,1) {\footnotesize ${^{\s_1\s_2}}\G$};
\node[draw,circle,radius=0.4cm,inner sep=0pt,black] at (0,1) {\footnotesize \textcolor{white}{${^{\s_1\s_2}}\G$}};
\node at (0,1) {\footnotesize $1$};
\node[fill,circle,radius=0.4cm,inner sep=0pt,white] at (1,1) {\footnotesize ${^{\s_1\s_2}}\G$};
\node[draw,circle,radius=0.4cm,inner sep=0pt,black] at (1,1) {\footnotesize \textcolor{white}{${^{\s_1\s_2}}\G$}};
\node at (1,1) {\footnotesize $g_{\s_1}$};
\node[fill,circle,radius=0.4cm,inner sep=0pt,white] at (2,1) {\footnotesize ${^{\s_1\s_2}}\G$};
\node[draw,circle,radius=0.4cm,inner sep=0pt,black] at (2,1) {\footnotesize \textcolor{white}{${^{\s_1\s_2}}\G$}};
\node at (2,1) {\footnotesize $g_{\s_1^2}$};
\node[fill,circle,radius=0.4cm,inner sep=0pt,white] at (0,2) {\footnotesize ${^{\s_1\s_2}}\G$};
\node[draw,circle,radius=0.4cm,inner sep=0pt,black] at (0,2) {\footnotesize \textcolor{white}{${^{\s_1\s_2}}\G$}};
\node at (0,2) {\footnotesize $1$};
\node[fill,circle,radius=0.4cm,inner sep=0pt,white] at (1,2) {\footnotesize ${^{\s_1\s_2}}\G$};
\node[draw,circle,radius=0.4cm,inner sep=0pt,black] at (1,2) {\footnotesize \textcolor{white}{${^{\s_1\s_2}}\G$}};
\node at (1,2) {\footnotesize $g_{\s_1}$};
\node[fill,circle,radius=0.4cm,inner sep=0pt,white] at (0,3) {\footnotesize ${^{\s_1\s_2}}\G$};
\node[draw,circle,radius=0.4cm,inner sep=0pt,black] at (0,3) {\footnotesize \textcolor{white}{${^{\s_1\s_2}}\G$}};
\node at (0,3) {\footnotesize $1$};
\node at (2,-1) {$(h_\gamma)_{\gamma\in T_\s[3]}$};
\node at (4.8,2) {$\xmapsto{(\s_1)_3}$};
\end{tikzpicture}
\begin{tikzpicture}
\draw[step=1cm,gray,very thin] (-0.59,-0.59) grid (3.9,3.9);
\draw[thick,->] (0,0) -- (3.9,0);
\node at (4,-0.3) {$\s_1$};
\draw[thick,->] (0,0) -- (0,3.9);
\node at (-0.4,3.9) {$\s_2$};
\node[fill,circle,radius=0.4cm,inner sep=0pt,white] at (1,0) {\footnotesize ${^{\s_1\s_2}}\G$};
\node[draw,circle,radius=0.4cm,inner sep=0pt,black] at (1,0) {\footnotesize \textcolor{white}{${^{\s_1\s_2}}\G$}};
\node at (1,0) {\footnotesize $g_{\s_1}$};
\node[fill,circle,radius=0.4cm,inner sep=0pt,white] at (2,0) {\footnotesize ${^{\s_1\s_2}}\G$};
\node[draw,circle,radius=0.4cm,inner sep=0pt,black] at (2,0) {\footnotesize \textcolor{white}{${^{\s_1\s_2}}\G$}};
\node at (2,0) {\footnotesize $g_{\s_1^2}$};
\node[fill,circle,radius=0.4cm,inner sep=0pt,white] at (3,0) {\footnotesize ${^{\s_1\s_2}}\G$};
\node[draw,circle,radius=0.4cm,inner sep=0pt,black] at (3,0) {\footnotesize \textcolor{white}{${^{\s_1\s_2}}\G$}};
\node at (3,0) {\footnotesize $g_{\s_1^3}$};
\node[fill,circle,radius=0.4cm,inner sep=0pt,white] at (1,1) {\footnotesize ${^{\s_1\s_2}}\G$};
\node[draw,circle,radius=0.4cm,inner sep=0pt,black] at (1,1) {\footnotesize \textcolor{white}{${^{\s_1\s_2}}\G$}};
\node at (1,1) {\footnotesize $g_{\s_1}$};
\node[fill,circle,radius=0.4cm,inner sep=0pt,white] at (2,1) {\footnotesize ${^{\s_1\s_2}}\G$};
\node[draw,circle,radius=0.4cm,inner sep=0pt,black] at (2,1) {\footnotesize \textcolor{white}{${^{\s_1\s_2}}\G$}};
\node at (2,1) {\footnotesize $g_{\s_1^2}$};
\node[fill,circle,radius=0.4cm,inner sep=0pt,white] at (1,2) {\footnotesize ${^{\s_1\s_2}}\G$};
\node[draw,circle,radius=0.4cm,inner sep=0pt,black] at (1,2) {\footnotesize \textcolor{white}{${^{\s_1\s_2}}\G$}};
\node at (1,2) {\footnotesize $g_{\s_1}$};
\node at (2,-1) {$(g_{\s_1\gamma})_{\gamma\in T_\s[2]}$};
\end{tikzpicture}}
\caption{\Cref{ex: fixed subgroup per sigma red} ($\s_j\nmid\tau$): Visualising $(\s_j)_i\bigl((h_\gamma)_{\gamma\in T_\s[i]}\bigr)$ when $\s_j=\s_1$, $\tau=\s_2$.}
\label{fig: per sigma red where sj notdiv tau}
\end{figure}
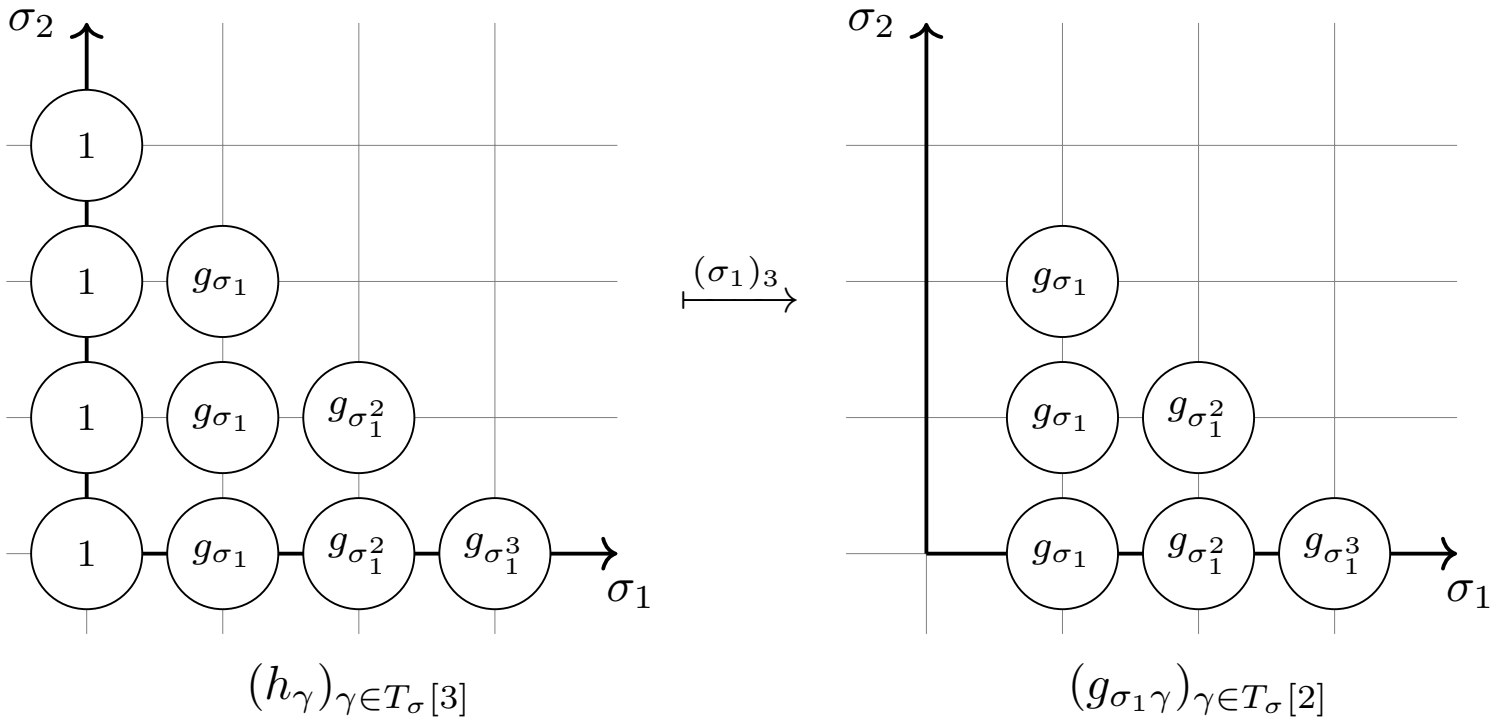

    Now suppose that $\s_j| \tau$. For each $\gamma\in T_\s[i]$, let \begin{align*}
        h_\gamma=\begin{cases}
            g_\gamma&\text{if }\s_j|\gamma\\
            g_{\tau\gamma} &\text{if } \s_j\nmid \gamma\text{ and }\gamma\in T_\s[i-m]\\
            1 &\text{otherwise}.
        \end{cases}
    \end{align*}
    The image of $h=(h_\gamma)_{\gamma\in T_\s[i]}$ is $(g_{\s_j\gamma})_{\gamma\in T_\s[i-1]}$, see \Cref{fig: per sigma red where sj div tau} for a visualisation of this construction where $n=2$, $\tau=\s_1\s_2$, $\s_j=\s_1$. 
    Let us check that $h\in G[i](R)$. Let $\gamma\in T_\s[i-m]$, we have $\s_j|\tau\gamma$ and so $h_{\tau\gamma}=g_{\tau\gamma}=h_\gamma$ (which is equal to $g_\gamma$ if $\s_j|\gamma$, but $g_\gamma$ is not defined where $\s_j\nmid\gamma$). Therefore, $g\in {^{\s_j}}G[i-1](R)$ is the image of $h\in G[i](R)$, for each $i\geq 1$, (\ref{eq: sji maps}) is surjective.

            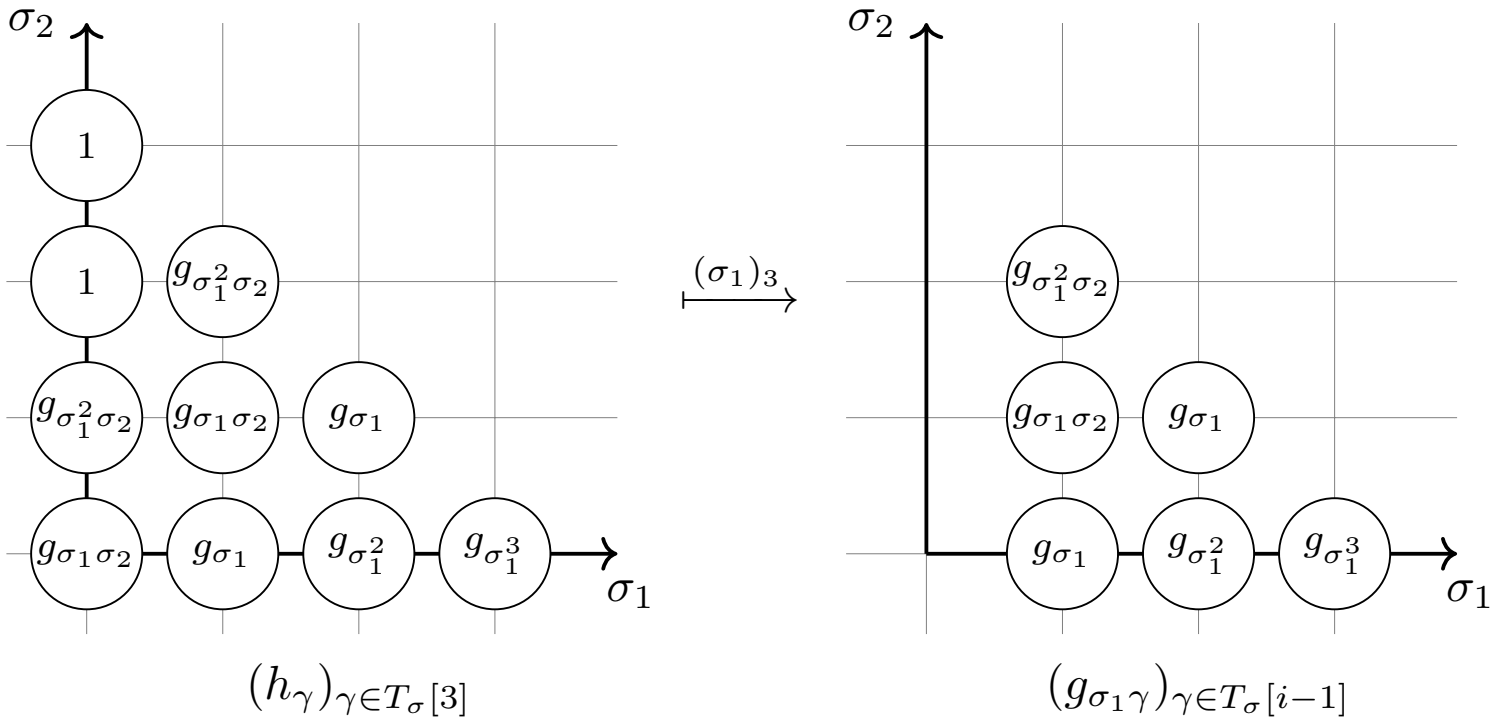
\begin{figure}[!htbp]
    \centering\scalebox{0.9}{
\begin{tikzpicture}
\draw[step=1cm,gray,very thin] (-0.59,-0.59) grid (3.9,3.9);
\draw[thick,->] (0,0) -- (3.9,0);
\node at (4,-0.3) {$\s_1$};
\draw[thick,->] (0,0) -- (0,3.9);
\node at (-0.4,3.9) {$\s_2$};
\node[fill,circle,radius=0.4cm,inner sep=0pt,white] at (0,0) {\footnotesize ${^{\s_1\s_2}}\G$};
\node[draw,circle,radius=0.4cm,inner sep=0pt,black] at (0,0) {\footnotesize \textcolor{white}{${^{\s_1\s_2}}\G$}};
\node at (0,0) { \footnotesize $g_{\s_1\s_2}$};
\node[fill,circle,radius=0.4cm,inner sep=0pt,white] at (1,0) {\footnotesize ${^{\s_1\s_2}}\G$};
\node[draw,circle,radius=0.4cm,inner sep=0pt,black] at (1,0) {\footnotesize \textcolor{white}{${^{\s_1\s_2}}\G$}};
\node at (1,0) {\footnotesize $g_{\s_1}$};
\node[fill,circle,radius=0.4cm,inner sep=0pt,white] at (2,0) {\footnotesize ${^{\s_1\s_2}}\G$};
\node[draw,circle,radius=0.4cm,inner sep=0pt,black] at (2,0) {\footnotesize \textcolor{white}{${^{\s_1\s_2}}\G$}};
\node at (2,0) {\footnotesize $g_{\s_1^2}$};
\node[fill,circle,radius=0.4cm,inner sep=0pt,white] at (3,0) {\footnotesize ${^{\s_1\s_2}}\G$};
\node[draw,circle,radius=0.4cm,inner sep=0pt,black] at (3,0) {\footnotesize \textcolor{white}{${^{\s_1\s_2}}\G$}};
\node at (3,0) {\footnotesize $g_{\s_1^3}$};
\node[fill,circle,radius=0.4cm,inner sep=0pt,white] at (0,1) {\footnotesize ${^{\s_1\s_2}}\G$};
\node[draw,circle,radius=0.4cm,inner sep=0pt,black] at (0,1) {\footnotesize \textcolor{white}{${^{\s_1\s_2}}\G$}};
\node at (0,1) {\footnotesize $g_{\s_1^2\s_2}$};
\node[fill,circle,radius=0.4cm,inner sep=0pt,white] at (1,1) {\footnotesize ${^{\s_1\s_2}}\G$};
\node[draw,circle,radius=0.4cm,inner sep=0pt,black] at (1,1) {\footnotesize \textcolor{white}{${^{\s_1\s_2}}\G$}};
\node at (1,1) {\footnotesize $g_{\s_1\s_2}$};
\node[fill,circle,radius=0.4cm,inner sep=0pt,white] at (2,1) {\footnotesize ${^{\s_1\s_2}}\G$};
\node[draw,circle,radius=0.4cm,inner sep=0pt,black] at (2,1) {\footnotesize \textcolor{white}{${^{\s_1\s_2}}\G$}};
\node at (2,1) {\footnotesize $g_{\s_1}$};
\node[fill,circle,radius=0.4cm,inner sep=0pt,white] at (0,2) {\footnotesize ${^{\s_1\s_2}}\G$};
\node[draw,circle,radius=0.4cm,inner sep=0pt,black] at (0,2) {\footnotesize \textcolor{white}{${^{\s_1\s_2}}\G$}};
\node at (0,2) {\footnotesize $1$};
\node[fill,circle,radius=0.4cm,inner sep=0pt,white] at (1,2) {\footnotesize ${^{\s_1\s_2}}\G$};
\node[draw,circle,radius=0.4cm,inner sep=0pt,black] at (1,2) {\footnotesize \textcolor{white}{${^{\s_1\s_2}}\G$}};
\node at (1,2) {\footnotesize $g_{\s_1^2\s_2}$};
\node[fill,circle,radius=0.4cm,inner sep=0pt,white] at (0,3) {\footnotesize ${^{\s_1\s_2}}\G$};
\node[draw,circle,radius=0.4cm,inner sep=0pt,black] at (0,3) {\footnotesize \textcolor{white}{${^{\s_1\s_2}}\G$}};
\node at (0,3) {\footnotesize $1$};
\node at (2,-1) {$(h_\gamma)_{\gamma\in T_\s[3]}$};
\node at (4.8,2) {$\xmapsto{(\s_1)_3}$};
\end{tikzpicture}
\begin{tikzpicture}
\draw[step=1cm,gray,very thin] (-0.59,-0.59) grid (3.9,3.9);
\draw[thick,->] (0,0) -- (3.9,0);
\node at (4,-0.3) {$\s_1$};
\draw[thick,->] (0,0) -- (0,3.9);
\node at (-0.4,3.9) {$\s_2$};
\node[fill,circle,radius=0.4cm,inner sep=0pt,white] at (1,0) {\footnotesize ${^{\s_1\s_2}}\G$};
\node[draw,circle,radius=0.4cm,inner sep=0pt,black] at (1,0) {\footnotesize \textcolor{white}{${^{\s_1\s_2}}\G$}};
\node at (1,0) {\footnotesize $g_{\s_1}$};
\node[fill,circle,radius=0.4cm,inner sep=0pt,white] at (2,0) {\footnotesize ${^{\s_1\s_2}}\G$};
\node[draw,circle,radius=0.4cm,inner sep=0pt,black] at (2,0) {\footnotesize \textcolor{white}{${^{\s_1\s_2}}\G$}};
\node at (2,0) {\footnotesize $g_{\s_1^2}$};
\node[fill,circle,radius=0.4cm,inner sep=0pt,white] at (3,0) {\footnotesize ${^{\s_1\s_2}}\G$};
\node[draw,circle,radius=0.4cm,inner sep=0pt,black] at (3,0) {\footnotesize \textcolor{white}{${^{\s_1\s_2}}\G$}};
\node at (3,0) {\footnotesize $g_{\s_1^3}$};
\node[fill,circle,radius=0.4cm,inner sep=0pt,white] at (1,1) {\footnotesize ${^{\s_1\s_2}}\G$};
\node[draw,circle,radius=0.4cm,inner sep=0pt,black] at (1,1) {\footnotesize \textcolor{white}{${^{\s_1\s_2}}\G$}};
\node at (1,1) {\footnotesize $g_{\s_1\s_2}$};
\node[fill,circle,radius=0.4cm,inner sep=0pt,white] at (2,1) {\footnotesize ${^{\s_1\s_2}}\G$};
\node[draw,circle,radius=0.4cm,inner sep=0pt,black] at (2,1) {\footnotesize \textcolor{white}{${^{\s_1\s_2}}\G$}};
\node at (2,1) {\footnotesize $g_{\s_1}$};
\node[fill,circle,radius=0.4cm,inner sep=0pt,white] at (1,2) {\footnotesize ${^{\s_1\s_2}}\G$};
\node[draw,circle,radius=0.4cm,inner sep=0pt,black] at (1,2) {\footnotesize \textcolor{white}{${^{\s_1\s_2}}\G$}};
\node at (1,2) {\footnotesize $g_{\s_1^2\s_2}$};
\node at (2,-1) {$(g_{\s_1\gamma})_{\gamma\in T_\s[i-1]}$};
\end{tikzpicture}}
\caption{\Cref{ex: fixed subgroup per sigma red} ($\s_j|\tau$): Visualising $(\s_j)_i\bigl((h_\gamma)_{\gamma\in T_\s[i]}\bigr)$ when $\s_j=\s_1$, $\tau=\s_1\s_2$.}
\label{fig: per sigma red where sj div tau}
\end{figure}
    
    Whether $\s_j\nmid \tau$ or $\s_j|\tau$,
    for each $i\geq 1$, $(\s_j)_i\colon G[i]\rightarrow {^{\s_j}}G[i-1]$ is a quotient morphism of algebraic groups, and hence $G$ is $\s_j$\=/reduced.
    That is, the $\s$\=/ideal $\I(G)$ is $\s_j$\=/reflexive for each $1\leq j\leq n$. Therefore, the zero ideal of $k\{G\}$ is prime and reflexive, and $G$ is perfectly $\s$\=/reduced. 
\end{example}

    Now, let us see that for a $\s$\=/algebraic group $G$ and some $1\leq j\leq n$, while it does not necessarily hold that $\st(G)=\st(G_{\s_j\text{-}\operatorname{red}})$ (\Cref{ex: example sigma type not same}), we do have $\sd(G)=\sd(G_{\s_j\text{-}\operatorname{red}})$.

 \begin{proposition}\label[proposition]{prop: sd(G)=sd(Gsjred)}
 Let $1\leq j\leq n$.
     Suppose that $\s_j\colon k\rightarrow k$ is a bijection and let $G$ be a $\s$\=/algebraic group over $k$. Then $\sd(G)=\sd(G_{\s_j\text{-}\operatorname{red}})$.
 \end{proposition}
\begin{proof}
If $\st(G)=-1$, the statement holds trivially, so assume that $\st(G)>-1$. 
    For each $i\in\mathbb{N}$, consider the morphism of $\s$\=/algebraic groups \begin{align}\label{eq: sji map}
        \s_j^i\colon G\rightarrow {^{\s_j^i}}G,\ g\mapsto \s_j^i(g),
    \end{align}
    an example of the morphism introduced in \Cref{ex: tau morphism}, taking $\tau=\s_j^i$. Since $\s_j\colon k\rightarrow k$ is a bijection, a general element of $k\bigl\{{^{\s_j^i}}G\bigr\}=k\{G\}\otimes_k k$ is of the form $f\otimes 1$ for $f\in k\{G\}$. Therefore, the dual morphism to (\ref{eq: sji map}) is of the form \begin{align}\label{eq: dual morph}
        (\s_j^i)^*\colon k\bigl\{{^{\s_j^{i}}}G\bigr\}\rightarrow k\{G\},\ f\otimes 1\mapsto \s_j^i(f).
    \end{align}
    
    We can consider the following descending chain of $\s$\=/algebraic groups, \begin{align}\label{eq: descending chain of grps}
        G\geq {^{\s_j^{-1}}}\bigl(\s_j(G)\bigr)\geq {^{\s_j^{-2}}}\bigl(\s_j^2(G)\bigr)\geq\cdots
    \end{align}
    which must stabilise by \Cref{cor: descending chain stabilises}. We will show that each $\s$\=/algebraic group in the chain has the same $\s$\=/dimension, and that when the chain does stabilise, the $\s$\=/algebraic groups are equal to $G_{\s_j\text{-}\operatorname{red}}$.
    This will yield the required result.
    Let us show that $\sd(G)=\sd(\s_j(G))$. Then by induction and the fact that difference dimension is invariant under base change (\Cref{lem: dimension preserved after base change}), we will have that every $\s$\=/algebraic group in the chain (\ref{eq: descending chain of grps}) has the same $\s$\=/dimension. 

    Let $H$ be the kernel of $\s_j\colon G\rightarrow \s_j(G)$. Then $\sd(H)=\sd(G)-\sd(\s_j(G))$ by \Cref{the: invariants of quotient}.
    By \Cref{prop: embedding into GLs}, $G$ is a $\s$\=/closed subgroup of $\sk\G$ for some algebraic group $\G$ over $k$.
    By \Cref{lem: alg grp per sigma red}, $\sk\G$ is $\s_j$\=/reduced, and hence by the previous lemma, $\s_j\colon \sk\G\rightarrow {^{\s_j}}\sk\G$ is a quotient morphism of $\s$\=/algebraic groups. We know that $\sk\G$ and ${^{\s_j}}\sk\G$ have the same $\s$\=/dimension, so $\sd(\ker(\s_j|_{\sk\G}))=0$. Since $G\leq \sk\G$, clearly $H\leq \ker(\s_j|_{\sk\G})$ and therefore $\sd(H)=0$. That is, $\sd(G)=\sd(\s_j(G))$. Since $\s_j^i=\s_j\circ\s_j^{i-1}$ for all $i\geq 1$, by induction, every $\s$\=/algebraic group in the chain (\ref{eq: descending chain of grps}) has the same $\s$\=/dimension.

    Let $\I(\s_j(G))\subseteq k\{{^{\s_j}}G\}$ be the defining $\s$\=/ideal of $\s_j(G)$. That is, $\I(\s_j(G))$ is the kernel of the $k$\=/$\s$\=/Hopf algebra morphism (\ref{eq: dual morph}). Now, $\I\bigl({^{\s_j^{-1}}}\bigl(\s_j(G)\bigr)\bigr)$ is the image of $\I(\s_j(G))$ in $k\bigl\{{^{\s_j^{-1}}}\bigl({^{\s_j}}G\bigr)\bigr\}\cong k\{G\}$. 
    That is, $\I\bigl({^{\s_j^{-1}}}\bigl(\s_j(G)\bigr)\bigr)$ consists of the elements $f\in k\{G\}$ such that $\s_j(f)=0$, and similarly, 
 \begin{align*}
        \I\bigl({^{\s_j^{-i}}}\bigl(\s_j^i(G)\bigr)\bigr)=\{f\in k\{G\}\ |\ \s_j^i(f)=0\}
    \end{align*}
    for each $i\in\mathbb{N}$. Therefore, $\bigcup_{i\in\mathbb{N}}\I({^{\s_j^{-i}}}\bigl(\s_j^i(G)\bigr))=\I(G_{\s_j\text{-}\operatorname{red}})$ and when the descending chain (\ref{eq: descending chain of grps}) stabilises, the $\s$\=/algebraic groups become equal to $G_{\s_j\text{-}\operatorname{red}}$. It follows that, $\sd(G)=\sd(G_{\s_j\text{-}\operatorname{red}})$.
\end{proof}

\begin{corollary}\label[corollary]{cor: sd G sd G s red}
    Over an inversive $\s$\=/field, $\sd(G)=\sd(G_{\s\text{-}\operatorname{red}})$.
\end{corollary}

We will see (\Cref{lem: sdims all equal}) that over an inversive, algebraically closed $\s$\=/field $\sd(G)=\sd(G_{\operatorname{per}})$  but we need more tools before we can prove this. 

We previously said that the assumption that a $\s$\=/variety is perfectly $\s$\=/reduced is analogous to the assumption to an affine scheme being reduced.
This is due to the fact that when a $\s$\=/variety is perfectly $\s$\=/reduced, one only needs to look at the points in $\s$\=/field extensions of $k$. We will now formalise this idea. Firstly, we see a simple example that when a $\s$\=/algebraic group is not perfectly $\s$\=/reduced, if we just study how the group acts on $\s$\=/field extensions of the base $\s$\=/field, we may miss some information.

\begin{example}
Let $k$ be an ordinary $\s$\=/field, 
    and consider the $\s$\=/closed subgroup $G$ of $\sk\mathbb{G}_a$ such that for each $k$\=/$\s$\=/algebra $R$, \begin{align*}
        G(R)=\{g\in R\ |\ \s(g)=0\}.
    \end{align*}
    For any $\s$\=/field extension $K$ of $k$, $G(K)=\{0\}$. That is, $G$ looks trivial if we just study $\s$\=/field extensions of $k$. However, we can see that for a general $k$\=/$\s$\=/algebra $R$, $G(R)$ is not necessarily trivial. This shows that when $G$ is not perfectly $\s$\=/reduced (here $G$ is not even $\s$\=/reduced), even if it is reduced, we miss information when we just study points in $\s$\=/field extensions of $k$.
\end{example}

\begin{theorem}\label{the: per sigma red and morphisms}
A $\s$\=/variety $X$ over $k$ is perfectly $\s$\=/reduced if and only if for every morphism $\phi\colon X\rightarrow Y$, and every $\s$\=/closed $\s$\=/subvariety $Z$ of $Y$ such that for every $\s$\=/field extension $K$ of $k$, $\phi_K(X(K))\subseteq Z(K)$, then $\phi(X)\subseteq Z$. 
\end{theorem}
\begin{proof}
This is analogous to a result in the ordinary case \cite[Lemma 2.5]{wibmer2021almost}.
    Consider the $\s$\=/ideal \begin{align}\label{eq: perfect closure ideal}
        I=\{f\in k\{X\}\ |\ f(x)=0\ \text{for all } x\in X(K)\text{ for all $\s$\=/field extensions $K$ of $k$}\}.
    \end{align}
    We claim that $I=\{[0]\}$ in $k\{X\}$. It is clear that $I$ is a perfect $\s$\=/ideal containing $0$, hence $\{[0]\}\subseteq I$.

    Now, suppose that $f\in I$ but $f\not\in \{[0]\}$. We know that $\{[0]\}$ is the intersection of a family of $\s$\=/prime $\s$\=/ideals of $k\{X\}$. Therefore, there exists some $\s$\=/prime $\s$\=/ideal $\mathfrak{p}\subseteq k\{X\}$ such that $f\not\in \mathfrak{p}$. Let $K$ be the field of fractions of $k\{X\}/\mathfrak{p}$, which is a $\s$\=/field extension of $k$. For any $x\in X(K)$, $f(x)=0$. That is, identifying $X(K)$ with $\Hom(k\{X\},K)$, for any $x\colon k\{X\}\rightarrow K$, $x(f)=0$. We can take $x$ to be the canonical map $k\{X\}\rightarrow k\{X\}/\mathfrak{p}\rightarrow \operatorname{Frac}(k\{X\}/\mathfrak{p})$, and under this map $f$ maps to $0$, telling us that $f\in\mathfrak{p}$, a contradiction. That is, $f$ lies in every $\s$\=/prime $\s$\=/ideal of $k\{X\}$, hence $f\in \{[0]\}$. 
    So we have that $I=\{[0]\}$ in $k\{X\}$. 

Let $X$ be perfectly $\s$\=/reduced, let $\phi\colon X\rightarrow Y$ be a morphism of $\s$\=/varieties and suppose that for each $\s$\=/field extension $K$ of $k$, $\phi_K(X(K))\subseteq Z(K)$ for some $\s$\=/closed $\s$\=/subvariety $Z$ of $Y$.
    Let $f\in \I(Z)\subseteq k\{Y\}$. That is, for every $k$\=/$\s$\=/algebra $R$ and every $x\in Z(R)$, $f(x)=0$. Let us show that $\phi^*(f)=0$. Let $K$ be a $\s$\=/field extension of $k$ and let $x\in X(K)$. That is, $x\colon k\{X\}\rightarrow K$. Then $\phi_K(x)=x\circ \phi^*$ lies in $\phi_K(X(K))\subseteq Z(K)$, so $f(x\circ \phi^*)=(\phi^*(f))(x)=0$. That is, $\phi^*(f)$ lies in the ideal (\ref{eq: perfect closure ideal}), and hence lies in $\{[0]\}$. Since $X$ is perfectly $\s$\=/reduced, $\phi^*(f)=0$, $\I(Z)\subseteq\ker(\phi^*)$ and hence $\phi(X)\subseteq Z$ as required.

Conversely, say that for every morphism $\phi\colon X\rightarrow Y$, for every $\s$\=/closed $\s$\=/subvariety $Z$ of $Y$ such that for every $\s$\=/field extension $K$ of $k$, $\phi_K(X(K))\subseteq Z(K)$, then $\phi(X)\subseteq Z$. Consider the identity morphism $\id\colon X\rightarrow X$. For every $\s$\=/field extension $K$ of $k$, $X(K)\subseteq X_{\operatorname{per}}(K)$, and hence $X\subseteq X_{\operatorname{per}}$. So $X$ is perfectly $\s$\=/reduced as required.
\end{proof}

\section{Components}\label{sec: components}

\subsection{Identity Component}

We now introduce the identity component of a $\s$\=/algebraic group and what it means for a $\s$\=/algebraic group to be connected. We will be adapting concepts and results from the ordinary case \cite[Section 6.2]{wibmer2022finiteness} and \cite[Section 6.1]{wibmer2021almost}. We will be considering the identity component of the underlying topological space of a $\s$\=/algebraic group. See \cite[Chapter 6]{waterhouse2012introduction} and \cite[Section 1b]{milne2017algebraic} for descriptions and properties of connected components of an algebraic group. Much of this work is really results on affine schemes (not necessarily of finite type) rather than difference algebraic groups. 

For a $\s$\=/variety $X$ over $k$, we equip $\Spec(k\{X\})$ with the Zariski topology. We denote by $\mathcal{V}(\mathfrak{a})$ the closed subset of $\Spec(k\{X\})$ defined by the ideal $\mathfrak{a}\subseteq k\{X\}$. That is, $\mathcal{V}(\mathfrak{a})$ is the set of all prime ideals of $k\{X\}$ containing $\mathfrak{a}$.

\begin{definition}
A \textbf{connected} (resp. \textbf{irreducible}) component of a $\s$\=/variety $X$ over $k$ is a maximal connected (resp. irreducible) subset of $\Spec(k\{X\})$.
\end{definition}

For a ring $R$, a connected component of $\Spec(R)$ can be written $\mathcal{V}(\mathfrak{a})$ where $\mathfrak{a}\subseteq R$ is an ideal generated by idempotents, and moreover, $\mathfrak{a}$ is the unique such ideal (see \cite[Section 10.22, Tag 00EB]{stacks}). In fact, if $\mathfrak{p}$ is a prime ideal of a ring $R$, the connected component of $\Spec(R)$ containing $\mathfrak{p}$ is $\mathcal{V}(\mathfrak{a})$, where $\mathfrak{a}$ is the ideal of $R$ generated by the idempotents in $\mathfrak{p}$. This is proven in \cite[Lemma 6.7]{wibmer2022finiteness}, and follows mainly from the previous fact.
If $\Spec(R)$ has finitely many connected components, we can find primitive idempotents $e_1,\dots,e_m\in R$ such that $e_1+\cdots+e_m=1$, and then $\Spec(R)=\mathcal{V}(1-e_1)\sqcup\cdots\sqcup \mathcal{V}(1-e_m)$ is the decomposition of $\Spec(R)$ into its connected components. Further, $\mathcal{V}(1-e_j)=\mathcal{V}(e_1,\dots,e_{j-1},e_{j+1},\dots,e_m)$.

A closed subset of $\Spec(R)$ is irreducible if and only if it is defined by a prime ideal of $R$. Therefore, irreducible components of $\Spec(R)$ correspond to minimal primes of $R$. In particular, if $(0)\subseteq R$ is prime, $\Spec(R)$ is irreducible. Equivalently, a closed subset $\mathcal{V}(I)$ is irreducible if $R/I$ has prime nilradical.

Unlike the case for affine schemes of finite type, the irreducible and connected components of algebraic groups coincide \cite[Corollary 1.35]{milne2017algebraic}. We get an analogous result for $\s$\=/algebraic groups.

\begin{proposition}\label[proposition]{prop: comps coincide}
   The irreducible and connected components of a $\s$\=/algebraic group $G$ coincide. 
\end{proposition}
\begin{proof}
This is analogous to the result for ordinary $\s$\=/algebraic groups, see \cite[Lemma 6.7]{wibmer2022finiteness}.
    We already know that every irreducible component of a $\s$\=/algebraic group is connected. Let us show that every connected component is irreducible.
    Let $\mathcal{C}$ be a connected component of $G$, so $\mathcal{C}=\mathcal{V}(\mathfrak{a})$ for some ideal $\mathfrak{a}\subseteq k\{G\}$ generated by idempotents. 
    Let $(G[i])_{i\in\mathbb{N}}$ be the Zariski closures of $G$ with respect to some algebraic group $\G$. Then for each $i\in\mathbb{N}$, the image of $\mathcal{C}$ under the projection map $\Spec(k\{G\})\rightarrow \Spec(k[G[i]])$ is connected and equal to $\mathcal{V}\bigl(\mathfrak{a}\cap k[G[i]]\bigr)$. So each $\mathcal{V}\bigl(\mathfrak{a}\cap k[G[i]]\bigr)$ is contained in a connected component of $G[i]$ (which is irreducible). We will show that we can choose defining ideals for these connected components that form a directed union, defining an irreducible, and hence connected, subset of $\Spec(G)$ containing $\mathfrak{a}$.  
    
    For each $i\in\mathbb{N}$, $G[i]$ is an algebraic group, hence it has finitely many connected components, and \begin{align*}
        k[G[i]]=e_{i,1}k[G[i]]\oplus\cdots\oplus e_{i,n_i}k[G[i]]
    \end{align*} for some primitive idempotents $e_{i,1},\dots,e_{i,n_i}\in k[G[i]]$. Since $\mathcal{V}\bigl(\mathfrak{a}\cap k[G[i]]\bigr)$ is connected, it is contained in $\mathcal{V}\bigl(1-e_{i,j_i}\bigr)$ for some unique $1\leq j_i\leq n_i$. Let $\mathfrak{b}_i=(e_{i,1},\dots,e_{i,j_i-1},e_{i,j_i+1},\dots,e_{i,n_i})$. Since $\mathcal{V}\bigl(\mathfrak{a}\cap k[G[i]]\bigr)$ is contained in $\mathcal{V}\bigl( \mathfrak{b}_i\bigr)$, and both ideals are generated by idempotents, $\mathfrak{b}_i\subseteq \mathfrak{a}\cap k[G[i]]$ for each $i\in\mathbb{N}$. 
    The closure of the image of $\mathcal{V}(\mathfrak{b}_{i+1})$ in $G[i]$ is a connected component and equal to $\mathcal{V}\bigl(\mathfrak{b}_{i+1}\cap k[G[i]]\bigr)$. Further, it contains $\mathcal{V}\bigl(\mathfrak{a}\cap k[G[i]]\bigr)$ in $G[i]$, so we have $\mathcal{V}\bigl(\mathfrak{b}_{i+1}\cap k[G[i]]\bigr)= \mathcal{V}(\mathfrak{b}_i)$. That is, $\mathfrak{b}_i= \mathfrak{b}_{i+1}\cap k[G[i]]$. 
    
    Therefore $\mathfrak{b}=\cup_{i\in\mathbb{N}}\mathfrak{b}_i$ is an ideal of $k\{G\}$, and since $\mathfrak{b}\subseteq \mathfrak{a}$, 
    $\mathcal{V}(\mathfrak{a})\subseteq \mathcal{V}(\mathfrak{b})$.
    Since each $\mathcal{V}(\mathfrak{b}_i)$ is a connected component of an algebraic group, it is irreducible, and hence $k[G[i]]/\mathfrak{b}_i$ has a prime nilradical for each $i\in\mathbb{N}$. Then $k\{G\}/\mathfrak{b}=\cup_{i\in\mathbb{N}}k[G[i]]/\mathfrak{b}_i$ has a prime nilradical. That is, $\mathcal{V}(\mathfrak{b})$ is irreducible and hence connected. By maximality of $\mathcal{V}(\mathfrak{a})$, we get that $\mathcal{V}(\mathfrak{a})=\mathcal{V}(\mathfrak{b})$. That is, any connected component is irreducible. The result follows.
\end{proof}

\begin{definition}
    As irreducible and connected components of a $\s$\=/algebraic group coincide, we now just refer to the \textbf{components} of a $\s$\=/algebraic group. These are in one-to-one correspondence with the minimal prime ideals of $k\{G\}$.
\end{definition}

Next, we introduce the identity component of a $\s$\=/algebraic group via a universal property and then show the relation between this and the components. 

Recall that a $k$\=/algebra $A$ is \'etale if $A\otimes_k \bar{k}$ is isomorphic (as a $\bar{k}$\=/algebra) to a finite direct product of copies of $\bar{k}$. In particular, an \'etale $k$\=/algebra is finite\=/dimensional as a $k$\=/algebra. 

\begin{definition}
    A finitely $\s$\=/generated $k$\=/$\s$\=/algebra $R$ is called \textbf{$\s$\=/\'etale} over $k$ if for every $r\in R$, there is a separable polynomial $f$ over $k$ such that $f(r)=0$. A $\s$\=/algebraic group $G$ is called $\s$\=/\'etale if $k\{G\}$ is $\s$\=/\'etale over $k$.
\end{definition}

\begin{lemma}
    A finitely $\s$\=/generated $k$\=/$\s$\=/algebra $R$ is $\s$\=/\'etale if and only if it is a union of \'etale $k$\=/algebras.
\end{lemma}
\begin{proof}
Every element of a finite \'etale $k$\=/algebra is separable over $k$, so if $R$ is a union of \'etale $k$\=/algebras, it is $\s$\=/\'etale. Conversely, if an element $r\in R$ satisfies a separable polynomial over $k$, then $r$ lies in an \'etale $k$\=/algebra, say $A_r$. Therefore $R=\bigcup_{r\in R}A_r$ as required.
\end{proof}

For a $k$\=/algebra $R$, denote by $\pi_0(R)$ the union of all \'etale $k$\=/subalgebras of $R$ (all elements of $R$ annulling a separable polynomial over $k$). This is a subalgebra of $R$, and for $k$\=/algebras $R$ and $S$, $\pi_0(R\otimes_k S)=\pi_0(R)\otimes_k \pi_0(S)$ \cite[Section 6.5]{waterhouse2012introduction}. When $R$ is a $k$\=/Hopf algebra, $\pi_0(R)$ is a $k$\=/Hopf subalgebra since Hopf algebra structure maps are morphisms of $k$\=/algebras \cite[Section 6.7]{waterhouse2012introduction}.
If $R$ is a $k$\=/$\s$\=/algebra and $r\in R$ satisfies a separable polynomial $f$ over $k$, then for each $1\leq j\leq n$, $\s_j(r)$ satisfies the separable polynomial ${^{\s_j}}f$ obtained from $f$ by applying $\s_j$ to each of its coefficients. That is, $\pi_0(R)$ is a $k$\=/$\s$\=/subalgebra of $R$ (see the ordinary case \cite[Proposition 6.13]{wibmer2022finiteness} for more details). Therefore, if $R$ is a finitely $\s$\=/generated $k$\=/$\s$\=/Hopf algebra, $\pi_0(R)$ is a $k$\=/$\s$\=/Hopf algebra and hence is finitely $\s$\=/generated by \Cref{the: sub alg fin gen}, and hence is $\s$\=/\'etale (as it is a union of \'etale algebras). The $\s$\=/algebraic group represented by this $k$\=/$\s$\=/Hopf algebra satisfies the following universal property.

\begin{lemma}\label[lemma]{lem: sigma etale universal prop}
    Let $G$ be a $\s$\=/algebraic group over $k$. Then there exists a $\s$\=/\'etale $\s$\=/algebraic group $\pi_0(G)$ and a morphism $G\rightarrow \pi_0(G)$ of $\s$\=/algebraic groups such that, if $G\rightarrow H$ is a morphism of $\s$\=/algebraic groups and $H$ is a $\s$\=/\'etale $\s$\=/algebraic group, then there is a unique morphism $\pi_0(G)\rightarrow H$ making the diagram in \Cref{fig: s etale univ prop} commute. The $\s$\=/algebraic group $\pi_0(G)$ is unique up to isomorphism.
    \begin{figure}[!htbp]
\centering
\begin{tikzpicture}  
\node (x)   {$G$};
  \node (z) at ([xshift=3cm]$(x)$) {$\pi_0(G)$};  
   \node (s) at ([yshift=-1.2cm]$(x)!0.5!(z)$) {$H$}; 
  \draw[line] (x)-- (z) node[midway,above, color=black] {};  
  \draw[line] (x)-- (s) node[midway,left, color=black] {};
  \draw[dashed, ->] (z)--(s) node[midway,right, color=black] {};
\end{tikzpicture} 
\caption{Universal Property for $G\rightarrow \pi_0(G)$}
\label{fig: s etale univ prop}
\end{figure}
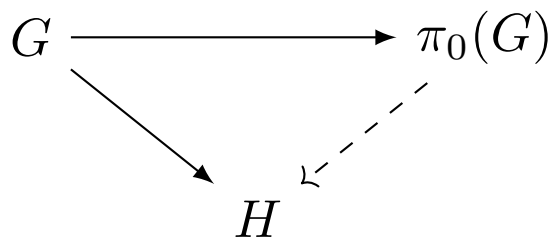
\end{lemma}
\begin{proof}
    This is analogous to the ordinary case \cite[Proposition 6.1]{wibmer2021almost}. As $\pi_0(k\{G\})$ is a finitely $\s$\=/generated $k$\=/$\s$\=/Hopf algebra (see the argument above), $\pi_0(k\{G\})$ represents a $\s$\=/algebraic group, call this $\pi_0(G)$. The inclusion $\pi_0(k\{G\})\hookrightarrow k\{G\}$ corresponds to a quotient morphism $G\rightarrow \pi_0(G)$ of $\s$\=/algebraic groups. 

    Suppose that $H$ is a $\s$\=/\'etale $\s$\=/algebraic group and that $\phi\colon G\rightarrow H$ is a morphism of $\s$\=/algebraic groups with dual morphism $\phi^*\colon k\{H\}\rightarrow k\{G\}$. As every element of $k\{H\}$ satisfies a separable polynomial over $k$, every element of $\phi^*(k\{H\})\subseteq k\{G\}$ satisfies a separable polynomial over $k$, that is, $\phi^*(k\{H\})\subseteq \pi_0(k\{G\})$. Therefore, we have an induced morphism $k\{H\}\rightarrow \pi_0(k\{G\})$ of $k$\=/$\s$\=/Hopf algebras corresponding to a morphism $\pi_0(G)\rightarrow H$. As $k\{H\}\rightarrow k\{G\}$ factors uniquely through $\pi_0(k\{G\})$, $G\rightarrow H$ factors uniquely through $\pi_0(G)$ as required.
\end{proof}

\begin{definition}
    Given a $\s$\=/algebraic group $G$, we call the $\s$\=/\'etale $\s$\=/algebraic group $\pi_0(G)$ determined by the universal property (\Cref{lem: sigma etale universal prop}) the \textbf{group of components} of $G$. The kernel $G^o$ of the quotient morphism $G\rightarrow\pi_0(G)$ is a normal $\s$\=/closed subgroup of $G$, which we call the \textbf{identity component} of $G$.
\end{definition}

Let us see the justification for the name `group of components' given to $\pi_0(G)$.

\begin{lemma}\label[lemma]{lem: correspondence between components}
    Let $G$ be a $\s$\=/algebraic group. There is a one to one correspondence between components of $G$ and components of $\pi_0(G)$, and every component of $\pi_0(G)$ consists of a single point.
\end{lemma}
\begin{proof}
Every element of $k\{\pi_0(G)\}=\pi_0(k\{G\})$ is algebraic over $k$.
For any prime ideal $\mathfrak{p}\subseteq k\{\pi_0(G)\}$, $k\{\pi_0(G)\}/\mathfrak{p}$ is an integral domain that is algebraic over $k$, hence is a field, and hence $\mathfrak{p}$ is maximal. So every prime ideal of $k\{\pi_0(G)\}$ is both maximal and minimal, therefore each prime ideal of $k\{\pi_0(G)\}$ is a component of $\Spec(k\{\pi_0(G)\})$.
We know that $\mathfrak{p}\mapsto \mathfrak{p}\cap k\{\pi_0(G)\}$ takes minimal primes of $k\{G\}$ to minimal primes of $k\{\pi_0(G)\}$. The proof that this is a one to one correspondence does not differ to the ordinary case \cite[Lemma 6.15]{wibmer2022finiteness}.
\end{proof}

Now, analogously to the case for algebraic groups, we have several equivalent conditions for a $\s$\=/algebraic group to be connected.

\begin{theorem}\label{the: connected equiv cond}
    Let $G$ be a $\s$\=/algebraic group. The following are equivalent: \begin{itemize}
        \item[(i)] $G^o=G$,
        \item[(ii)] $\pi_0(G)=1$,
        \item[(iii)] the topological space of $G$ is connected,
        \item[(iv)] the nilradical of $k\{G\}$ is a prime ideal.
    \end{itemize}
\end{theorem}
\begin{proof}
This is analogous to the ordinary case \cite[Lemma 6.7]{wibmer2021almost}. $(i)\iff(ii)$ is immediate as $G/G^o=\pi_0(G)$. The implications $(ii)\iff (iii)$ follow from \Cref{lem: correspondence between components}. $(iii)\iff (iv)$ holds as $\Spec(k\{G\})$ is connected if and only if it is irreducible by \Cref{prop: comps coincide}.
     \end{proof}

\begin{definition}
    A $\s$\=/algebraic group $G$ is \textbf{connected} if it satisfies one of the equivalent conditions in \Cref{the: connected equiv cond}.
\end{definition}

\begin{lemma}
    If $\G$ is a connected algebraic group over $k$, then $\sk\G$ is a connected $\s$\=/algebraic group. 
\end{lemma}
\begin{proof}
    For each $\tau\in T_\s$, ${^\tau}\G$ is connected \cite[Proposition 2.37, Section 2g]{milne2017algebraic}, and hence for each $i\in\mathbb{N}$, $\G[i]$ is connected. Therefore, the nilradical of each $k[\G[i]]$ is a prime ideal, and hence the nilradical of $k\{\sk\G\}$ is a prime ideal as required. 
\end{proof}

 \begin{example}\label[example]{ex: fixed subgroup connected}
     Let $\tau\in T_\s$ and let $\G$ be an algebraic group over $k$ such that $\G=(\G_0)_k$, where $\G_0$ is an algebraic group over $k^\tau$. Consider the $\s$\=/closed subgroup $G$ of $\sk\G$ introduced in \Cref{ex: intro of fixed subgroup}, where for a $k$\=/$\s$\=/algebra $R$,\begin{align*}
        G(R)=\{g\in (\sk\G)(R)\ |\ \tau(g)=g\}.
    \end{align*}
    When $\G$ is a connected algebraic group, $G$ is a connected $\s$\=/algebraic group.
    We saw in \Cref{ex: invariants of fixed subgroup} that for each $i\in\mathbb{N}$, \begin{align*}
        G[i]\cong \prod_{\substack{\gamma\in T_\s[i]\\\tau\nmid\gamma}}{^{\gamma}}\G.
    \end{align*}
    For each $i\in\mathbb{N}$, $G[i]$ is the product of connected algebraic groups, hence is connected. That is, the nilradical of each $k[G[i]]$ is prime, so the nilradical of $k\{G\}$ is prime and $G$ is connected.
 \end{example}

It is not trivial that $G^o$ itself is actually connected as a $\s$\=/algebraic group, let us prove this statement.

\begin{lemma}\label[lemma]{lem: G^0 connected}
    Let $G$ be a $\s$\=/algebraic group. Then $G^o$ is connected.
\end{lemma}
\begin{proof}
This is analogous to a result in the ordinary case \cite[Lemma 6.11]{wibmer2021almost}. Every ideal in an \'etale $k$\=/algebra is generated by idempotents, so $\mathfrak{m}_{\pi_0(G)}=\mathfrak{m}_G\cap k\{\pi_0(G)\}$ is generated as an ideal of $k\{\pi_0(G)\}$ by idempotents. Further, since every idempotent in $\mathfrak{m}_G$ lies in $k\{\pi_0(G)\}$, $(\mathfrak{m}_{\pi_0(G)})$ is the ideal of $k\{G\}$ generated by every idempotent in $\mathfrak{m}_G$, and hence $\mathcal{V}((\mathfrak{m}_{\pi_0(G)}))$ is the connected component of $G$ containing $\mathfrak{m}_G$. Now, since $G^o$ is the kernel of $G\rightarrow \pi_0(G)$, $\I(G^o)=(\mathfrak{m}_{\pi_0(G)})\subseteq k\{G\}$. Then $\Spec(k\{G^o\})\cong \Spec(k\{G\}/(\mathfrak{m}_{\pi_0(G)}))$ is homeomorphic (as a topological space) to $\mathcal{V}((\mathfrak{m}_{\pi_0(G)}))\subseteq\Spec(k\{G\})$, and hence is connected as a topological space. That is, $G^o$ is connected.
\end{proof}

Let us see that passing to the connected components is compatible with the formation of the Zariski closures of a $\s$\=/algebraic group.

\begin{lemma}\label[lemma]{lem: connected zariskis}
    Let $G$ be a $\s$\=/algebraic group, and let $G^o$ be its identity component. Let $(G[i])_{i\in\mathbb{N}}$ and $(G^o[i])_{i\in\mathbb{N}}$ be the Zariski closures of $G$ and $G^o$ with respect to some algebraic group $\G$ respectively. For each $i\in\mathbb{N}$, one can find the connected component $G[i]^o$ of the algebraic group $G[i]$ (see \cite[Section 6.7]{waterhouse2012introduction}). Then for each $i\in\mathbb{N}$, 
        $G^o[i]=G[i]^o$,
    and in particular $G$ is connected if and only if each $G[i]$ is connected.
\end{lemma}
\begin{proof}
    The algebraic groups $G^o[i]$ and $G[i]^o$ are both defined by the ideal of $k[G[i]]$ generated by all the idempotents contained in $\mathfrak{m}_{k[G[i]]}$, hence are equal.     
    If each $G[i]$ is connected, \begin{align*}
        k\{G^o\}=\bigcup_{i\in\mathbb{N}}k[G^o[i]]=\bigcup_{i\in\mathbb{N}}k[G[i]^o]=\bigcup_{i\in\mathbb{N}}k[G[i]]=k\{G\}
    \end{align*}
    and hence $G=G^o$ and $G$ is connected. If $G=G^o$ is connected, for each $i\in\mathbb{N}$, $k[G[i]]=k[G^o[i]]=k[G[i]^o]$, that is $G[i]=G[i]^o$ is connected.
\end{proof}

\begin{corollary}\label[corollary]{cor: No normal}
    Suppose that $N$ is a normal $\s$\=/closed subgroup of a $\s$\=/algebraic group $G$ over $k$. Then $N^o$ is a normal $\s$\=/closed subgroup of $G$.
\end{corollary}
\begin{proof}
    Let $\G$ be an algebraic group over $k$ such that $G$ is a $\s$\=/closed subgroup of $\sk\G$. Let $(G[i])_{i\in\mathbb{N}}$, $(N[i])_{i\in\mathbb{N}}$ and $(N^o[i])_{i\in\mathbb{N}}$ be the Zariski closures of $G$, $N$ and $N^o$ in $\G$ respectively. By \Cref{lem: rel between N[i] normal and N normal}, for each $i\in\mathbb{N}$, $N[i]$ is normal in $G[i]$. Then each $N[i]^o$ is normal in $G[i]$ \cite[Proposition 1.52]{milne2017algebraic}. By \Cref{lem: connected zariskis}, for each $i\in\mathbb{N}$, $N^o[i]=N[i]^o$ is normal in $G[i]$, and hence $N^o$ is normal in $G$.
\end{proof}

We now see the analogue to \cite[Corollary 6.13]{wibmer2021almost}.

\begin{lemma}\label[lemma]{lem: connected dimensions equal}
    Let $G$ be a $\s$\=/algebraic group. Then $a_d(G)=a_d(G^o)$ for each $-1\leq d\leq n$. In particular, $G$ and $G^o$ have the same $\s$\=/type and typical $\s$\=/dimension.
    \end{lemma}
\begin{proof}
Let $(G^o[i])_{i\in\mathbb{N}}$ and $(G[i])_{i\in\mathbb{N}}$ be the Zariski closures of $G^o$ and $G$ in some algebraic group $\G$ respectively.
    For each $i\in\mathbb{N}$, $\dim(G[i]^o)=\dim(G[i])$ \cite[Section 1b, page 17]{milne2017algebraic}, and  \begin{align*}
        \dim(G[i])=\dim(G[i]^o)=\dim(G^o[i])
    \end{align*}
    by \Cref{lem: connected zariskis}. That is, the dimension polynomials for $G$ and $G^o$ are equal, and the result follows.
\end{proof}

We now have everything we need to prove that although $a_d(G_{\operatorname{red}})$ is not necessarily equal to $a_d(G)$ for each $-1\leq d\leq n$ (see \Cref{ex: example sigma type not same}), we do have $\sd(G_{\operatorname{per}})=\sd(G)$.

\begin{lemma}\label[lemma]{lem: sdims all equal}
    Let $G$ be a $\s$\=/algebraic group. When $k$ has the required properties for these to be $\s$\=/algebraic groups (see \Cref{prop: closures are subgroups}), then $\sd(G)$ is equal to $\sd(G_{\operatorname{red}})$, $\sd(G_{\s_j\text{-}\operatorname{red}})$ for $1\leq j\leq n$, $\sd(G_{\s\text{-}\operatorname{red}})$ and $\sd(G_{\operatorname{per}})$ respectively. 
\end{lemma}
\begin{proof}
    This is analogous to a result in the ordinary case \cite[Lemma 6.14]{wibmer2021almost}.
    We know that $\sd(G)=\sd(G^o)$ by the previous lemma.
    Similarly to the ordinary case, we see that $(G^o)_{\s_j\text{-}\operatorname{red}}\leq G_{\s_j\text{-}\operatorname{red}}$ for each $1\leq j\leq n$, $(G^o)_{\s\text{-}\operatorname{red}}\leq G_{\s\text{-}\operatorname{red}}$ and $(G^o)_{\operatorname{per}}\leq G_{\operatorname{per}}$. By \Cref{lem: G^0 connected}, we can assume that $G$ is connected. 
    Since a perfectly $\s$\=/reduced $\s$\=/algebraic group is reduced and $\sd(G_{\operatorname{red}})=\sd(G)$ (\Cref{lem: G red invariants}), to prove that $\sd(G_{\operatorname{per}})=\sd(G)$, we can assume that $G$ is reduced. Since $G$ is connected and reduced,
     the zero ideal of $k\{G\}$ is prime, and $G_{\operatorname{per}}=G_{\s\text{-}\operatorname{red}}$. So the result reduces to $\sd(G)=\sd(G_{\s\text{-}\operatorname{red}})$, which is precisely the statement of \Cref{cor: sd G sd G s red}.
\end{proof}

\subsection{Strong Identity Component}\label{sec: strong id comp}

Recall that if $\G$ is a smooth, connected algebraic group, any proper closed subgroup of $\G$ has strictly smaller dimension. Let us see the $\s$\=/algebraic group analogue to this.

\begin{definition}\label[definition]{def: strongly connected}
    Let $G$ be a $\s$\=/algebraic group with $\st(G)=d>-1$. By \Cref{prop: intersection property} and \Cref{cor: descending chain stabilises}, of all the $\s$\=/closed subgroups $H$ of $G$ with $a_d(H)=a_d(G)$, there is a unique smallest one, which we call the \textbf{strong identity component} $G^{so}$ of $G$. A $\s$\=/algebraic group $G$ with $\st(G)>-1$ is called \textbf{strongly connected} if $G=G^{so}$.
\end{definition}

\begin{lemma}\label[lemma]{ex: smooth conn alg grp str con}
    Let $\G$ be a smooth, connected algebraic group over a $\s$\=/field $k$ with $\dim(\G)>0$. Then $\sk\G$ is strongly connected.
\end{lemma}
\begin{proof}
In \cite[Section 10.3]{mcgrath2026dimension}, a correspondence is established between $\s$\=/algebraic groups $G$ such that $k\{G\}$ is a $\s$\=/domain, and $\s$\=/field extensions of $k$. For more details on $\s$\=/field extensions, see \cite[Section 4]{levin2008difference}. 
We recall the necessary results for this proof. Given a $\s$\=/algebraic group $G$ over $k$ such that $k\{G\}$ is a $\s$\=/domain, one can consider the Zariski closures $(G[i])_{i\in\mathbb{N}}$ of $G$ in $\sk\G$. Then there exists a finite subset $A\subseteq k[G[0]]$ such that $A$ generates $k\{G\}$ as a $k$\=/$\s$\=/algebra, in particular one can find a subset $B\subseteq A$ that is a $\s$\=/transcendence basis for the field of fractions $k\langle G\rangle$ of $k\{G\}$, which is a $\s$\=/field. Then for each $i\in\mathbb{N}$, \begin{align*}
    \dim(G[i])=trdeg_kk(\{\tau(a)\ |\ a\in A,\ \tau\in T_\s[i]\})\geq trdeg_kk(\{\tau(b)\ |\ b\in B,\ \tau\in T_\s[i]\})=|B||T_\s[i]|.
\end{align*}
Further, $\sd(G)$ is equal to the $\s$\=/transcendence degree of $k\langle G\rangle$, which is equal to the cardinality of $B$.

Let us proceed with the proof.
 For each $i\in\mathbb{N}$, $\G[i]=\prod_{\tau\in T_\s[i]}{^\tau}\G$ is a smooth and connected algebraic group. Given a proper $\s$\=/closed subgroup $H$ of $\sk\G$, for large enough $i\in\mathbb{N}$, $H[i]$ is a proper closed subgroup of $\G[i]$, and hence $\dim(H[i])<\dim(\G[i])$. Recall that for each $i\in\mathbb{N}$, $\dim(\G[i])=\dim(\G)| T_\s[i]|=\dim(\G)\binom{i+n}{n}$ (\Cref{ex: algebraic group stype}).
    Let us firstly prove that $\sd(H)<\sd(\sk\G)=\dim(\G)$ in the case where $k$ is inversive and algebraically closed.  
     Since $\sd(H)=\sd(H^o)$ by \Cref{lem: connected dimensions equal}, and $\sd(H)=\sd(H_{\operatorname{red}})=\sd(H_{\s\text{-}\operatorname{red}})$ by \Cref{lem: sdims all equal}, we can assume that $H$ is connected and perfectly $\s$\=/reduced. Therefore, the zero ideal of $k\{H\}$ is prime and reflexive, and $k\{H\}$ is a $\s$\=/domain. We already know (see the proof of \Cref{lem: alg grp per sigma red}) that $k\{\sk\G\}$ is a $\s$\=/domain. Therefore, we can consider the $\s$\=/fields $k\langle H\rangle$ and $k\langle \sk\G\rangle$, the fields of fractions of $k\{H\}$ and $k\{\sk\G\}$ respectively.

     There exists $f_1,\dots,f_s\in k[\G]=k[\G[0]]$ such that $k\{\sk\G\}=k\{f_1,\dots,f_s\}$, and hence the field of fractions $k\langle \sk\G\rangle$ is generated as a $\s$\=/field extension of $k$ by $f_1,\dots,f_s$. Now, $k\{H\}$ is generated as a $k$\=/$\s$\=/algebra by the images $\bar{f_1},\dots,\bar{f_s}$ of $f_1,\dots,f_s$ in $k[H[0]]$, and hence $k\langle H\rangle $ is generated as a $\s$\=/field extension of $k$ by $\bar{f_1},\dots,\bar{f_s}$. 
    Some subset $\{\bar{f_1},..,\bar{f_r}\}$ of $\{\bar{f_1},\dots,\bar{f_s}\}$ (perhaps relabelled) is a $\s$\=/transcendence basis for $k\langle H\rangle$ over $k$ by \cite[Theorem 4.1.8(i)]{levin2008difference}, so $\sd(H)=r$. 
    Since $\bar{f_1},\dots,\bar{f_r}$ are $\s$\=/algebraically independent, so are $\{f_1,\dots,f_r\}\subseteq \{f_1,\dots,f_s\}$. Then $\{f_1,\dots,f_r\}$ can be extended to a $\s$\=/transcendence basis of $k\langle \sk\G\rangle$ by \cite[Theorem 4.1.8(ii)]{levin2008difference}. 

    Suppose that $\{f_1,\dots,f_r\}$ itself is already a $\s$\=/transcendence basis of $k\langle \sk\G\rangle$. Then $\sd(\sk\G)=r$, and for each $i\in\mathbb{N}$, $\dim(H[i])\geq r|T_\s[i]|=\dim(\G[i])$, that is, $\dim(H[i])=\dim(\G[i])$, a contradiction.
    Therefore, a $\s$\=/transcendence basis of $k\langle \sk\G\rangle$ over $k$ is strictly larger than $\{f_1,\dots,f_r\}$, and $\sd(\sk\G)>r$. Hence $\sd(H)<\sd(\sk\G)=\dim(\G)$, as required.

    If the $\s$\=/field $k$ was not inversive and algebraically closed, we could pass via base change to a $\s$\=/field $K$ that is (for example, we could take $K$ to be the inversive closure of the algebraic closure of $k$, see \cite[Propositions 2.1.7 and 2.1.9]{levin2008difference}). Since $H\leq \sk\G$ is a proper $\s$\=/closed subgroup, $H_K\leq(\sk\G)_K$ is a proper $\s$\=/closed subgroup and hence $\sd(H_K)<\sd((\sk\G)_K)$. Since $\s$\=/dimension is preserved by base change (\Cref{lem: dimension preserved after base change}), $\sd(H)=\sd(H_K)<\sd((\sk\G)_K)=\sd(\sk\G)$ as required. 
\end{proof}

We will see (\Cref{ex: fixed subgroup strongly connected}) that with certain assumptions on the algebraic group $\G$, the fixed subgroup introduced in \Cref{ex: intro of fixed subgroup} is  strongly connected. This is postponed as \Cref{prop: H per sigma red} is needed for the explanation.

\Cref{lem: connected dimensions equal,lem: G red invariants} tell us that a strongly connected $\s$\=/algebraic group is both connected and reduced. Note that it is not necessarily $\s$\=/reduced or perfectly $\s$\=/reduced. For example, the $\s$\=/algebraic group $H$ from \Cref{ex: H first def} is not $\s_1$\=/reduced, but we see that it is strongly connected.

\begin{example}\label[example]{ex: H and G strongly connected}
    Consider the $\s$\=/closed subgroup $H$ of $\sk\mathbb{G}_a$ over a $\s$\=/field $k$ with $\s=\{\s_1,\s_2\}$ introduced in \Cref{ex: H first def}. See \Cref{fig: zariskis H example} for a visualisation of the Zariski closures $(H[i])_{i\in\mathbb{N}}$ of $H$ in $\mathbb{G}_a$. Recall from \Cref{ex: zariskis} that for each $i\in\mathbb{N}$, $H[i]\cong\mathbb{G}_a^{i+1}$. That is, for each $i\in\mathbb{N}$, $\dim(H[i])=i+1$, therefore $\st(H)=1$ and $a_1(H)=1$. Let us see that while $H$ is not $\s_1$\=/reduced (and hence not perfectly $\s$\=/reduced), it is strongly connected.

Let $H_1$ be a proper $\s$\=/closed subgroup of $H$, and let $(H_1[i])_{i\in\mathbb{N}}$ be the Zariski closures of $H_1$ in $\mathbb{G}_a$. For each $i\geq 1$, consider the restriction $\pi_i\colon H_1[i]\rightarrow H_1[i-1]$ of (\ref{eq: def of pi map}). This is a quotient morphism of algebraic groups, and hence $\dim(H_1[i])=\dim(H_1[i-1])+\dim(\ker(\pi_i|_{H_1[i]}))$ for each $i\geq 1$. We will firstly prove that for each $i\geq 2$, $\dim(\ker(\pi_i|_{H_1[i]}))\leq \dim(\ker(\pi_{i-1}|_{H_1[i-1]}))$. Due to the fact that the diagram in \Cref{fig: commutative diag} commutes, for each $i\geq 2$, there is a well defined restriction \begin{align}\label{eq: s2 restricted kernels}
    (\s_2)_i\colon \ker(\pi_i|_{H_1[i]})\rightarrow {^{\s_2}}\ker(\pi_{i-1}|_{H_1[i-1]}),\ (h_{\tau})_{\tau\in T_\s[i]}\mapsto (h_{\s_2\tau})_{\tau\in T_\s[i-1]}.
\end{align}
We will use a similar approach to the proof of \cite[Lemma 6.4]{mcgrath2026dimension} to show that this is a closed embedding for each $i\geq 2$.
Let $(h_{\tau})_{\tau\in T_\s[i]}\in \ker(\pi_i|_{H_1[i]})$ for some $i\geq 1$. Since $\pi_i(\ker(\pi_i|_{H_1[i]}))=0$, $h_\tau=0$ for each $\tau\in T_\s[i-1]$, and since $(h_{\tau})_{\tau\in T_\s[i]}\in H[i]$, $h_{\s_1\tau}=0$ for each $\tau\in T_\s[i-1]$. That is, given $(h_{\tau})_{\tau\in T_\s[i]}\in \ker(\pi_i|_{H_1[i]})$, the only $h_\tau$ that is non-zero is $h_{\s_2^i}$. 
Therefore, for each $k$\=/algebra $R$, (perhaps after some reordering of products) $(\s_2)_i$ is of the form \begin{align*}
    ((\s_2)_i)_R\colon \ker(\pi_i|_{H_1[i]})(R)\rightarrow {^{\s_2}}\ker(\pi_{i-1}|_{H_1[i-1]})(R),\ (\ \underbrace{0,\dots,0}_{\mathclap{{T_\s[i]-1 \text{ many}}}}\ , h_{\s_2^i})\mapsto (\ \underbrace{0,\dots,0}_{\mathclap{{T_\s[i-1]-1 \text{ many}}}}\ , h_{\s_2^i}),
\end{align*}
which is clearly injective. Hence, for each $i\geq 2$, the morphism (\ref{eq: s2 restricted kernels}) is a closed embedding and $\dim(\ker(\pi_i|_{H_1[i]}))\leq \dim(\ker(\pi_{i-1}|_{H_1[i-1]}))$.

Since $H_1$ is a proper $\s$\=/closed subgroup of $H$, for large enough $i\in\mathbb{N}$, $H_1[i]$ is a proper closed subgroup of $H[i]\cong \mathbb{G}_a^{i+1}$. Since $\mathbb{G}_a^{i+1}$ is smooth and connected, if $H_1[i]$ is a proper closed subgroup of $H[i]$, $\dim(H_1[i])<\dim(H[i])$. 
Let $m\in\mathbb{N}$ be the smallest natural number such that $H_1[m]<H[m]$. 
Firstly suppose that $m\geq 1$.
Then $\dim(H_1[m-1])=\dim(H[m-1])$, and \begin{align*}
    \dim(\ker(\pi_{m}|_{H_1[m]}))=\dim(H_1[m])-\dim(H_1[m-1])< \dim(H[m])-\dim(H[m-1])=1.
\end{align*}
That is, $\dim(\ker(\pi_{m}|_{H_1[m]}))=0$. Therefore, for all $i\geq m$, $\dim(\ker(\pi_i|_{H_1[i]}))=0$ and $\dim(H_1[i])=\dim(H_1[m-1])=m$. 
In this case, $a_1(H_1)=0<1$.

If $m=0$, then $H_1[0]$ is a proper closed subgroup of $H[0]\cong\mathbb{G}_a$, hence $\dim(H_1[0])=0$. Notice that $(\s_2)_1\colon \ker(\pi_1|_{H_1[1]})\rightarrow {^{\s_2}}H_1[0]$, $(0,0,h_{\s_2})\mapsto h_{\s_2}$ is a closed embedding, so $\dim(\ker(\pi_1|_{H_1[1]}))=0$ and hence for all $i\geq 1$, $\dim(\ker(\pi_i|_{H_1[i]}))=0$. Therefore, $\dim(H_1[i])=0$ for all $i\in\mathbb{N}$, and hence $a_1(H_1)<1$.
That is, $H$ is a strongly connected $\s$\=/algebraic group.

    We can use an analogous argument to establish that the $\s$\=/algebraic group $G$ introduced in \Cref{ex: G first def} is also strongly connected (notice that $G$ is not $\s_2$\=/reduced).
    \end{example}

For the proof of the Jordan\=/H\"older theorem, we will be taking a normal $\s$\=/closed subgroup of a strongly connected $\s$\=/algebraic group, and passing to the strong identity component of this. In order to form the necessary quotients, we also need this strong identity component to be normal. In this section, we explore the necessary assumptions on both the base $\s$\=/field and the $\s$\=/algebraic groups for this to hold.

Since isomorphism (of $\s$\=/algebraic groups) preserves typical $\s$\=/dimension, any automorphism of a $\s$\=/algebraic group $G$ induces an automorphism of $G^{so}$.
Therefore, if $N$ is a normal $\s$\=/closed subgroup of a strongly connected $\s$\=/algebraic group $G$, for any $g\in G(k)$, $g$ induces an automorphism of $N$ and therefore of $N^{so}$. This tells us that $N^{so}(k)$ is normal in $G(k)$. In fact, we will see (\Cref{cor: normality preserved field extensions}) that with relevant assumptions on the $k$, for any $\s$\=/field extension $K$ of $k$, $N^{so}(K)$ is normal in $G(K)$. 

For a $\s$\=/algebraic group $G$ over $k$ with $\st(G)=d$ and a $\s$\=/field extension $K$ of $k$, since $(G^{so})_K$ is a $\s$\=/closed subgroup of $G_K$ with $a_d((G^{so})_K)=a_d(G^{so})=a_d(G)=a_d(G_K)$, that is, $(G_K)^{so}\leq(G^{so})_K$ immediately. We will use a Galois descent method to prove that with certain assumptions on the base $\s$\=/field, the opposite inclusion is true and hence the strong identity component is invariant under $\s$\=/field extension of the base $\s$\=/field. 
This Galois descent method is analogous to that used both for algebraic groups \cite[1.54]{milne2017algebraic} and ordinary $\s$\=/algebraic groups \cite[Section 6.2]{wibmer2021almost}. Given a $\s$\=/closed subgroup $H'$ of the $\s$\=/algebraic group $G_L$ obtained from $G$ by base extension, we see which conditions are needed on $k$, $L$ and $H'$ to conclude that there is a $\s$\=/closed subgroup $H$ of $G$ such that $H'=H_L$.

\begin{lemma}\label[lemma]{lem: galois descent comes from}
    Let $G$ be a $\s$\=/algebraic group over an inversive and algebraically closed $\s$\=/field $k$ with $\st(G)>-1$, and let $K$ be a $\s$\=/field extension of $k$. Then there exists a $\s$\=/closed subgroup $H$ of $G$ such that $H_K=(G_K)^{so}$.
\end{lemma}
\begin{proof}
    We will firstly show that with these assumptions on $k$, there is a $\s$\=/field extension $L$ of $K$ such that $L^{\operatorname{Aut(L|k)}}=k$.
    Then we will prove that there is a $\s$\=/closed subgroup $H$ of $G$ such that $H_L=(G_L)^{so}$, and it is for this choice of $H$ that $H_K=(G_K)^{so}$. 

    The tensor product $K\otimes_k K$ is a $\s$\=/domain by \Cref{cor: tensor of domains}. Therefore, its field of fractions $K_1$ is a $\s$\=/field, which can be considered as a $\s$\=/field extension of $K$ via $a\mapsto a\otimes 1$. Then $\tau(a\otimes b)=b\otimes a$ is a $\s$\=/field morphism fixing all the elements of $k$, and moving every element of $K\backslash k$. Every automorphism of $K$ can be considered as an automorphism of $K_1$, again via the left hand factor. That is, if $\tau\in \Aut(K)$, $\tau\otimes\id\in \Aut(K_1)$.
    So we have a $\s$\=/field extension $K_1$ of $K$ such that every element of $K\backslash k$ is moved by an automorphism of $K_1$ and every automorphism of $K$ extends to an automorphism of $K_1$. We can repeat this, and find a $\s$\=/field extension $K_2$ of $K_1$ such that every element of $K_1\backslash k$ is moved by an automorphism of $K_2$ and every automorphism of $K_1$ extends to an automorphism of $K_2$. We can continue this inductively \begin{align*}
        k\subseteq K\subseteq  K_1\subseteq K_2\subseteq\cdots
    \end{align*}
    and take the union $L=\cup_{i\geq 1}K_i$. This is a $\s$\=/field extension of $K$, and for any element in $L\backslash k$, we can find an automorphism of $L$ that moves that element. That is, $L$ is a $\s$\=/field extension of $K$ such that $L^{\operatorname{Aut}(L|k)}=k$ as required. 

    Let us prove that there is a $\s$\=/closed subgroup $H$ of $G$ such that $H_L=(G_L)^{so}$. 
    For every $\tau\in \operatorname{Aut}(L|k)$, we can consider the $\s$\=/algebraic group ${^\tau}((G_L)^{so})$ obtained from $(G_L)^{so}$ by base change via $\tau\colon L\rightarrow L$. 
    The $\s$\=/algebraic group $G_L$ over $L$ is represented by the $L$\=/$\s$\=/algebra $L\{G_L\}=k\{G\}\otimes_k L$.
    Each $\tau \in \operatorname{Aut}(L|k)$ induces an automorphism of $k$\=/$\s$\=/algebras $\tau\colon L\{G_L\}\rightarrow L\{G_L\}$, $f\otimes \lambda\mapsto f\otimes\tau(\lambda)$. The image $\tau(\I((G_L)^{so}))$ is a $\s$\=/Hopf ideal of $L\{G_L\}$, defining a $\s$\=/closed subgroup of $G_L$ with the same $\s$\=/type and typical $\s$\=/dimension as $G_L$, as automorphisms of rings preserve the height of ideals. By choice of $(G_L)^{so}$, we have that $\tau(\I((G_L)^{so}))= \I((G_L)^{so})$. 
    Since $L^{\operatorname{Aut}(L|k)}=k$, \begin{align*}
        I=\{f\in \I((G_L)^{so})\ |\ \tau(f)=f\text{ for all }\tau\in\operatorname{Aut(L|k)}\}
    \end{align*}
    is exactly the $\s$\=/Hopf ideal $I=\I((G_L)^{so})\cap k\{G\}$ of $k\{G\}$.
    That is, $I$ defines a $\s$\=/closed subgroup $H$ of $G$. Since $\I((G_L)^{so})$ is an $\Aut(L|k)$-stable subspace of $k\{G\}\otimes_k L$, $\I((G_L)^{so})=\bigl(\I((G_L)^{so})\cap k\{G\}\bigr)\otimes_k L=I\otimes_k L$ by \cite[Corollary, page A.V.63]{bourbaki1990algebra}. 
Notice that $H_L$ is defined by $I\otimes_kL\subseteq k\{G\}\otimes_k L$, that is, $H_L=(G_L)^{so}$.

Base extension on a $\s$\=/algebraic group commutes, that is, $(G_K)_L=G_L$ and $(H_K)_L=H_L$. Hence, $((G_K)_L)^{so}\leq ((G_K)^{so})_L$.
    In particular, 
        $(H_K)_L=H_L=(G_L)^{so}\leq ((G_K)^{so})_L$
     so $H_K\leq (G_K)^{so}$. Further, if $d=\st(G)$, $a_d(H_K)=a_d((G_K)^{so})$, so $(G_K)^{so}\leq H_K$. That is, $H_K= (G_K)^{so}$ as required. 
\end{proof}

\begin{corollary}\label[corollary]{lem: strong id comp with base change}
    Suppose that $G$ is a $\s$\=/algebraic group over an algebraically closed and inversive $\s$\=/field $k$ with $\st(G)>-1$, and that $K$ is a $\s$\=/field extension of $k$. Then $(G^{so})_K=(G_K)^{so}$.
\end{corollary}
\begin{proof}
    We know that $(G_K)^{so}\leq(G^{so})_K$. By \Cref{lem: galois descent comes from}, there is a $\s$\=/closed subgroup $H$ of $G$ such that $H_K=(G_K)^{so}$. Since $a_d(H)=a_d(H_K)=a_d((G_K)^{so})=a_d(G)$, 
$G^{so}\leq H$ and hence $(G^{so})_K\leq H_K=(G_K)^{so}$ as required.
\end{proof}

\begin{corollary}\label[corollary]{cor: normality preserved field extensions}
    Suppose that $N$ is a normal $\s$\=/closed subgroup of a $\s$\=/algebraic group $G$ over an algebraically closed, inversive $\s$\=/field $k$, such that $\st(N)>-1$. For every $\s$\=/field extension $K$ of $k$, $N^{so}(K)$ is normal in $G(K)$. 
\end{corollary}
\begin{proof}
    Let $g\in G(K)$. Then $g$ induces an automorphism of the $\s$\=/algebraic group $N_K$,
    and hence induces an automorphism of $(N_K)^{so}=(N^{so})_K$ (\Cref{lem: strong id comp with base change}). In particular, for any $n\in (N^{so})_K(K)=N^{so}(K)$, $gng^{-1}\in (N^{so})_K(K)=N^{so}(K)$, so $N^{so}(K)$ is normal in $G(K)$ as required. 
\end{proof}

So normality of the strong identity component of a $\s$\=/closed subgroup is preserved for all $\s$\=/field extensions of the base $\s$\=/field.
However, for $N^{so}$ to be normal in $G$, we would need $N^{so}(R)$ to be normal in $G(R)$ for every $k$\=/$\s$\=/algebra $R$, not just for $\s$\=/field extensions of $k$. We will see in the following example that this does not necessarily hold, motivating that we need to add in extra assumptions for the main theorem.

\begin{example}\label[example]{ex: Nso not nec. normal}
    Consider the normal $\s$\=/closed subgroup $N\rtimes G$ of the $\s$\=/algebraic group $H\rtimes G$ introduced in 
    \Cref{ex: quotients example}. The dimension polynomial of the Zariski closures of $N\rtimes G$ in $\mathbb{G}_a\rtimes \mathbb{G}_m$ is $(i+1)+1$. It is clear that $0\rtimes G$ is a $\s$\=/closed subgroup of $N\rtimes G$ with dimension polynomial $(i+1)$. Since $0\rtimes G\cong G$ is strongly connected (see \Cref{ex: H and G strongly connected}), $(N\rtimes G)^{so}= 0\rtimes G$. However, $0\rtimes G$ is not normal in $H\rtimes G$. Suppose $(0,g)\in 0\rtimes G$ and $(h,1)\in H\rtimes G$. Then 
        $(h,1)\cdot (0,g)\cdot (h,1)^{-1}=(h+0-gh,g)$,
    which is not necessarily in $0\rtimes G$. 
\end{example}

We see that taking the strong identity component of a normal $\s$\=/closed subgroup $N$ of a $\s$\=/algebraic group $G$ preserves normality only for $\s$\=/field extensions $K$ of $k$.
By \Cref{the: per sigma red and morphisms}, if $G$ and $N^{so}$ were perfectly $\s$\=/reduced, we would have that $N^{so}$ is normal in $G$.
 For this assumption to make sense where it will be used in the proof of \Cref{prop: id comp normal}, we need to have that if $G$ is a perfectly $\s$\=/reduced $\s$\=/algebraic group (over an inversive, algebraically closed $\s$\=/field) and $N$ is a (normal) $\s$\=/closed subgroup of $G$ such that $\st(N)=\st(G)$, then $N^{so}$ is perfectly $\s$\=/reduced. Then the fact that normality is preserved only for $\s$\=/field extensions $K$ of $k$ is sufficient.

 \begin{proposition}\label[proposition]{prop: H per sigma red}
     Suppose that $k$ is inversive and algebraically closed, and $G$ is a perfectly $\s$\=/reduced $\s$\=/algebraic group over $k$ such that $\st(G)=d>-1$. Suppose that $H$ is a strongly connected $\s$\=/closed subgroup of $G$ such that $\st(H)=\st(G)$. Then $H$ is perfectly $\s$\=/reduced. 
 \end{proposition}

 \begin{proof}
    Firstly, let $1\leq j\leq n$, and let us show that since $G$ is $\s_j$\=/reduced, $H$ is $\s_j$\=/reduced. Consider the particular case  of the morphism (\ref{eq: tau from G to tauG}) of $\s$\=/algebraic groups and its restriction to $H$ \begin{align*}
        \s_j\colon G\rightarrow {^{\s_j}}G \text{ and }\s_j\colon H\rightarrow {^{\s_j}}H.
    \end{align*}
    Since $G$ is $\s_j$\=/reduced, by \Cref{lem: morphism quotient sj reduced}, $\s_j\colon G\rightarrow {^{\s_j}}G$ is a quotient morphism. Since $a_d(G)=a_d({^{\s_j}}G)$, the kernel $\ker(\s_j|_{G})$ has $\s$\=/type strictly less than $d$ by \Cref{the: invariants of quotient}. Since $\ker(\s_j|_H)\leq \ker(\s_j|_G)$, we know that $\ker(\s_j|_H)$ also has $\s$\=/type strictly less than $d$. Therefore, since $\st(H)=d$, $a_d(H)=a_d(\s_j(H))$ by \Cref{the: invariants of quotient}. In particular, ${^{{\s_j}^{-1}}}\bigl(\s_j(H)\bigr)$ is a $\s$\=/closed subgroup of $H$ with $a_d\bigl({^{{\s_j}^{-1}}}\bigl(\s_j(H)\bigr)\bigr)=a_d(H)$. Since $H$ is strongly connected, ${^{{\s_j}^{-1}}}\bigl(\s_j(H)\bigr)=H$, that is, $\s_j(H)={^{\s_j}}H$ and $\s_j\colon H\rightarrow {^{\s_j}}H$ is a quotient morphism. Therefore, $H$ is $\s_j$\=/reduced, again by \Cref{lem: morphism quotient sj reduced}.

    Since $H$ is $\s_j$\=/reduced for each $1\leq j\leq n$, it is $\s$\=/reduced.
As $H$ is strongly connected, it is connected, reduced, and $\s$\=/reduced. Therefore, the zero ideal of $k\{H\}$ is prime and reflexive, and hence perfect, so $H$ is perfectly $\s$\=/reduced.
\end{proof}

In particular, if $G$ is a perfectly $\s$\=/reduced $\s$\=/algebraic group over an inversive and algebraically closed $\s$\=/field, then $G^{so}$ is perfectly $\s$\=/reduced. We are ready to prove the preservation of normality when passing to the strong identity component of a normal $\s$\=/closed subgroup.

\begin{proposition}\label[proposition]{prop: id comp normal}
    Let $k$ be algebraically closed and inversive, and suppose that $G$ is a perfectly $\s$\=/reduced $\s$\=/algebraic group with $\st(G)>-1$. Suppose that $N\leq G$ is a normal $\s$\=/closed subgroup with $\st(N)=\st(G)$. Then $N^{so}$ is normal in $G$.
 \end{proposition}
 \begin{proof}
     Notice that by \Cref{prop: H per sigma red}, $N^{so}$ is perfectly $\s$\=/reduced. We want to show that the image of \begin{align*}
         \phi\colon G\times N^{so}\rightarrow G,\ (g,n)\mapsto gng^{-1}
     \end{align*}
     lies in $N^{so}$. Since $G$ and $N^{so}$ are both perfectly $\s$\=/reduced, so is their product $G\times N^{so}$ by \Cref{lem: tensor of alg preserves props}. By \Cref{the: per sigma red and morphisms}, we need to show that for every $\s$\=/field extension $K$ of $k$, $\phi_K((G\times N^{so})(K))\subseteq N^{so}(K)$. This follows from \Cref{cor: normality preserved field extensions}.
 \end{proof}

 In the proof of the Jordan H\"older theorem for ordinary $\s$\=/algebraic groups \cite[Theorem 7.13]{wibmer2021almost}, the assumption that the strongly connected $\s$\=/algebraic group is perfectly $\s$\=/reduced is not required. This is due to the fact that in that article, it is assumed that a strongly connected $\s$\=/algebraic group has positive $\s$\=/dimension, and, as we see in the next corollary, any strongly connected $\s$\=/algebraic group $G$ (over an inversive algebraically closed $\s$\=/field) with $\st(G)=n$ is perfectly $\s$\=/reduced. In this article, we prove the main theorem for $\s$\=/algebraic groups not just with $\sd(G)>0$, as this level of generality is more similar to that for the analogous result for differential algebraic groups \cite[Theorem 2.27]{cassidy2011ajordan}.

\begin{corollary}\label[corollary]{cor: sigma type n}
    Suppose that $k$ is an inversive algebraically closed $\s$\=/field, and that $G$ is a strongly connected $\s$\=/algebraic group with $\st(G)=n$. Then $G$ is perfectly $\s$\=/reduced.
\end{corollary}
\begin{proof}
 By \Cref{prop: embedding into GLs}, $G$ is a $\s$\=/closed subgroup of $\sk(\operatorname{GL}_s)$ for some $s\geq 1$ and further, by \Cref{ex: algebraic group stype}, $\st(G)=\st(\sk(\operatorname{GL}_s))$. Since $\operatorname{GL}_s$ is smooth and connected, $\sk(\operatorname{GL}_s)$ is perfectly $\s$\=/reduced. It follows from \Cref{prop: H per sigma red} that $G$ is perfectly $\s$\=/reduced.
\end{proof}

We can also use \Cref{prop: H per sigma red} to see that the $\s$\=/algebraic group introduced in \Cref{ex: intro of fixed subgroup} is strongly connected, with certain assumptions on the algebraic group $\G$.

\begin{example}\label[example]{ex: fixed subgroup strongly connected}
 Let $\G$ be a smooth, connected algebraic group over a $\s$\=/field $k$ with $\dim(\G)>0$. Let $\tau\in T_\s$ and suppose that $\G=(\G_0)_k$, where $\G_0$ is an algebraic group over $k^{\tau}$, that is, one can consider the $\s$\=/closed subgroup $G$ of $\sk\G$ such that for a $k$\=/$\s$\=/algebra $R$, \begin{align*}
        G(R)=\{g\in \sk\G\ |\ \tau(g)=g\},
    \end{align*}
    introduced in \Cref{ex: intro of fixed subgroup}. Let us show that $G$ is strongly connected. 
    If $\tau=\id$, $G=\sk\G$, and this is strongly connected by \Cref{ex: smooth conn alg grp str con}. So assume that $\tau\neq \id$ and let $m=\ord(\tau)$. First suppose that $k$ is inversive and algebraically closed. 
    
    Let $H$ be a proper $\s$\=/closed subgroup of $G$. We would like to show that $a_{n-1}(H)<m\dim(\G)=a_{n-1}(G)$. If $\st(H)<n-1$, this follows immediately, so assume that $\st(H)=n-1$. We can assume that $H$ is strongly connected by passing to its strong identity component.
    By \Cref{ex: fixed subgroup per sigma red}, $G$ is perfectly $\s$\=/reduced, and hence $H$ is perfectly $\s$\=/reduced by \Cref{prop: H per sigma red}. 
    Since $G$ and $H$ are both connected and perfectly $\s$\=/reduced,
    both $k\{G\}$ and $k\{H\}$ are $\s$\=/domains and hence we can consider their fields of fractions $k\langle G\rangle$ and $k\langle H\rangle$, which are both $\s$\=/fields.
    
Let $(G[i])_{i\in\mathbb{N}}$ and $(H[i])_{i\in\mathbb{N}}$ be the Zariski closures of $G$ and $H$ in $\G$ respectively. For each $i\in\mathbb{N}$, $k[G[i]]$ and $k[H[i]]$ are integral domains and we can consider their fields of fractions $k(G[i])$ and $k(H[i])$.
There exist $f_1,\dots,f_s\in k[G[0]]=k[\G]$ such that $f_1,\dots,f_s$ generate $k\{G\}$ as a $k$\=/$\s$\=/algebra. Since $k[\G]=k^{\tau}[\G_0]\otimes_{k^{\tau}}k$, we can assume that $f_1,\dots,f_s\in {k^{\tau}}[\G_0]$. In particular, this means that $\tau(f_j)=f_j$ for any $1\leq j\leq s$. Following a similar argument as in the proof of \Cref{ex: smooth conn alg grp str con}, after relabelling, one can take $\{f_1,\dots,f_r\}\subseteq\{f_1,\dots,f_d\}\subseteq\{f_1,\dots,f_s\}$ such that $f_1,\dots,f_d$ is a transcendence basis of $k(G[0])$ over $k$ (where $d=\dim(\G)$), and the images $\bar{f_1},\dots,\bar{f_r}$ of $f_1,\dots,f_r$ in $k\{H\}$ are a transcendence basis for $k(H[0])$ over $k$. For each $i\in\mathbb{N}$, $k(G[i])$ is algebraic over the field extension of $k$ obtained by adjoining the set \begin{align*}
    A[i]=\{\gamma(f_j)\ |\ \gamma\in T_\s[i],\tau\nmid\gamma,1\leq j\leq d\},
\end{align*}
since for any $\gamma\in T_\s[i-m]$, $1\leq j\leq d$, $\gamma(f_j)=\tau\gamma(f_j)$.
Note that by choice of $f_1,\dots,f_s$, the elements of $A[i]$ are algebraically independent over $k$.
That is, for large enough $i\in\mathbb{N}$, \begin{align}\label{eq: formula dimG[i]}
    \dim(G[i])=trdeg_kk(A[i])=|A[i]|=d\left(\binom{i+n}{n}-\binom{i-m+n}{n}\right),
\end{align}
verifying that $\st(G)=n-1$, and $a_{n-1}(G)=md=m\dim(\G)$ (see \Cref{ex: invariants of fixed subgroup}). 
    Now, for all $i\geq m$, \begin{align*}
        \dim(H[i])&=trdeg_k k(\{\gamma(\bar{f_j})\ |\ \gamma\in T_\s[i],\tau\nmid\gamma,\ 1\leq j\leq r\})
        \leq r\left(\binom{i+n}{n}-\binom{i-m+n}{n}\right).
    \end{align*}
If $r<d$, then $a_{n-1}(H)\leq mr<a_{n-1}(G)$ as required. So assume that $r=d$, and for each $i\in\mathbb{N}$ let $\widebar{A[i]}$ be the images of $A[i]$ in $k[H[i]]$. So for each $i\in\mathbb{N}$, $k(H[i])$ is algebraic over $k(\widebar{A[i]})$.
Since $H$ is a proper $\s$\=/closed subgroup of $G$, for some $i_0\in\mathbb{N}$, $H[i_0]$ is a proper closed subgroup of $G[i_0]$. Since $G[i_0]$ is smooth and connected, $\dim(H[i_0])<\dim(G[i_0])$. That is,
    \begin{align*}
        trdeg_kk(\{\widebar{A[i_0]}\})<trdeg_kk(A[i_0])=|A[i_0]|,
    \end{align*}
    and hence there is some $\gamma'(f')\in A[i_0]$ such that $\gamma'(\bar{f'})$ is algebraic over $k(\widebar{A[i]}\backslash\{\gamma'(\bar{f'})\})$. 
    We choose $\gamma'(\bar{f'})$ to be the maximal such element with respect to the following total order on $\widebar{A[i_0]}$. Let us define the order on $\widebar{A}=\cup_{i\in\mathbb{N}}\widebar{A[i]}$. 
    Firstly consider the total order on $T_\s$ such that $\s_1^{k_1}\cdots\s_n^{k_n}>\s_1^{l_1}\cdots\s_n^{l_n}$ if $k_1+\cdots+k_n>l_1+\cdots+l_n$, or if $k_1+\cdots+k_n=l_1+\cdots+l_n$, then the leftmost non-zero entry of $(k_1-l_1,\dots,k_n-l_n)$ is positive. Then given $\gamma_j(f_j),\gamma_l(f_l)\in \widebar{A}$, $\gamma_j(\bar{f_j})>\gamma_l(\bar{f_l})$ if $\gamma_j>\gamma_l$, or if $\gamma_j=\gamma_l$ and $j>l$. This ordering can be restricted to $\widebar{A[i]}$ for each $i\in\mathbb{N}$.
    The chosen element $\gamma'(\bar{f'})$ is therefore algebraic over $k(\{\gamma(\bar{f})\in \widebar{A[i]}\ |\ \gamma(\bar{f})<\gamma'(\bar{f'})\})$. 
    Since $k\{H\}$ is a $\s$\=/domain, we can transform this algebraic relation, and see that for $\eta\in T_\s$, $\eta\gamma'(\bar{f'})$ is algebraic over $k(\{\eta\gamma(\bar{f})\ |\ \gamma(\bar{f})\in \widebar{A[i]}, \gamma(\bar{f})<\gamma'(\bar{f'})\})$.
    
    Now, it could be the case that for $\eta \in T_\s$, $\tau|\eta\gamma'$, and hence $\eta\gamma'(\bar{f'})$ is equal to some element in $\widebar{A[i]}$ (for any $i\geq i_0+\ord(\eta)$). In this case, the algebraic dependency of $\eta\gamma'(\bar{f'})$ would not contribute to the difference in the transcendence degrees of $k(G[i])$ and $k(H[i])$. Let us see that there are sufficiently many $\eta\in T_\s$ such that $\tau\nmid\eta\gamma'$, hence that for large $i\in\mathbb{N}$, there is a large enough difference between $trdeg_k k(G[i])$ and $trdeg_kk(H[i])$ to yield $a_{n-1}(H)<a_{n-1}(G)$.

    Suppose $\tau=\s_1^{k_1}\cdots\s_n^{k_n}$ and $\gamma'=\s_1^{l_1}\cdots\s_n^{l_n}$. Since $\tau\nmid\gamma'$, there is some $1\leq q\leq n$ such that $l_q<k_q$. Let $\s'=\s\backslash\{\s_q\}$.
    For any $\eta\in T_{\s'}$, $\s_q^{k_q}\nmid\eta\gamma'$ and hence $\tau\nmid\eta\gamma'$. This tells us that for each $i\in\mathbb{N}$,  \begin{align*}
        B[i]=\{\eta\gamma'(f')\ |\ \eta\in T_{\s'}[i-i_0]\} 
    \end{align*}
    is a subset of $A[i]$, whose elements are algebraically independent over $k$. That is, for large enough $i\in\mathbb{N}$,\begin{align}\label{eq: A[i] backslash B[i]}
        trdeg_{k}k(A[i]\backslash B[i])=|A[i]|-|B[i]|=(md-1)\binom{i+n-1}{n-1}+\text{lower order terms},
    \end{align}  using (\ref{eq: formula dimG[i]}) and the fact that $|B[i]|=|T_{\s'}[i-i_0]|=\binom{i-i_0+n-1}{n-1}$. 

    Now, let $i\geq i_0$ and $\eta\in T_{\s'}[i-i_0]$ so $\eta\gamma'(\bar{f'})\in \widebar{B[i]}$. Recall that $\eta\gamma'(\bar{f'})$ is algebraic over $k(\{\eta\gamma(\bar{f})\ |\ \gamma(\bar{f})\in \widebar{A[i]}, \gamma(\bar{f})<\gamma'(\bar{f'})\})$. Since the total order on $\widebar{A}$ is compatible with applying $\eta\in T_{\s'}$, $\eta\gamma'(\bar{f'})$ is algebraic over $k(\{\gamma(\bar{f})\in\widebar{A[i]}\ |\ \gamma(\bar{f})<\eta\gamma'(\bar{f'})\})$. In particular, $\eta\gamma'(\bar{f'})$ is algebraic over \begin{align*}
        k(\widebar{A[i]}\backslash \widebar{B[i]})(\{\gamma(\bar{f})\in \widebar{B[i]}\ |\ \gamma(\bar{f})<\eta\gamma'(\bar{f'})\}).
    \end{align*}
    Since $\widebar{B[i]}$ is totally ordered, we can apply this algebraic dependency inductively to see that $\widebar{B[i]}$ is algebraic over $k(\widebar{A[i]}\backslash \widebar{B[i]})$ and $trdeg_{k(\widebar{A[i]}\backslash \widebar{B[i]})}k(\widebar{A[i]})=0$. This gives \begin{align*}
        \dim(H[i])
    =trdeg_{k}k(\widebar{A[i]}\backslash\widebar{B[i]})
    \leq trdeg_{k}k(A[i]\backslash B[i]).
    \end{align*}
    Therefore, by (\ref{eq: A[i] backslash B[i]}), $a_{n-1}(H)\leq md-1<a_{n-1}(G)$, and $G$ is strongly connected when $k$ is inversive and algebraically closed. In the case that the base $\s$\=/field is not inversive and algebraically closed, we can pass via base change to a $\s$\=/field $K$ that is (for example, we could take $K$ to be the inversive closure of the algebraic closure of $k$, see \cite[Propositions 2.1.7 and 2.1.9]{levin2008difference}). If $H$ is a proper $\s$\=/closed subgroup of $G$, $H_K$ is a proper $\s$\=/closed subgroup of $G_K$, and $a_{n-1}(H)=a_{n-1}(H_K)<a_{n-1}(G_K)=a_{n-1}(G)$ (\Cref{lem: dimension preserved after base change}), that is, $G$ is strongly connected.
\end{example}

\section{Jordan-H\"older Theorem}\label{sec: theorem}

In this section, we prove the existence and uniqueness of a certain subnormal series of a strongly connected, perfectly $\s$\=/reduced $\s$\=/algebraic group $G$. We firstly introduce subnormal series of $\s$\=/algebraic groups and prove the partial difference algebraic group analogue to the Schreier refinement theorem. Then we introduce the desired property for the successive quotients of our subnormal series, that is, the property of a $\s$\=/algebraic group being almost\=/simple. We introduce the notion of isogeny, which formalises the idea of isomorphism of $\s$\=/algebraic groups `up to $\s$\=/type', as this is used for the uniqueness of our series. 

\begin{definition}
    Let $G$ be a $\s$\=/algebraic group. A subnormal series of $G$ is a sequence \begin{align*}
        G=G_0\geq G_1\geq\cdots\geq G_r=1
    \end{align*}
    of $\s$\=/closed subgroups of $G$ such that $G_{i+1}$ is normal in $G_i$ for $i=0,\dots,r-1$. Another subnormal series \begin{align*}
        G=H_0\geq H_1\geq\cdots\geq H_m=1
    \end{align*}
    is called a \textbf{refinement} of the first if $\{G_0,G_1,\dots,G_r\}\subseteq \{H_0,H_1,\dots,H_m\}$. The two series are \textbf{equivalent} if $r=m$ and there exists a permutation $\pi$ of $\{0,\dots,r-1\}$ such that $G_{i}/G_{i+1}$ is isomorphic to $H_{\pi(i)}/H_{\pi(i)+1}$ for $i=0,\dots,r-1$.
\end{definition}

We now want to prove the partial difference algebraic group analogue to the Schreier refinement lemma, that any two subnormal series of a difference algebraic group have equivalent refinements. We will follow a standard approach to this proof, analogous to the ordinary case \cite[pages 510-511]{wibmer2021almost}. We firstly prove some preparatory lemmas, and then the analogue of the butterfly lemma.

\begin{lemma}\label[lemma]{lem: G cap NH=N(G cap H)}
    Let $G$, $N$ and $H$ be $\s$\=/closed subgroups of a $\s$\=/algebraic group $G'$ such that $N$ is normal in $G$ and that $N$ normalises $H$. Then 
        $G\cap NH=N(G\cap H)$.
\end{lemma}
\begin{proof}
    Notice that $N\leq G\cap NH$, and $H\leq HN$, so $G\cap H\leq G\cap NH$. As $N(G\cap H)$ is the smallest $\s$\=/closed subgroup of $G'$ containing $N$ and $G\cap H$, we see that $N(G\cap H)\leq G\cap NH$.

    Let $R$ be a $k$\=/$\s$\=/algebra and let $g\in G(R)\cap NH(R)$. Since $R\rightsquigarrow N(R)H(R)$ is fat in $NH$, there exists a faithfully flat $R$\=/$\s$\=/algebra $S$ and $n\in N(S)$, $h\in H(S)$ such that $g=nh\in G(S)$. Since $N(S)\subseteq G(S)$, $n^{-1}g=h\in G(S)$. So $h\in G(S)\cap H(S)$. Then, $g\in N(S)(G\cap H)(S)\subseteq (N(G\cap H))(S)$. By \Cref{lem: intersecting varieties}, $g\in G(R)\cap (N(G\cap H))(S)=(N(G\cap H))(R)$. So $G\cap NH=N(G\cap H)$ as required.
\end{proof}

\begin{lemma}\label[lemma]{lem: NH1 normal in NH2}
    Let $H_1$ and $H_2$ be $\s$\=/closed subgroups of $G$ such that $H_1$ is a normal $\s$\=/closed subgroup of $H_2$. Suppose that $H_2$ (and hence $H_1$) normalises a $\s$\=/closed subgroup $N$ of $G$. Then $NH_1$ is a normal $\s$\=/closed subgroup of $NH_2$.
\end{lemma}
\begin{proof}
    Recall that $NH_i=m(N\rtimes H_i)$ for $i=1,2$ (see \Cref{def: product subgroups}), and $N\rtimes H_1$ is a normal $\s$\=/closed subgroup of $N\rtimes H_2$. Then by \Cref{lem: image of normal normal}, $NH_1$ is normal in $NH_2$.
\end{proof}

We now establish the partial difference algebraic group analogue to the Butterfly Lemma.

\begin{lemma}\label[lemma]{lem: butterfly lemma}
    Let $N_1$, $N_2$, $H_1$, $H_2$ be $\s$\=/closed subgroups of a $\s$\=/algebraic group $G$ such that $N_i$ is normal in $H_i$ for $i=1,2$. Then $N_1(H_1\cap N_2)$ is normal in $N_1(H_1\cap H_2)$ and $N_2(N_1\cap H_2)$ is normal in $N_2(H_1\cap H_2)$. Further, \begin{align*}
        \frac{N_1(H_1\cap H_2)}{N_1(H_1\cap N_2)}\cong \frac{N_2(H_1\cap H_2)}{N_2(N_1\cap H_2)}.
    \end{align*}
\end{lemma}
\begin{proof}
This is analogous to a result in the ordinary case \cite[Lemma 7.3]{wibmer2021almost}.
    Since $H_1\cap N_2$ is normal in $H_1\cap H_2$, $N_1(H_1\cap N_2)$ is normal in $N_1(H_1\cap H_2)$ by \Cref{lem: NH1 normal in NH2}. Similarly, $N_2(N_1\cap H_2)$ is normal in $N_2(H_1\cap H_2)$. 

    By \Cref{lem: G cap NH=N(G cap H)}, $(H_1\cap H_2)\cap N_1(H_1\cap N_2)=(N_1\cap H_2)(H_1\cap N_2)$ (taking $G=H_1\cap H_2$, $N=H_1\cap N_2$, $H=N_1$). Further, by definition, $(H_1\cap H_2)(N_1(H_1\cap N_2))=N_1(H_1\cap H_2)$. Therefore, \begin{align*}
        \frac{H_1\cap H_2}{(N_1\cap H_2)(H_1\cap N_2)}\cong \frac{H_1\cap H_2}{(H_1\cap H_2)\cap N_1(H_1\cap N_2)}\cong \frac{(H_1\cap H_2)(N_1(H_1\cap N_2))}{N_1(H_1\cap N_2)}\cong \frac{N_1(H_1\cap H_2)}{N_1(H_1\cap N_2)}
    \end{align*}
    where the middle isomorphism follows from the Second Isomorphism Theorem (\Cref{the: second iso thm}) with $H=H_1\cap H_2$ and $N=N_1(H_1\cap N_2)$.
    By symmetry, we have \begin{align*}
        \frac{H_1\cap H_2}{(N_1\cap H_2)(H_1\cap N_2)}\cong \frac{N_2(H_1\cap H_2)}{N_2(N_1\cap H_2)},
    \end{align*}
    and the lemma follows.
\end{proof}

We are now ready to prove the analogue to the Schreier refinement theorem.

\begin{theorem}\label{the: schreier refinement}
Any two subnormal series of a $\s$\=/algebraic group $G$ have equivalent refinements. 
\end{theorem}
\begin{proof}
We follow a standard method for the proof, for example see \cite[Theorem 7.5]{wibmer2021almost} for the ordinary difference algebraic groups analogue and \cite[Theorem 6.3]{milne2017algebraic} for the algebraic groups analogue.
    Let \begin{align}\label{eq: G series}
        G=G_0\geq G_1&\geq\cdots\geq G_r=1,\\ \label{eq: H series}
        G=H_0\geq H_1&\geq\cdots\geq H_s=1
    \end{align} be two subnormal series of $G$. Notice that for each $i=0,\dots,r-1$, $j=0,\dots, s$, $G_i\cap H_j$ normalises $G_{i+1}$, so one can consider the $\s$\=/algebraic group \begin{align*}
        G_{i,j}=G_{i+1}(G_i\cap H_j).
    \end{align*}
    Notice that for each $i=0,\dots,r-1$, $G_{i,0}=G_{i+1}G_i=G_{i}$ and $G_{i,s}=G_{i+1}1=G_{i+1}$. Further, for $i=0,\dots,r-1$, $j=0,\dots,s-1$, as $H_{j+1}$ is normal in $H_j$, $G_i\cap H_{j+1}$ is normal in $G_i\cap H_j$, and therefore $G_{i,j+1}$ is normal in $G_{i,j}$ by \Cref{lem: NH1 normal in NH2}.
    That is, the series \begin{align*}
        G=G_0=G_{0,0}\geq G_{0,1}\geq \cdots\geq G_{0,s}=G_1=G_{1,0}\geq G_{1,1}\geq \cdots \geq G_{r-1,s}=G_r=1
    \end{align*}
    is a subnormal series which is a refinement of (\ref{eq: G series}).

    We can use the symmetric construction $H_{j,i}=H_{j+1}(G_i\cap H_j)$ for $i=0,\dots,r$, $j=0,\dots,s-1$ to find a subnormal series 
    which is a refinement of (\ref{eq: H series}). Notice that each of these refinements have length $rs+1$, and that by \Cref{lem: butterfly lemma}, \begin{align*}
        \frac{G_{i,j}}{G_{i,j+1}}=\frac{G_{i+1}(G_i\cap H_j)}{G_{i+1}(G_i\cap H_{j+1})}\cong \frac{H_{j+1}(G_i\cap H_j)}{H_{j+1}(G_{i+1}\cap H_j)}=\frac{H_{j,i}}{H_{j,i+1}}
    \end{align*}
    for $i=0,\dots,r-1$, $j=0,\dots,s-1$, and hence the refinements of (\ref{eq: G series}) and (\ref{eq: H series}) are equivalent.
\end{proof}

\subsection{Isogenies}

For the uniqueness of our subnormal series, requiring that the corresponding successive quotients (after permutation) are isomorphic is too strong of a condition (see \Cref{ex: theorem example}). For this reason, we introduce the notion of isogeny of $\s$\=/algebraic groups, which is essentially a quotient morphism with a `small' kernel, so it is close to being an isomorphism. This is analogous to the concept for ordinary difference algebraic groups \cite[Definition 7.6]{wibmer2021almost}, and differential algebraic groups \cite[Definition 2.16]{cassidy2011ajordan}.

\begin{definition}
    A quotient morphism $\phi\colon G\rightarrow H$ of strongly connected $\s$\=/algebraic groups is called an \textbf{isogeny} if $\st(\ker(\phi))<\st(G)$. Two strongly connected $\s$\=/algebraic groups $H_1$ and $H_2$ are \textbf{isogenous} if there exists a strongly connected $\s$\=/algebraic group $G$ and isogenies $G\rightarrow H_i$ for $i=1,2$. 
\end{definition}

If $\phi\colon G\rightarrow H$ is a quotient morphism, then $H\cong G/\ker(\phi)$, so if $d=\st(G)$, \begin{align*}
    a_d(G)=a_d(H)+a_d(\ker(\phi))
\end{align*} by \Cref{the: invariants of quotient}. Therefore, a quotient morphism $\phi\colon G\rightarrow H$ of strongly connected $\s$\=/algebraic groups is an isogeny if and only if $a_d(G)=a_d(H)$.
In particular, any isomorphism of strongly connected $\s$\=/algebraic groups is an isogeny. It is clear that the composition of isogenies is an isogeny.
Notice that if $H_1\rightarrow H_2$ is an isogeny, then $H_1$ and $H_2$ are isogenous (as the identity on $H_1$ is an isomorphism and hence an isogeny). It is not necessarily true that if $H_1$ and $H_2$ are isogenous that there exists an isogeny $H_1\rightarrow H_2$.

\begin{example}\label[example]{ex: isogenous but not isomorphic}
Let $\s=\{\s_1,\s_2\}$ and let $k$ be a $\s$\=/field. We will give an example of two strongly connected $\s$\=/algebraic groups over $k$ that are isogenous but not isomorphic. We will adapt arguments from a similar example in the ordinary case \cite[Example 8.17]{wibmer2021almost}.
    Consider the $\s$\=/closed subgroup $G$ of $\sk\mathbb{G}_m^2$ such that \begin{align*}
        G(R)=\bigl\{(r,s)\in (R^\times)^2\ |\ \s_1(r)=\s_2(s)\bigr\}
    \end{align*}
    for a $k$\=/$\s$\=/algebra $R$. Notice that $G$ is $\s$\=/reduced, and further $\st(G)=2$ and $a_2(G)=1$.
    Notice that \begin{align*}
        k\{G\}=k[x,x^{-1},\s_2(x),\s_2(x^{-1}),\dots]\otimes_k k\{y,y^{-1}\},
    \end{align*}
    with $\s_1(x)=\s_2(y)$. 
    There is a quotient morphism $\phi\colon G\rightarrow \sk\mathbb{G}_m$, $(r,s)\mapsto s$, and for a $k$\=/$\s$\=/algebra $R$, $(\ker(\phi))(R)=\{(r,1)\ |\ \s_1(r)=1\}$, so $\st(\ker(\phi))=1$. Therefore, if we can show that $G$ is strongly connected, we will have that it is isogenous to $\sk\mathbb{G}_m$.
    
    Suppose that $H$ is a $\s$\=/closed subgroup of $G$ with $a_2(H)=1$, defined by a $\s$\=/Hopf ideal $\I(H)\subseteq k\{G\}$. We can consider the restriction $\phi|_H\colon H\rightarrow \phi(H)$, which is a quotient morphism with $\ker(\phi|_H)\leq \ker(\phi)$, so $\st(\ker(\phi|_H))<2$. By \Cref{the: invariants of quotient}, $a_2(\phi(H))=a_2(H)=1$. Since $\mathbb{G}_m$ is smooth and connected, $\sk\mathbb{G}_m$ is strongly connected by \Cref{ex: smooth conn alg grp str con}, and since $a_2(\phi(H))=a_2(\sk\mathbb{G}_m)$, $\phi(H)=\sk\mathbb{G}_m$. This tells us that $\I(H)\cap k\{y,y^{-1}\}=0$.
    If there was a non\=/zero $f\in \I(H)$, then $\s_1(f)$ would be non\=/zero (as $G$ is $\s_1$\=/reduced), but since $\s_1(k\{G\})\subseteq k\{y,y^{-1}\}$, this is not possible. That is, $\I(H)=0$, so $H=G$ and $G$ is strongly connected. Therefore, $G$ is strongly connected and there is an isogeny $\phi\colon G\rightarrow \sk\mathbb{G}_m$, so $G$ and $\sk\mathbb{G}_m$ are isogenous.

    Clearly, $k\{G\}$ is not isomorphic as a $k$\=/$\s$\=/algebra to $k\{\sk\mathbb{G}_m\}=k\{y,y^{-1}\}$, 
    so $G$ and $\sk\mathbb{G}_m$ are an example of isogenous strongly connected $\s$\=/algebraic groups that are not isomorphic.
\end{example}

\begin{lemma}\label[lemma]{lem: isogeny equiv rel}
    Isogeny yields an equivalence relation on the class of strongly connected $\s$\=/algebraic groups.
\end{lemma}
\begin{proof}
This is analogous to a result in the ordinary case \cite[Lemma 7.8]{wibmer2021almost}.
It is clear that isogeny is a reflexive and symmetric relation. 
    Suppose that $H_1$ is isogenous to $H_2$ and that $H_2$ is isogenous to $H_3$. That is, we have strongly connected $\s$\=/algebraic groups $G_1$ and $G_2$ and isogenies $\phi_1\colon G_1\rightarrow H_1$, $\phi_2\colon G_1\rightarrow H_2$, $\psi_2\colon G_2\rightarrow H_2$, and $\psi_3\colon G_2\rightarrow H_3$. 
Notice that if $d=\st(G_1)>-1$, then \begin{align*}
        a_d(H_1)=a_d(G_1)=a_d(H_2)=a_d(G_2)=a_d(H_3).
    \end{align*}
We aim to construct a strongly connected $\s$\=/algebraic group $G$ and isogenies $G\rightarrow H_1$ and $G\rightarrow H_3$. 
Consider the fiber product $G_1\times_{H_2}G_2$, where for a $k$\=/$\s$\=/algebra $R$, \begin{align*}
    (G_1\times_{H_2}G_2)(R)=\{(g_1,g_2)\in G_1(R)\times G_2(R)\ |\ (\phi_2)_R(g_1)=(\psi_2)_R(g_2)\}
\end{align*}
    it is represented by $k\{G_1\times_{H_2}G_2\}=k\{G_1\}\otimes_{k\{H_2\}}k\{G_2\}$, where the tensor product is formed using $\phi_2^*$ on the left hand side and $\psi_2^*$ on the right hand side. This is a $\s$\=/closed subgroup of $G_1\times G_2$. Since $\st(G_1\times G_2)=d$ by \Cref{lem: dim of prod}, $\st(G_1\times_{H_2}G_2)\leq d$.
    
Consider the morphism $\Phi\colon G_1\times_{H_2} G_2\rightarrow H_2$, such that $\Phi((g_1,g_2))=\phi_2(g_1)=\psi_2(g_2)$. Let us show that this is a quotient morphism. Let $R$ be a $k$\=/$\s$\=/algebra and let $h\in H_2(R)$. There exists faithfully flat $R$\=/$\s$\=/algebras $S_1$ and $S_2$ and $g_1\in G_1(S_1)$, $g_2\in G_2(S_2)$ such that $(\phi_2)_{S_1}(g_1)=(\psi_2)_{S_2}(g_2)=h$. Then $S=S_1\otimes_{R} S_2$ is a faithfully flat $R$\=/$\s$\=/algebra, one can consider $g_1,g_2\in G_1(S)$. Then $(g_1,g_2)\in (G_1\times_{H_2} G_2)(S)$ such that $(\Phi)_{S}((g_1,g_2))=h$ and hence $h\in\Phi_{S}((G_1\times_{H_2} G_2))(S))$. That is, $R\rightsquigarrow \Phi_R((G_1\times_{H_2} G_2)(R))$ is a fat subfunctor of $H_2$, so $\Phi\colon G_1\times_{H_2} G_2\rightarrow H_2$ is a quotient morphism by \Cref{lem: quotient iff fat}. In particular, $\st(G_1\times_{H_2}G_2)\geq \st(H_2)$ by \Cref{the: invariants of quotient} and hence $\st(G_1\times_{H_2}G_2)=d$.

Notice that for a $k$\=/$\s$\=/algebra $R$, $(\ker(\Phi))(R)=(\ker(\phi_2)\times\ker(\psi_2))(R)$, and hence $\st(\ker(\Phi))< d$. 
Therefore, $a_d(G_1\times_{H_2} G_2)=a_d(H_2)$ by \Cref{the: invariants of quotient}. 

Now, take $G=(G_1\times_{H_2} G_2)^{so}$. We will show that there are isogenies $G\rightarrow H_1$ and $G\rightarrow H_3$.
Consider the projection map $\pi_1\colon G\rightarrow G_1$. Clearly, $\ker(\pi_1)\leq 1\times \ker(\psi_2)$, and hence $\st(\ker(\pi_1))< d$. Then, $a_d(\pi_1(G))=a_d(G)=a_d(G_1)$, and since $G_1$ is strongly connected, $\pi_1(G)=G_1$ and hence $\pi_1$ is a quotient morphism, therefore an isogeny. Similarly, $\pi_2\colon G\rightarrow G_2$ is an isogeny. Then, we have compositions $G\rightarrow H_1$, $G\rightarrow H_3$ of isogenies, which are therefore isogenies, so $H_1$ is isogenous to $H_3$ as required.
\end{proof}

If $\phi\colon G\rightarrow H$ is a quotient morphism of $\s$\=/algebraic groups and $G$ is perfectly $\s$\=/reduced, then $H$ is perfectly $\s$\=/reduced. The converse is not necessarily true in general, but it is true if $\phi$ is an isogeny. 

\begin{lemma}\label[lemma]{lem: per sigma red preserved isogeny}
Let $k$ be an inversive, algebraically closed $\s$\=/field.
    Let $\phi\colon G\rightarrow H$ be an isogeny of strongly connected $\s$\=/algebraic groups over $k$. Then $G$ is perfectly $\s$\=/reduced if and only if $H$ is.
\end{lemma}
\begin{proof}
    Since $k\{H\}\rightarrow k\{G\}$ is injective, if $G$ is perfectly $\s$\=/reduced, so is $H$.
    Now suppose that $H$ is perfectly $\s$\=/reduced. Let $d=\st(G)$. We will show that $a_d(G_{\operatorname{per}})\geq a_d(G)$, and since $G$ is strongly connected, the result will follow.
    By \Cref{lem: morphisms restrict}, we have an induced morphism $\phi\colon G_{\operatorname{per}}\rightarrow H_{\operatorname{per}}=H$. 
    We identify $k\{H\}$ with its image in $k\{G\}$. Let us prove that $k\{H\}\hookrightarrow k\{G\}\rightarrow k\{G\}/\{[0]\}=k\{G_{\operatorname{per}}\}$ is injective. 
    Let $a\in k\{H\}$ such that $a\in \{[0]\}$. Since $G$ is connected and reduced, the $[0]$ is prime, and hence $\{[0]\}=[0]^*$, the reflexive closure of $[0]$. That is, $\tau(a)=0$ for some $\tau\in T_\s$. Then since $k\{H\}\subseteq k\{G\}$ and $H$ is perfectly $\s$\=/reduced, $a=0$. That is, $k\{H\}\rightarrow k\{G_{\operatorname{per}}\}$ is injective, so $G_{\operatorname{per}}\rightarrow H$ is a quotient morphism. By \Cref{the: invariants of quotient}, $a_d(G_{\operatorname{per}})\geq a_d(H)=a_d(G)$ and since $G$ is strongly connected, $G=G_{\operatorname{per}}$ as required.
\end{proof}

\subsection{Almost-simple difference algebraic groups}

There exist strongly connected perfectly $\s$\=/reduced $\s$\=/algebraic groups with no decomposition series. For example, for any (normal) $\s$\=/closed subgroup $G$ of $\sk\mathbb{G}_a$, one can find a proper (normal) $\s$\=/closed subgroup $H$ of $G$ (see \cite[Example 7.9]{wibmer2021almost} for a more detailed explanation in the ordinary case). Therefore, for the existence of a finite decomposition series of a $\s$\=/closed algebraic group, we don't impose the condition that successive quotients have no proper normal $\s$\=/closed subgroups, but instead that they have no proper normal $\s$\=/closed subgroups of the same $\s$\=/type. This is precisely to say that the successive quotients must be \textbf{almost-simple}.

\begin{definition}\label[definition]{def: almost simple}
    Let $k$ be an inversive and algebraically closed $\s$\=/field. A $\s$\=/algebraic group $G$ over $k$ is called \textbf{almost-simple} if it is perfectly $\s$\=/reduced, has $\st(G)>-1$, and if every normal proper $\s$\=/closed subgroup $N$ of $G$ has $\st(N)<\st(G)$.
\end{definition} 

It is immediately clear that an almost-simple $\s$\=/algebraic group is strongly connected (since $G^{so}$ is a normal $\s$\=/closed subgroup of $G$ with $\st(G^{so})=\st(G)$). Also, if a perfectly $\s$\=/reduced $\s$\=/algebraic group $G$ is strongly connected with $\tsd(G)=1$, clearly $G$ is almost\=/simple.

This is analogous to a concept for algebraic groups.

\begin{definition}
Let $k$ be algebraically closed.
    An algebraic group $\G$ over $k$ is almost\=/simple if it is non-trivial, smooth, connected, and every proper normal closed subgroup is finite. Equivalently, if it is smooth, has positive dimension, and every proper normal closed subgroup has dimension zero. 
\end{definition}

There is a definition of an almost simple algebraic group, which is different to that of an almost\=/simple algebraic group. An algebraic group is almost simple if it is smooth, connected, non-commutative, and every proper normal closed subgroup is finite. The almost\=/simple algebraic groups are precisely the almost simple algebraic groups, along with $\mathbb{G}_a$ and $\mathbb{G}_m$. See \cite[Section 8]{wibmer2021almost} for more details on this.

\begin{lemma}\label[lemma]{lem: almost simple alg almost simple diff}
    Let $\G$ be an almost\=/simple algebraic group over an inversive algebraically closed $\s$\=/field. Then $\sk\G$ is an almost\=/simple $\s$\=/algebraic group. 
\end{lemma}
\begin{proof}
    This is analogous to a result in the ordinary case \cite[Proposition 8.6]{wibmer2021almost}. Since $\G$ is smooth and connected, $\sk\G$ is perfectly $\s$\=/reduced by \Cref{lem: alg grp per sigma red}. Since $\dim(\G)>0$, $\st(\sk\G)=n$ with $\sd(\sk\G)=\dim(\G)$ (see \Cref{ex: algebraic group stype}). If $\G$ is equal to $\mathbb{G}_a$ or $\mathbb{G}_m$, $\sk\G$ is a strongly connected $\s$\=/algebraic group with $\sd(\sk\G)=1$, so is almost\=/simple. 
    
    Suppose that $\G$ is not $\mathbb{G}_a$ or $\mathbb{G}_m$, so $\G$ is an almost simple algebraic group. Let $N$ be a proper normal $\s$\=/closed subgroup of $\sk\G$. We would like to show that $\sd(N)=0$. Notice that since $N_{\operatorname{red}}$ is a normal $\s$\=/closed subgroup of $\sk\G$ with $\sd(N)=\sd(N_{\operatorname{red}})$ (\Cref{lem: Nred normal,lem: G red invariants}), and $N^o$ is a normal $\s$\=/closed subgroup of $\sk\G$ with $\sd(N)=\sd(N^o)$ (\Cref{cor: No normal} \Cref{lem: connected zariskis}), we can assume that $N$ is a connected, reduced, normal $\s$\=/closed subgroup of $\sk\G$. Let $(N[i])_{i\in\mathbb{N}}$ be the Zariski closures of $N$ in $\G$, and let $\omega(t)\in\mathbb{Q}[t]$ be a dimension polynomial for $N$. By \Cref{lem: rel between N[i] normal and N normal,lem: connected zariskis}, each $N[i]$ is a normal connected closed subgroup of $\G[i]$, and further, each $N[i]$ is smooth. Now, since $\G$ is almost simple, for each $\tau\in T_\s$, ${^\tau}\G$ is almost simple, and $\G[i]=\prod_{\tau\in T_\s[i]}{^\tau}\G$ is semisimple. Since $N[i]$ is a smooth connected closed subgroup of $\G[i]$, each $N[i]$ is a product of some of the almost simple factors \cite[Theorem 21.51]{milne2017algebraic}. Let $i_0$ be the smallest natural number such that $N[i_0]$ is a proper closed subgroup of $\G[i_0]$. There exists (at least one) $\tau_0\in T_\s$, with $\ord(\tau_0)=i_0$, such that the projection of $N[i_0]$ onto the ${^{\tau_0}}\G$ factor is $1_{^{\tau_0}\G}$.
    That is, considering the morphism 
    \begin{align*}
        (\tau_0)_{i}\colon \G[i]\rightarrow {^{\tau_0}}\G[i-i_0],\ (g_\tau)_{\tau\in T_\s[i]}\mapsto (g_{\tau_0\tau})_{\tau\in T_\s[i-i_0]}
    \end{align*}
    of algebraic groups for each $i\in\mathbb{N}$, $N[i_0]$ is contained in the kernel of $(\tau_0)_{i_0}$. In fact, for each $i\geq i_0$, $N[i]$ is contained in the kernel of $(\tau_0)_{i}$.
    Now, for large enough $i\in\mathbb{N}$, \begin{align*}
        \omega(i)=\dim(N[i])\leq \dim\bigl(\ker((\tau_0)_{i})\bigr)=\dim(\G[i])-\dim(\G[i-i_0]),
    \end{align*}
    where for each $i\in\mathbb{N}$, $\dim(\G[i])=\dim(\G)\binom{i+n}{n}$ by \Cref{ex: algebraic group stype}.
    Letting $i$ tend to infinity, we see that the degree of $\omega$ is strictly less than $n$, that is, $\sd(N)=0$ as required.
\end{proof}

We can use a similar technique to the previous proof to show that (with some assumptions), the $\s$\=/algebraic group introduced in \Cref{ex: intro of fixed subgroup} is almost\=/simple (and hence strongly connected).

Firstly, note that, 
if $(N[i])_{i\in\mathbb{N}}$ are the Zariski closures of a $\s$\=/closed subgroup $N$ of $\sk\G$ for some algebraic group $\G$ such that for some $i_0\in\mathbb{N}$, there 
    exists $\tau_0\in T_\s[i_0]$ such that the projection of $N[i_0]$ onto the ${^{\tau_0}}\G$ factor is $1_{^{\tau_0}\G}$, then for any $(g_{\gamma})_{\gamma\in T_\s[i_0]}\in N[i_0]$, $g_{\tau_0}=1$ (for brevity, we write $1$ in place of $1_{{^{\tau_0}}\G}$). Further,
    given any $i\geq \ord(\tau_0)$ and $(g_{\gamma})_{\gamma\in T_\s[i]}\in N[i]$, $g_{\tau_0}=1$, and for any $\delta\in T_\s[i-\ord(\tau)]$, $g_{\tau_0\delta}=1$.

\begin{example}\label[example]{ex: fixed subgroup almost simple}
    Let $\G$ be an almost simple algebraic group over an inversive algebraically closed $\s$\=/field $k$. Let $\tau\in T_\s$ and suppose that $\G=(\G_0)_k$, where $\G_0$ is an algebraic group over $k^{\tau}$, so  one can consider the $\s$\=/closed subgroup $G$ of $\sk\G$ such that for a $k$\=/$\s$\=/algebra $R$, \begin{align}\label{eq: subgroup G}
        G(R)=\{g\in \sk\G\ |\ \tau(g)=g\},
    \end{align}
    introduced in \Cref{ex: intro of fixed subgroup}. We will show that $G$ is an almost\=/simple $\s$\=/algebraic group, adapting the argument from the previous lemma. We saw in \Cref{ex: fixed subgroup per sigma red} that $G$ is perfectly $\s$\=/reduced. If $\tau=\id$, $G=\sk\G$, and this is almost\=/simple by the previous lemma. So assume that $\tau\neq \id$ and let $m=\ord(\tau)$.
    Let $(G[i])_{i\in\mathbb{N}}$ be the Zariski closures of $G$ in $\G$.
    Recall that for each $i\in\mathbb{N}$, an element of $G[i]$ is of the form $(g_\gamma)_{\gamma\in T_\s[i]}\in \G[i]$ such that for all $\gamma\in T_\s[i-m]$, $g_\gamma=g_{\tau\gamma}$.

    Suppose that $N$ is a proper normal $\s$\=/closed subgroup of $G$, and let $(N[i])_{i\in\mathbb{N}}$ be the Zariski closures of $N$ in $\G$. Following the same argument as in the previous lemma, we can assume that each $N[i]$ is a smooth connected normal closed subgroup of $G[i]$, hence is a product of some of the almost simple factors of $G[i]$. Therefore, there exists $i_0\in\mathbb{N}$ and $\tau_0\in T_\s$, with $\ord(\tau_0)=i_0$, such that the projection of $N[i_0]$ onto the ${^{\tau_0}}\G$ factor is $1_{^{\tau_0}\G}$ (we can choose $\tau_0$ such that $\tau\nmid\tau_0$). That is, for any $(g_\gamma)_{\gamma\in T_\s[i_0]}\in N[i_0]$, $g_{\tau_0}=1$. Let us show that this is enough to conclude that the dimension polynomial for $N$ has degree strictly less than $n-1$, by firstly showing that there exists $\delta\in T_\s[i_0]$ such that $\gcd(\tau,\delta)=\id$ and for any $(g_\gamma)_{\gamma\in T_\s[i_0]}\in N[i_0]$, $g_\delta=1$. 

    Let $i$ be large enough so that the following constructions are well-defined, and let $(g_{\gamma})_{\gamma\in T_\s[i]}\in N[i]$. We know that for all $\gamma\in T_\s[i-i_0]$, $g_{\tau_0\gamma}=1$, and for all $\gamma\in T_\s[i-m]$, $g_\gamma=g_{\tau\gamma}$.
Suppose that $\tau=\s_1^{k_1}\cdots\s_n^{k_n}$, and $\tau_0=\s_1^{l_1}\cdots\s_n^{l_n}$ for $k_1,\dots,k_n,l_1,\dots,l_n\in\mathbb{N}$. Then \begin{align*}
    \delta=\prod_{\substack{1\leq j\leq n\\ k_j=0}}\s_j^{l_j}
\end{align*} is an element of $T_\s[i_0]$ such that $\gcd(\tau,\delta)=\id$, and one can choose large enough $r\in\mathbb{N}$ such that $\tau_0|\tau^r\delta$. Therefore, $g_\delta=g_{\tau^r\delta}=1$.
Let $\ord(\delta)=e$. 

Given $(g_{\gamma})_{\gamma\in T_\s[i]}\in N[i]$, for all $\gamma\in T_\s[i-e]$, $g_{\delta\gamma}=1$, and for all $\gamma \in T_\s[i-m]$, $g_{\tau\gamma}=g_\gamma$. 
    Therefore, for all $\gamma\in T_\s[i]$ such that 
    $\tau| \gamma$ or $\delta| \gamma$, $g_\gamma$ is either $1$, or is already determined by earlier choices. Since $\gcd(\tau,\delta)=1$, the only $\gamma\in T_\s[i]$ such that both $\tau| \gamma$ and $\delta| \gamma$ are those such that $\tau\delta|\gamma$. Therefore, \begin{align*}
        \dim(N[i])&\leq \dim(\G)(|T_\s[i]|-|T_\s[i-m]|-|T_\s[i-e]|+|T_\s[i-(e+m)]|)\\
        &=\dim(\G)\left(\binom{i+n}{n}-\binom{i-m+n}{n}-\binom{i-e+n}{n} +\binom{i-e-m+n}{n}\right).
    \end{align*}
    Upon expansion, the polynomial on the right hand side of this inequality has degree strictly less than $n-1$. That is, $\st(N)<n-1$, and $G$ is almost\=/simple as required.
\end{example}

\begin{example}
    Let us show that in the previous example, we cannot replace the almost simple algebraic group $\G$ with an almost\=/simple algebraic group. That is, if $\G$ is $\mathbb{G}_a$ or $\mathbb{G}_m$, a subgroup of $\sk\G$ of the form (\ref{eq: subgroup G}) is not necessarily almost\=/simple. Let $\s=\{\s_1,\s_2\}$. Consider the $\s$\=/closed subgroup $G$ of $\sk\mathbb{G}_a$ such that for a $k$\=/$\s$\=/algebra $R$, \begin{align*}
        G(R)=\{g\in R\ |\ \s_1^2\s_2^2(g)=g\}.
    \end{align*}
    By \Cref{ex: intro of fixed subgroup}, $\st(G)=1$ and $\tsd(G)=4$. Now, consider the normal $\s$\=/closed subgroup $N$ of $G$ such that for a $k$\=/$\s$\=/algebra $R$, \begin{align*}
        N(R)=\{g\in R\ |\ \s_1\s_2(g)=g\}.
    \end{align*}
    Again using \Cref{ex: intro of fixed subgroup}, $\st(N)=1$ and $a_1(N)=2$. That is, $N$ is a proper normal $\s$\=/closed subgroup of $G$ with the same $\s$\=/type, so $G$ is not almost\=/simple.
    Using the same argument, the analogous $\s$\=/closed subgroup of $\sk\mathbb{G}_m$ is not almost\=/simple.
\end{example}

Being almost-simple is another property that is preserved by isogeny.

\begin{proposition}\label[proposition]{prop: h1 h2 almost simple iff}
    Let $k$ be an inversive and algebraically closed $\s$\=/field. Let $H_1$ and $H_2$ be isogenous strongly connected $\s$\=/algebraic groups. Then $H_1$ is almost-simple if and only if $H_2$ is.
\end{proposition}
\begin{proof}
This is analogous to a result in the ordinary case \cite[Lemma 7.12]{wibmer2021almost}.
    Let $G$ be a strongly connected $\s$\=/algebraic group such that there exist isogenies $\phi_i\colon G\rightarrow H_i$ for $i=1,2$. 
    Suppose that $H_1$ is almost-simple, let us prove that $G$ is almost-simple. It is clear that $\st(G)=\st(H_1)>-1$. Let $d=\st(G)$. By \Cref{lem: per sigma red preserved isogeny}, $G$ is perfectly $\s$\=/reduced. Let $N$ be a proper normal $\s$\=/closed subgroup of $G$, we need to show that $\st(N)<d$. By \Cref{the: third iso thm}, $\phi_1(N)$ is a normal $\s$\=/closed subgroup of $H_1$, and hence either $\phi_1(N)=H_1$ or $\st(\phi_1(N))<d$. 
    
    Suppose towards a contradiction that $\phi_1(N)=H_1$. Clearly, $\st(N)\geq \st(\phi_1(N))=d$, so $\st(N)=\st(G)=d$. 
    Suppose that $H$ is a $\s$\=/closed subgroup of $G$ containing both $N$ and $\ker(\phi_1)$. Then $\phi_1(H)$ is a $\s$\=/closed subgroup of $H_1$ containing $\phi_1(N)$, which must be $H_1$ itself. By \Cref{the: third iso thm}, $\s$\=/closed subgroups of $H_1$ are in one to one correspondence with $\s$\=/closed subgroups of $G$ containing $\ker(\phi_1)$, so $H$ must be $G$ itself. That is, the only $\s$\=/closed subgroup of $G$ containing $N$ and $\ker(\phi_1)$ is $G$. In particular, $N\ker(\phi_1)=G$. By \Cref{the: second iso thm}, \begin{align*}
        H_1\cong G/\ker(\phi_1)=N\ker(\phi_1)/\ker(\phi_1)\cong N/\bigl(N\cap \ker(\phi_1)\bigr).
    \end{align*}
    Since $\st(\ker(\phi_1))<d$, this isomorphism tells us that $a_d(N)=a_d(G)$. As $G$ is strongly connected, $N=G$, which contradicts the choice of $N$.

    So we must have that $\st(\phi_1(N))<d$. We also have 
        $\st\bigl(\ker(\phi_1|_{N})\bigr)\leq\st\bigl(\ker(\phi_1)\bigr)<d$
        and hence by \Cref{the: invariants of quotient} \begin{align*}
        \st(N)=\max\{\st(\phi_1(N)),\st(\ker(\phi_1|_N))\}<\st(G),
    \end{align*}
    that is, $G$ is almost-simple.

    Now suppose that $G$ is almost-simple. Again it is clear that $\st(H_1)>-1$ and by \Cref{lem: per sigma red preserved isogeny}, $H_1$ is perfectly $\s$\=/reduced. Let $N$ be a proper normal $\s$\=/closed subgroup of $H_1$. By \Cref{the: third iso thm}, there exists a normal $\s$\=/closed subgroup $N'$ of $G$ such that $\phi(N')=N$. It is clear that $N'$ must be a proper $\s$\=/closed subgroup of $G$. That is, $\st(N')<d$. Then $\st(N)\leq \st(N')<d$, and $H_1$ is almost-simple.

    Similarly, $G$ is almost-simple if and only if $H_2$ is, and the result follows.
\end{proof}

We are now ready to prove the Jordan\=/H\"older theorem. This is analogous to the result for algebraic groups \cite[Theorem 6.13]{milne2017algebraic}, ordinary difference algebraic groups \cite[Theorem 7.13]{wibmer2021almost}, and differential algebraic groups \cite[Theorem 2.27]{cassidy2011ajordan}. 
In \cite[Section 5.2]{bachmayr2026trivializing}, an analogous result is proven for ordinary $\s$\=/algebraic groups of finite positive order ($\s$\=/algebraic groups $G$ with $0<a_1(G)<\infty$). In this case, a connected $\s$\=/algebraic group is immediately strongly connected, so the decomposition theorem is stated for connected $\s$\=/algebraic group. Of course successive quotients in the decomposition also have finite order, so to say that they must be almost-simple is to say that any proper normal $\s$\=/closed subgroup is finite. The following theorem generalises both \cite[Theorem 7.13]{wibmer2021almost} and \cite[Theorem 5.7]{bachmayr2026trivializing}

\begin{theorem}\label{the: jordan holder theorem}
    Assume that $k$ is an algebraically closed and inversive $\s$\=/field. Let $G$ be a strongly connected, perfectly $\s$\=/reduced $\s$\=/algebraic group. Then there exists a subnormal series \begin{align}\label{eq: series Gs}
        G=G_0\geq G_1\geq \cdots \geq G_r=1
    \end{align}
    of perfectly $\s$\=/reduced $\s$\=/closed subgroups of $G$ such that for each $i=0,\dots,r-1$, $G_i$ is strongly connected and $G_i/G_{i+1}$ is almost-simple. Furthermore, if \begin{align}\label{eq:series Hs}
        G=H_0\geq H_1\geq \cdots\geq H_s=1
    \end{align}
    is another such subnormal series, then $s=r$ and there exists some permutation $\pi$ such that $G_i/G_{i+1}$ and $H_{\pi(i)}/H_{\pi(i)+1}$ are isogenous for $i=0,\dots,r-1$.
\end{theorem}
\begin{proof}
    This is analogous to a result for ordinary $\s$\=/algebraic groups \cite[Theorem 7.13]{wibmer2021almost} and partial differential algebraic groups \cite[Theorem 2.27]{cassidy2011ajordan}. Suppose that $\st(G)=d>-1$, let $G_0=G$.

    Let $N$ be a normal proper $\s$\=/closed subgroup of $G$ with maximal value of $a_d(N)$. If $a_d(N)=0$, then $G$ is almost-simple and we are done. Otherwise, we know that $a_d(N)<a_d(G)$ (as $G$ is strongly connected), let $G_1=N^{so}$. Then $G_1=N^{so}$ is a strongly connected $\s$\=/closed subgroup of $G$ with $\st(G_1)=\st(G)$, so is perfectly $\s$\=/reduced by \Cref{prop: H per sigma red}, and normal in $G$ by \Cref{prop: id comp normal}. 
    Let us show that the quotient $G/G_1$ is almost-simple. Firstly, since $k\{G/G_1\}\subseteq k\{G\}$ and the zero ideal of $k\{G\}$ is perfect, the zero ideal of $k\{G/G_1\}$ is perfect and $G/G_1$ is perfectly $\s$\=/reduced.
    By \Cref{the: third iso thm}, normal $\s$\=/closed subgroups of $G/G_1$ correspond to normal $\s$\=/closed subgroups of $G$ containing $G_1$. Since $G_1$ has maximal value of $a_d(G_1)$, any proper normal $\s$\=/closed subgroup $H$ of $G$ containing $G_1$ has $a_d(H)=a_d(G_1)$. Then the corresponding proper normal $\s$\=/closed subgroup $H/G_1$ of $G/G_1$ has $a_d(H/G_1)=0$ by \Cref{the: invariants of quotient}. That is, $G/G_1$ is almost-simple as required. We can repeat this process inductively to obtain $G_{i+1}$ from $G_i$, and as $a_d(G_{i+1})<a_d(G_i)$ and $a_d(G_0)$ is finite, we must have $G_r$ almost-simple for some $r\in\mathbb{N}$. That is, the process terminates and such a subnormal series exists.

Suppose we have two such subnormal series (\ref{eq: series Gs}) and (\ref{eq:series Hs}) of $G$. By \Cref{the: schreier refinement}, we can find equivalent refinements of these series. Let \begin{align}\label{eq: subnormal series nice refinement}
    G=G_{0,0}\gneq G_{0,1}\gneq\cdots\gneq G_{0,n_0}=G_1=G_{1,0}\gneq G_{1,1}\gneq \cdots \gneq G_{r-1,n_{r-1}}=G_r=1,
\end{align}
be such a refinement of (\ref{eq: series Gs}), where any equal groups have been removed. 
Since $G_{i,1}$ is a normal $\s$\=/closed subgroup of $G_i$ containing $G_{i+1}$, by \Cref{the: third iso thm}, $G_{i,1}/G_{i+1}$ is a normal $\s$\=/closed subgroup of $G_i/G_{i+1}$, and there is a quotient morphism \begin{align}\label{eq: quotient morphism isogeny}
    G_i/G_{i+1}\rightarrow (G_i/G_{i+1})/(G_{i,1}/G_{i+1})\cong G_i/G_{i,1}.
\end{align} 
Let us show that this quotient morphism (\ref{eq: quotient morphism isogeny}) is an isogeny.

For $i=0,\dots,r-1$, as $G_i$ is strongly connected, $a_d(G_{i,1})<a_d(G_{i})$, so $a_d(G_i/G_{i,1})>0$. Further, $a_d(G_{i,1}/G_{i+1})<a_d(G_i/G_{i+1})$, and since $G_i/G_{i+1}$ is almost\=/simple, we have $a_d(G_{i,1}/G_{i+1})=0$. Therefore, $a_d(G_{i,1})=a_d(G_{i+1})$. That is, $a_d(G_i/G_{i+1})=a_d(G_i/G_{i,1})$ and so (\ref{eq: quotient morphism isogeny}) is an isogeny.

Now, for each $i=0,\dots,r-1$, \begin{align*}
    a_d(G_i)>a_d(G_{i,1})=a_d(G_{i,2})=\cdots=a_d(G_{i,n_i})=a_d(G_{i+1}).
\end{align*} Therefore, for each $i=0,\dots,r-1$, $a_d(G_i/G_{i,1})>0$, but for every other successive quotient of the series (\ref{eq: subnormal series nice refinement}) (which is of the form $G_{i,j}/G_{i,j+1}$ for some $i=0,\dots,r-1$, $j=0,\dots,n_{i}-1$), $a_d(G_{i,j}/G_{i,j+1})=0$. 

Now, say we have the refinement of (\ref{eq:series Hs}) equivalent to (\ref{eq: subnormal series nice refinement}), again where we have removed any equal groups, we similarly have that each $a_d(H_i/H_{i,1})>0$, but for every other quotient (which is of the form $H_{i,j}/H_{i,j+1}$ for some $i=0,\dots,s-1$, $j=0,\dots,m_{i}-1$), $a_d(H_{i,j}/H_{i,j+1})=0$. 

For each $i=0,\dots,r-1$, $G_i/G_{i,1}$ must be isomorphic to some quotient in the refinement of (\ref{eq:series Hs}) of the form $H_{\pi(i)}/H_{\pi(i),1}$ to ensure that $a_d(G_i/G_{i,1})=a_d(H_{\pi(i)}/H_{\pi(i),1})$. In particular, this tells us that $r=s$.
In this case, $G_i/G_{i+1}$ is isogenous to $G_i/G_{i,1}$, which is isomorphic to some $H_{\pi(i)}/H_{\pi(i),1}$, which is isogenous to $H_{\pi(i)}/H_{\pi(i)+1}$. We already know that $G_i/G_{i+1}$ and $H_{\pi(i)}/H_{\pi(i)+1}$ are almost\=/simple. Suppose we had a proper normal $\s$\=/closed subgroup of $G_i/G_{i,1}$. This would correspond to a normal $\s$\=/closed subgroup $H$ of $G_i$ containing $G_{i,1}$ and hence containing $G_{i+1}$. Since $G_i/G_{i+1}$ is almost\=/simple, $a_d(H/G_{i+1})=0$, and one can see that $a_d(H/G_{i,1})=0$. That is, $G_i/G_{i,1}$ is almost\=/simple. Similarly, $H_{\pi(i)}/H_{\pi(i),1}$ is almost\=/simple. Since isogeny acts as an equivalence relation on strongly connected (and hence almost\=/simple) $\s$\=/algebraic groups by \Cref{lem: isogeny equiv rel}, we have that $G_i/G_{i+1}$ is isogenous to $H_{\pi(i)}/H_{\pi(i)+1}$ as required.
\end{proof}

\begin{example}\label[example]{ex: theorem example}
    Let us demonstrate an example of \Cref{the: jordan holder theorem}. This example will justify the use of isogeny in the theorem rather than isomorphism. This is adapted from an example in the ordinary case \cite[Example 8.17]{wibmer2021almost}.
    Let $\s=\{\s_1,\s_2\}$ and suppose that $k$ is an algebraically closed and inversive $\s$\=/field. Consider the multiplicative $\s$\=/algebraic group $G\leq \sk\mathbb{G}_m^3$ such that for a $k$\=/$\s$\=/algebra $R$, \begin{align*}
        G(R)=\{(r,s,t)\in (R^\times)^3\ |\ \s_1(r)=\s_2(s)t\}.
    \end{align*}
Suppose for each $i\in\mathbb{N}$, \begin{align*}
    G[i]=\{(r_\tau,s_\tau,t_\tau)_{\tau\in T_\s[i]}\in \mathbb{G}_m^3[i]\ |\ r_{\s_1\tau}=s_{\s_2\tau}t_\tau \text{ for each } \tau\in T_\s[i-1]\}.
\end{align*}
That is, for $i\geq 1$, once the values of $(s_\tau)_{\tau\in T_\s[i]}$ and $(t_\tau)_{\tau\in T_\s[i]}$ are `chosen', $r_{\s_1\tau}$ must be equal to $s_{\s_2\tau}t_\tau$ for each $\tau\in T_\s[i-1]$, hence there are only `choices' for $r_{\tau}$ where $\s_1\nmid\tau$. For each $i\geq 1$, $\dim(G[i])= 3|T_\s[i]|-|T_\s[i-1]|= 2\binom{i+2}{2}+(i+1)$. 
Therefore, $\st(G)=2$, and $a_2(G)=\tsd(G)=2$. Further, \begin{align*}
        k\{G\}=k[x,x^{-1},\s_2(x),\s_2(x)^{-1},\s_2^2(x),\dots]\otimes_k k\{y,y^{-1},z,z^{-1}\}
    \end{align*}
    where $\s_1(x)=\s_2(y)z$. 
    Let us prove that $G$ is strongly connected, in an analogous way to \Cref{ex: isogenous but not isomorphic}. There is a quotient morphism $\phi \colon G\rightarrow \sk\mathbb{G}_m^2$, $(r,s,t)\mapsto (s,t)$. The kernel of $\phi$ is the $\s$\=/algebraic group such that for any $k$\=/$\s$\=/algebra $R$, $\ker(\phi)(R)=\{(r,1,1)\in (R^\times)^3\ |\ \s_1(r)=1\}$. That is, $\st(\ker(\phi))=1$. Suppose that $H$ is a $\s$\=/closed subgroup of $G$ with $a_2(H)=2$, defined as a $\s$\=/closed subgroup of $G$ by $\I(H)\subseteq k\{G\}$. Then $\phi(H)$ is a $\s$\=/closed subgroup of $\sk\mathbb{G}_m^2$, and since $\phi|_H\colon H\rightarrow \phi(H)$ is a quotient morphism with $\st(\ker(\phi|_H))\leq \st(\ker(\phi))=1$, $a_d(\phi(H))=2$ by \Cref{the: invariants of quotient}. Since $\sk\mathbb{G}_m^2$ is strongly connected, $\phi(H)=\sk\mathbb{G}_m^2$, that is, $\I(H)\cap k\{y,y^{-1},z,z^{-1}\}=0$. If $f\in \I(H)$ was non-zero, $\s_1(f)$ would be a non\=/zero element in $\I(H)\cap k\{y,y^{-1},z,z^{-1}\}$. Therefore, $\I(H)=0$, that is we must have $H=G$ and hence $G$ is strongly connected. Since $G$ is strongly connected with $\st(G)=n$, $G$ is perfectly $\s$\=/reduced by \Cref{cor: sigma type n}. Let us find an appropriate decomposition for the perfectly $\s$\=/reduced, strongly connected $\s$\=/algebraic group $G$.

    Firstly, we must choose a normal $\s$\=/closed subgroup $G_1$ of $G$ with maximal value of $a_d(G_1)$. Consider the multiplicative $\s$\=/algebraic group $G_1\leq \sk\mathbb{G}_m^3$ such that for a $k$\=/$\s$\=/algebra $R$, \begin{align*}
        G_1(R)=\{(r,s,1)\in (R^\times)^3\ |\ \s_1(r)=\s_2(s)\}.
    \end{align*} We saw in \Cref{ex: isogenous but not isomorphic} that $G_1$ is strongly connected with $\st(G_1)=2$ and $a_2(G_1)=1$, and hence $G_1$ is also perfectly $\s$\=/reduced by \Cref{cor: sigma type n}.
    Let us prove that the quotient $G/G_1$ is almost\=/simple. 
    Notice that $G\rightarrow \sk\mathbb{G}_m$, $(r,s,t)\mapsto t$ is a quotient morphism, as the inclusion $k\{z,z^{-1}\}\rightarrow k\{G\}$ is injective. Clearly the kernel of this morphism of $\s$\=/algebraic groups is equal to $G_1$, so $G/G_1$ is isomorphic to $\sk\mathbb{G}_m$, and hence is almost\=/simple by \Cref{lem: almost simple alg almost simple diff}. Since $G_1$ is strongly connected with $a_d(G_1)=1$, $G_1$ is almost\=/simple and \begin{align*}
        G\geq G_1\geq 1
    \end{align*} 
is a decomposition of $G$ of the required form.

Now, let us find another such decomposition. Consider the perfectly $\s$\=/reduced normal $\s$\=/closed subgroup $H_1$ of $G$ such that for a $k$\=/$\s$\=/algebra $R$,    
\begin{align*}
        H_1(R)=\{(r,1,t)\in (R^\times)^3\ |\ \s_1(r)=t\}.
    \end{align*}
    Notice that $H_1$ is isomorphic to $\sk\mathbb{G}_m$, and hence is strongly connected, perfectly $\s$\=/reduced, and almost\=/simple. Now, $G/H_1$ is also isomorphic to $\sk \mathbb{G}_m$ as the morphism $G\rightarrow\sk \mathbb{G}_m$, $(r,s,t)\mapsto s$ is a quotient morphism with kernel $H_1$. Therefore, $G/H_1$ is almost\=/simple, and hence \begin{align*}
        G\geq H_1\geq 1
    \end{align*}
is another decomposition of $G$ of the desired form in \Cref{the: jordan holder theorem}. These two decompositions do not contradict the uniqueness part of the theorem, since $G/G_1$ and $G/H_1$ are isomorphic and hence isogenous, and by \Cref{ex: isogenous but not isomorphic}, $G_1$ is isogenous to $\sk\mathbb{G}_m$, which is isomorphic to $H_1$, so $G_1$ and $H_1$ are isogenous as required. Now, we also saw in \Cref{ex: isogenous but not isomorphic} that $G_1$ and $H_1$ are not isomorphic, hence why we have the weaker condition of isogeny in the uniqueness part of the theorem.
\end{example}

\textbf{AI Statement}: This manuscript was written in its entirety by the author, and she takes full responsibility for its content. GPT-5.6 was used to check for mistakes in the final draft, with all edits made by hand.

\textbf{Acknowledgements}: The author would like to thank her PhD supervisor Dr Michael Wibmer for many helpful discussions, and feedback on drafts of the paper.

\printbibliography
\end{document}